\documentclass[11pt,a4paper,twoside,leqno]{amsart}
\usepackage[a4paper,textwidth=156mm,textheight=236mm,centering,headsep=6mm,headheight=14pt]{geometry}
\usepackage[T1]{fontenc}
\usepackage{lmodern}
\usepackage{amssymb,mathtools}
\usepackage[expansion=false]{microtype}
\usepackage{enumitem}
\usepackage{tikz}
\usetikzlibrary{arrows.meta}
\definecolor{ink}{RGB}{31,60,105}
\definecolor{accent}{RGB}{145,65,33}
\usepackage{hyperref}
\hypersetup{pdftitle={Global existence for the half-harmonic map flow from R into S\textonesuperior}, pdfauthor={Yannick Sire, Juncheng Wei, Ke Wu, Youquan Zheng}}
\numberwithin{equation}{section}
\newtheorem{theorem}{Theorem}[section]
\newtheorem{lemma}[theorem]{Lemma}
\newtheorem{corollary}[theorem]{Corollary}
\theoremstyle{definition}
\newtheorem{definition}[theorem]{Definition}
\newtheorem{remark}[theorem]{Remark}
\newcommand{\R}{\mathbb R}
\newcommand{\C}{\mathbb C}
\newcommand{\Z}{\mathbb Z}

\newcommand{\Sone}{\mathbb S^1}
\newcommand{\PV}{\mathop{\mathrm{p}.\mathrm{v}.}}
\newcommand{\dd}{\,\mathrm d}
\DeclareMathOperator{\Rea}{Re}
\DeclareMathOperator{\Ima}{Im}
\DeclareMathOperator{\sgn}{sgn}
\setlist[enumerate]{label=\textnormal{(\roman*)},leftmargin=2.1em}
\newcommand{\proofstep}[2]{\par\smallskip\noindent\textit{Step #1. #2}\enspace\ignorespaces}
\title[Global existence for the half-harmonic map flow]{Global existence for the half-harmonic map flow\\ from $\mathbb{R}$ into $\mathbb{S}^1$}
\author[Y. Sire]{Yannick Sire}
\address{Department of Mathematics, Johns Hopkins University, 404 Krieger Hall,
3400 N. Charles Street, Baltimore, MD 21218, USA}
\email{ysire1@jhu.edu}
\author[J. Wei]{Juncheng Wei}
\address{Department of Mathematics, Chinese University of Hong Kong, Shatin, New Territories, Hong Kong}
\email{wei@math.cuhk.edu.hk}
\author[K. Wu]{Ke Wu}
\address{School of Mathematics, Yunnan Normal University, Kunming, P. R. China}
\email{kewu@ynnu.edu.cn}
\author[Y. Zheng]{Youquan Zheng}
\address{School of Mathematics, Tianjin University, Tianjin 300072, P. R. China}
\email{zhengyq@tju.edu.cn}
\begin{document}
\begin{abstract}
We study the half-harmonic map flow from $\R$ into $\Sone$. For every finite $s\ge1/2$ and every initial map $u_0$ with $u_0-u_\infty\in H^s(\R)$, where $u_\infty\in\Sone$ is fixed, we prove global existence with $u-u_\infty\in C([0,T];H^s)\cap L^2([0,T];H^{s+1/2})$ and $u_t\in L^2([0,T];L^2)$ for every finite $T$. The solution is smooth for positive times and preserves its degree. It is unique among solutions with the same initial map, the preceding regularity, and
$u-u_\infty\in C([\delta,T];H^m)\cap C^1([\delta,T];H^{m-1})$ for every integer $m\ge1$ and $0<\delta<T$. On each finite time interval, the solution map is locally Lipschitz in $H^s$ for $s>1/2$ and continuous for $s=1/2$. 
\end{abstract}
\maketitle
\medskip
\pdfbookmark[1]{Contents}{contents}
\tableofcontents
\section{Introduction}\label{intro}
We study the half-harmonic map flow from $\R$ into $\Sone$,
\begin{equation}\label{flow}
 \begin{cases}
 u_t+\Lambda u=\Gamma(u)u,\quad |u|=1&\text{in }(0,\infty)\times\R,\\
 u(0,x)=u_0(x)&\text{on }\R.
 \end{cases}
\end{equation}
Here we identify $\Sone$ with the unit circle in $\C$. For a smooth bounded function $f$ with bounded first and second derivatives, $\Lambda f$ and $\Gamma f$ are defined by
\begin{equation}\label{density}
 \begin{aligned}
 \Lambda f(x)&=(-\partial_x^2)^{1/2}f(x)=\frac1\pi\PV\int_\R\frac{f(x)-f(y)}{(x-y)^2}\dd y,\\
 \Gamma(f)(x)&=\frac1{2\pi}\int_\R\frac{|f(x)-f(y)|^2}{(x-y)^2}\dd y
 \end{aligned}
\end{equation}
respectively. With the Fourier convention
\[
\widehat f(\xi)=\int_{\mathbb{R}}e^{-ix\xi}f(x)\,dx,
\]
the operator $\Lambda$ can also be defined by
\[
\widehat{\Lambda f}(\xi)=|\xi|\widehat f(\xi).
\]
Let
 \[
 (Hf)(x)=\frac1\pi\,\operatorname{p.v.}\int_\R\frac{f(y)}{x-y}\dd y,
\]
be the Hilbert transform. Since $H$ has multiplier $-i\sgn\xi$, $\Lambda=H\partial_x$. The operator $\Lambda$ is also the outward normal derivative of the harmonic extension to the upper half-plane, as in the case $s=1/2$ of~\cite{CS}.

Since $|u|=1$, we have
\[
 2\Rea\bigl(\overline{u(x)}(u(x)-u(y))\bigr)=|u(x)-u(y)|^2.
\]
Thus $\Gamma(u)=\Rea(\bar u\Lambda u)$. For a map $u$ and a real phase $f$, we define the map and real phase energies by
\begin{equation}\label{gagliardo}
 E(u)=\frac{[u]_{1/2}^2}{4\pi},\quad[f]_{1/2}^2=\iint_{\R^2}\frac{|f(x)-f(y)|^2}{|x-y|^2}\dd x\dd y,
 \quad J(f)=\frac{[f]_{1/2}^2}{4\pi}
\end{equation}
For any integer $m\ge0$, we use $\|f\|_{H^m}^2=\sum_{j=0}^m\|\partial_x^jf\|_2^2$. For other real orders we use the Fourier norm with weight $(1+\xi^2)^s$.

In \cite[Theorem~1.1]{SWZ}, Sire, Wei and Zheng constructed solutions to \eqref{flow}
 which concentrate at prescribed points on exponentially decreasing scales as $t\to\infty$. They also conjectured there that finite time blow-up cannot occur. 
 
 In this paper, our main objective is to prove this conjecture for  initial maps satisfying
\begin{equation}\label{initial-data}
 u_0-u_\infty\in H^s(\R),\quad u_\infty\in\Sone,\quad 1/2\le s<\infty .
\end{equation}
In particular, at $s=1/2$ we assume both $E(u_0)<\infty$ and $u_0-u_\infty\in L^2(\R)$. For $s>1/2$, Sobolev embedding and the
density of $C_c^\infty$ in $H^s$ imply that $u_0-u_\infty$ is
continuous and vanishes as $|x|\to\infty$. Consequently, $u_0$ extends continuously to the one-point compactification of $\R$, with value $u_\infty$ at infinity. We can use this extension to define the degree of $u_0$. For $s=1/2$, the map $u_0$ may be discontinuous. To define its degree, we adapt the averaging and projection procedure used by Brezis and Nirenberg~\cite[\S I.3]{BN1} for maps of vanishing mean oscillation (VMO) in the sense of Sarason~\cite{Sarason}. More precisely, we use the Poisson semigroup $P_\tau=e^{-\tau\Lambda}$ and set
\[
 \deg u_0=\deg\left(\frac{P_\tau u_0}{|P_\tau u_0|}\right),\quad 0<\tau\ll1.
\]
In Lemma~\ref{halfLift} below,  we will prove that the right hand side is well defined, independent of $\tau$ for $\tau$ small. Moreover, this definition agrees with the usual degree for maps continuous on the compactified line.

\subsection{Main results}Throughout the rest of the paper, $L^2_{\mathrm{loc}}([0,\infty);H^r)$ means $L^2([0,T];H^r)$ for every $T<\infty$. We first state the result for $s>1/2$. 
\begin{theorem}\label{main}
Let $1/2<s<\infty$ and let $u_0:\R\to\Sone$ satisfy \eqref{initial-data}. Then \eqref{flow} admits a unique global solution $u$ such that
\begin{equation}\label{Hsclass}
 \begin{aligned}
 u-u_\infty&\in C([0,\infty);H^s)\cap L^2_{\mathrm{loc}}([0,\infty);H^{s+1/2}),\quad u_t\in L^2_{\mathrm{loc}}([0,\infty);L^2).
 \end{aligned}
\end{equation}
The equation holds in $L^2([0,T];L^2)$ for every $T<\infty$. Moreover, $\deg u(t)=\deg u_0$ for all $t\ge0$, and $u$ is smooth for $t>0$. For every integer $m\ge1$ and $0<\delta<T<\infty$,
\begin{equation}\label{smooth}
 u-u_\infty\in C([\delta,T];H^m)\cap C^1([\delta,T];H^{m-1}).
\end{equation}
 For fixed $u_\infty$ and $T<\infty$, the map
\[
 u_0-u_\infty\longmapsto u-u_\infty
\]
is locally Lipschitz from the admissible data in $H^s$ into $C([0,T];H^s)$.
\end{theorem}

The critical order $s=1/2$ requires a separate argument, since closeness in $H^{1/2}(\R)$ does not imply uniform closeness of the maps.

\begin{theorem}\label{endpoint}
Let $u_\infty\in\Sone$ and let $u_0:\R\to\Sone$ be measurable with $u_0-u_\infty\in H^{1/2}(\R)$. Then \eqref{flow} admits a unique global solution satisfying \eqref{smooth} and \eqref{Hsclass} with $s=1/2$. The equation holds in $L^2([0,T];L^2)$ for every $T<\infty$. Moreover, $\deg u(t)=\deg u_0$ for all $t\ge0$, and $u$ is smooth for $t>0$. For fixed $u_\infty$ and $T<\infty$, the map
\[
 u_0-u_\infty\longmapsto u-u_\infty
\]
is continuous from the admissible data in $H^{1/2}$ into $C([0,T];H^{1/2})$.
\end{theorem}

\subsection{Related results}

The equation \eqref{flow} is the fractional counterpart of the  harmonic map heat flow. For the classical harmonic map heat flow,  Eells and Sampson~\cite{ES} proved global existence  for smooth maps from a closed manifold into a compact target with nonpositive sectional curvature. Without the curvature assumption,  singularities may form: Struwe~\cite{Struwe85} constructed weak solutions for maps from surfaces that continue past singular times, and Chang, Ding and Ye~\cite{CDY} showed that finite-time blow-up does occur. In their construction, the limiting profiles are harmonic spheres, the same objects that appear in the perturbed energies of Sacks and Uhlenbeck~\cite{SU} and in Parker's compactness theory for sequences of harmonic maps~\cite{Parker}. 

The fractional equation \eqref{flow} raises the same two issues, global existence and the possible loss of compactness. On bounded domains, Schikorra, Sire and Wang~\cite{SSW} constructed global weak solutions for maps into spheres and, more generally, into equivariantly embedded homogeneous manifolds, while Kim, Nowak and Sire~\cite{KNS} established interior spatial regularity, including the critical order \(1/2\) in one space dimension.

If the domain is a circle, the problem is more  well-understood. In the small-energy regime, Wettstein first proved global existence, uniqueness and regularity for maps into spheres~\cite{WettsteinSphere} and then for general closed targets~\cite{WettsteinGeneral}. In the case $s=1/2$, the natural objects are weak solutions with nonincreasing energy. For arbitrary \(H^{1/2}\) initial maps into spheres, Wettstein  constructed  weak solutions, which are smooth for positive times except possibly at finitely many times~\cite[Theorems~1.9--1.10]{Wettstein}. For closed smooth targets with parallelizable normal bundle, Struwe~\cite[Theorem~1.2]{Struwe} obtained existence and uniqueness in a class of weak solutions with nonincreasing energy and regularity away from finitely many points in space-time, while Wright~\cite[Theorem~1.2]{Wright} proved uniqueness for weak solutions of the Plateau flow with nonincreasing energy. In~\cite{KMS}, Koch, Melcher and S\"uli proved subsequential convergence of a thresholding scheme to a weak solution on flat tori, and Koch, Melcher, Nguyen and Reusken~\cite{KMNR} derived error estimates for a Fourier spectral discretization for smooth solutions.

If the domain is the real line, Melcher and Sakellaris~\cite{MelcherSakellaris} proved global existence and uniqueness of strong solutions into spheres when \([u_0]_{1/2}\) is sufficiently small, and Koch and Melcher~\cite{KM} established local well-posedness for a class of rough initial maps containing the critical Sobolev class, together with global existence under smallness of a scale-invariant seminorm defined through the Poisson extension of the initial map. Both global-existence statements rely on smallness. The case of arbitrary energy and degree for maps into \(\Sone\) on \(\R\) is therefore not covered by these results, and it is the object of the present paper.

A  model similar to \eqref{flow} is  the half-wave maps equation \(v_t=v\times\Lambda v\) for maps from \(\R\) into \(\mathbb S^2\).  Unlike the gradient flow, this flow conserves energy. For this equation, G\'erard and Lenzmann~\cite[Theorems~1.2 and~1.3]{GL} constructed a global energy-preserving flow on the full \(\dot H^{1/2}\) energy space for complex Grassmannian targets, including \(\mathbb S^2\), uniquely determined by continuity and agreement with the flow for rational initial maps; they also proved soliton resolution for \(v_0-v_\infty\in H^{1/2}(\R)\)~\cite[Theorem~1.5]{GL}.

Another relevant direction is the stationary problem. For the regularity, compactness and horizontal issues,  Da Lio and Rivi\`ere~\cite{DLR,DLR2} established regularity, Da Lio~\cite{DaLio} proved compactness and energy quantization for maps into spheres, and Da Lio, Laurain and Rivi\`ere~\cite{DLRneck} treated the horizontal case. The classification of harmonic maps from $\R$ to $S^{1}$ is due to Millot and Sire. In~\cite[Theorem~4.25]{MS}, they proved that every nonconstant finite-energy half-harmonic map from \(\R\) into \(\Sone\) is, up to rotation and conjugation, a finite Blaschke product. Deng, Sun and Wei~\cite{DSW} further studied the nondegeneracy and quantitative stability of these maps. This classification will play an important role in the proof below.

\subsection{Outline of the proof}

We now explain how  a finite-energy bound for a real phase rules out concentration. The map energy alone cannot do so: since \(E\) is invariant under translations and dilations, for every \(x_0\in\R\) and \(\lambda>0\),
\[
 E(u(t,x_0+\lambda\cdot))=E(u(t)).
\]
Consequently, a uniform bound on \(E(u(t))\) does not prevent \(\|u_x(t)\|_\infty\) from becoming unbounded, because energy may concentrate at a point.  

On the other hand, let
\begin{equation}\label{defineBd}
     B_d(x)=\left(\frac{x-i}{x+i}\right)^d=e^{i\Theta_d(x)},\quad \Theta_d(x)=d(\pi+2\arctan x),\quad d\in\Z,
\end{equation}
those corresponds to harmonic maps from $\R$ to $S^{1}$ classified by Millot and Sire~\cite[Theorem~4.25]{MS}. For the model stationary map \(B_1\) defined in \eqref{defineBd},
\[
 B_1(-\infty)=B_1(+\infty)=1,\quad \Theta_1(-\infty)=0,\quad \Theta_1(+\infty)=2\pi.
\]
In particular, \(E(B_1)<\infty\), whereas for every sufficiently large \(L>0\),
\[
 4\pi J(\Theta_1)\ge \pi^2\int_L^\infty\!\int_{-\infty}^{-L}\frac{\dd y\dd x}{(x-y)^2}
 =\pi^2\int_L^\infty\frac{\dd x}{x+L}=\infty.
\]
Thus the lift \(\Theta_1\) has infinite phase energy. The same obstruction occurs for every \(\Theta_d\) with $d\geq 1$. Hence a nonconstant rescaled limit at a finite singular time cannot admit a real phase of finite energy. It therefore suffices to establish such a finite-energy phase bound at a hypothetical blow-up time.

In order to obtain this bound, we  prove in Section~\ref{phases} that we can write uniquely
\[
 u_0=u_\infty B_de^{if_0},\quad d=\deg u_0,\quad f_0\in H^s(\R;\R).
\]
Writing \(u=u_\infty B_de^{if}\) and subtracting the equation for \(B_d\), we obtain
\begin{equation*}
 f_t+\Lambda f=N_d(f),\quad f(0)=f_0 .
\end{equation*}
The nonlinearity \(N_d(f)\) comes from
\[
 F(p)=p-\sin p,\quad F(p+q)-F(p)=q\int_0^1(1-\cos(p+\rho q))\dd\rho .
\]
For \(f_0\in H^2\), we have the estimate
\[
 \|N_d(f)\|_{H^2}\le C_d(1+\|u_x\|_\infty^2)\|f\|_{H^2}.
\]
This estimate allows us to continue the local solution as long as \(\|u_x\|_\infty\) remains bounded. Denote the maximal time of existence by \(T_*\).

To bound the phase energy, set \(\psi=f-f_0\). The fixed factor \(u_\infty B_d\) cancels in \(\bar u_0u=e^{i\psi}\), independently of \(d\). Put
\begin{equation}\label{split}
 a=u_\infty+P_+(u-u_\infty),\quad b=P_-(u-u_\infty),\quad \tau=\Ima(\bar u\Lambda u),
\end{equation}
where \(P_\pm\) are the projections onto positive and negative frequencies. For \(P_\pm\) in \eqref{split} the symbols are \(\mathbf 1_{\{\pm\xi>0\}}\). All operators \(P_\pm\), \(H\), and \(\Lambda\) are applied after subtracting constant parts. With \(q=\Ima(\bar u u_x)\) and \(H\) the Hilbert transform, we can prove 
\[
 \psi_x=q(t)-q(0),\quad \psi_t=-\tau,\quad |u_t|=|\tau|
\]
and
\[
 \langle Hq,\tau\rangle =\|\tau\|_2^2+2\int_\R\Gamma(a)\Gamma(b)\dd x.
\]
Both terms in the right hand side are nonnegative. Since \(\Lambda=H\partial_x\), it follows that
\begin{align*}
 \frac{\dd}{\dd t}J(\psi)
 &=-\langle Hq,\tau\rangle+\langle Hq(0),\tau\rangle
 \le-\tfrac12\|\tau\|_2^2+\tfrac12\|(u_0)_x\|_2^2.
\end{align*}
Integrating in time, we obtain the key a priori bound
\begin{equation}\label{phase-energy-outline}
 J(\psi(t))+\frac12\int_0^t\|u_r(r)\|_2^2\dd r\le \frac t2\|(u_0)_x\|_2^2.
\end{equation}

Suppose now, for contradiction, that \(T_*<\infty\). At the first times when \(\|u_x\|_\infty\) reaches prescribed large values, we rescale the solution. The estimates in Section ~\ref{limits} yield sequences \(t_n\to T_*\), \(x_n\in\R\), and \(\lambda_n\downarrow0\) such that
\[
 u(t_n,x_n+\lambda_n y)\longrightarrow\omega(y)
 \quad\text{in }C^1_{\rm loc}(\R),\qquad
 \Lambda\omega=\Gamma(\omega)\omega,\quad |\omega'(0)|=1.
\]
Along a subsequence, \(u_0(x_n+\lambda_n y)\to c\in\Sone\) locally uniformly. For \(\psi_n(y)=\psi(t_n,x_n+\lambda_n y)\), the bound \eqref{phase-energy-outline} gives
\[
 e^{i\psi_n}\longrightarrow\bar c\,\omega,\qquad
 J(\psi_n)=J(\psi(t_n))\le\tfrac12 T_*\|(u_0)_x\|_2^2.
\]
After subtracting suitable integer multiples of \(2\pi\), we can pass to a limit in \(L^2_{\mathrm{loc}}\). Thus \(\bar c\,\omega\) admits a real phase of finite energy. By Lemma~\ref{constant}, it is constant, contradicting \(|\omega'(0)|=1\). This proves global existence for \(H^2\) data.

It remains to extend the argument to rough initial data. For \(1/2<s<1\), the smoothing estimate
\[
 \|P_tf_0\|_{H^1}\le C_st^{s-1}\|f_0\|_{H^s}\qquad (0<t\le1)
\]
suffices, since \(\int_0^1t^{2s-2}\dd t<\infty\). At the endpoint \(s=1/2\),  we integrate in time before estimating the Fourier multiplier and find
\[
 \int_0^T\|\Lambda P_tf_0\|_2^2\dd t
 =\frac1{4\pi}\int_\R|\xi|(1-e^{-2T|\xi|})|\widehat f_0(\xi)|^2\dd\xi
 \longrightarrow0\qquad(T\downarrow0).
\]
We will show that this is enough for a contraction in \(C([0,T];H^{1/2})\cap L^2([0,T];H^1)\). Thus we may then restart the local construction with \(H^1\) data at times arbitrarily close to zero. Uniqueness in the phase formulation on overlapping intervals identifies all these solutions and completes the global existence argument.

\subsection{The organization of the paper}
This paper will be organized as follows. In Section~\ref{phases} we construct the normalized phase. Sections~\ref{degEst} and~\ref{local} are devoted to the nonlinear estimates and local existence of the phase equation. In Section~\ref{energy}, we prove the sign identity. In Section~\ref{limits}, we discuss how to use the classification result of Millot and Sire to exclude finite time blow-up in.  Finally, we prove Theorems~\ref{main} and~\ref{endpoint} simultaneously in Section~\ref{rough}.

\section{Real phases and Sobolev estimates}\label{phases}
In this section, our aim is to establish the decomposition
\begin{equation}\label{decomposition}
 u=u_\infty B_de^{if},\quad d\in\Z,\quad f\in H^s(\R;\R).
\end{equation}
 On a bounded interval, every circle-valued $H^s$ map admits a real $H^s$ lift by a theorem of
Bourgain, Brezis and Mironescu~\cite[Corollary~1]{BBM}. On the whole line, we factor out $B_d$ to account for the degree and obtain a phase that is square integrable at both ends. Once $d$ is fixed, the condition $f\in L^2$ fixes the additive multiple of $2\pi$.  
\subsection{Increment and kernel estimates}
Throughout the rest of the proof, we use the notation $\Delta_z v(x)=v(x)-v(x-z)$. The first estimate below controls the increments of $v$ with one endpoint fixed.
\begin{lemma}\label{kernels}
If $v$ is locally absolutely continuous on $\R$ and $v'\in L^2$, then
\begin{equation}\label{hardy}
 \sup_{x\in\R}\int_\R\frac{|v(x)-v(y)|^2}{|x-y|^2}\dd y\le4\|v'\|_2^2.
\end{equation}
 For a measurable real coefficient $A(x,y)=A(y,x)$, we set
\[
 M_A=\mathop{\mathrm{ess\,sup}}_x\frac1\pi\int_\R\frac{|A(x,y)|}{|x-y|^2}\dd y.
\]
If $M_A<\infty$, $p\in L^2$, and $T_Ap$ is the operator defined by
\[
 T_Ap(x)=\frac1\pi\int_\R\frac{A(x,y)(p(x)-p(y))}{|x-y|^2}\dd y,
\]
then the  integral converges absolutely for almost every $x$, and
$$\|T_Ap\|_2\le2M_A\|p\|_2.$$ 
\end{lemma}
\begin{proof}
For fixed $x$, we have $$|v(x\pm r)-v(x)|\le\int_0^r|v'(x\pm s)|\dd s.$$ Applying the half-line Hardy inequality (see \cite[Exercise~1.2.8]{GrafC}) to $|v'(x\pm r)|$, we obtain
\[
 \int_0^\infty\frac{|v(x\pm r)-v(x)|^2}{r^2}\dd r\le4\int_0^\infty|v'(x\pm r)|^2\dd r.
\]
Adding the two inequalities proves \eqref{hardy}.

For $K(x,y)=A(x,y)/(\pi|x-y|^2)$, symmetry implies
\[
 \mathop{\mathrm{ess\,sup}}_x\int_\R |K(x,y)|\dd y=\mathop{\mathrm{ess\,sup}}_y\int_\R |K(x,y)|\dd x=M_A.
\]
By Schur's test \cite[Appendix~A.1]{GrafM}, the operator with kernel $|K|$ has $L^2$ norm at most $M_A$. Thus the integral is absolutely convergent
a.e., and
\[
 \|T_Ap\|_2\le M_A\|p\|_2+ \left\|\int_\R|K(\cdot,y)p(y)|\dd y\right\|_2\le2M_A\|p\|_2.\qedhere
\]
\end{proof}

In Section~\ref{degEst}, we will use Lemma \ref{kernels} for  $A(x,y)=1-\cos(v(x)-v(y))$. For real $v$ as in Lemma~\ref{kernels}, the inequality $1-\cos r\le r^2/2$ yields
\[
 M_A\le\frac1{2\pi}\sup_x\int_\R \frac{|v(x)-v(y)|^2}{|x-y|^2}\dd y \le\frac2\pi\|v'\|_2^2.
\]
\subsection{Reference maps of fixed degree}
In this subsection, we provide the properties of the stationary maps $B_d$ defined in \eqref{defineBd}.
\begin{lemma}\label{2.1}
The map $B_d$ is stationary for \eqref{flow}, has degree $d$, and satisfies $B_d-1\in H^m$ for every integer $m\ge0$.
\end{lemma}
\begin{proof}
For $d>0$, consider
\[
F_d(z)=\left(\frac{z-i}{z+i}\right)^d,
\qquad z=x+iy,\quad y>0.
\]
Since $|z-i|<|z+i|$ in the upper half-plane, we have
 $F_d$ is a bounded  holomorphic function in $\{y>0\}$, and its boundary value is
\[
B_d(x)=\left(\frac{x-i}{x+i}\right)^d,
\qquad x\in\mathbb R.
\]
Write $F_d=U+iV$. The functions $U$, $V$ are harmonic and satisfy the Cauchy--Riemann equations
\[
U_x=V_y,\qquad U_y=-V_x.
\]
Moreover, $U$ and $V$ are the bounded harmonic extensions of the real
and imaginary parts of $B_d$, respectively. Let 
\[p_y(\xi)=\frac{y}{\pi(y^2+\xi^2)},\]
be the Poission kernel, then its Fourier multiplier is $e^{-y|\xi|}$, and
hence
\[
\Lambda f=-\partial_yP_yf\big|_{y=0}.
\]
Applying this identity to $U$ and $V$ and using the Cauchy--Riemann
equations, we obtain
\[
\begin{aligned}
\Lambda B_d
=\Lambda U+i\Lambda V=V_x-iU_x=-i(U_x+iV_x)=-iB_d'=\Theta_d' B_d.
\end{aligned}
\]
From  \eqref{defineBd}, we have
\begin{equation}\label{Thetadderivative}
 \Theta_d'=\frac{2d}{1+x^2}.
\end{equation}
Since $B_{-d}=\overline{B_d}$ and $B_0=1$, we obtain for every $d\in\Z$,
\[
 \Lambda B_d=\frac{2|d|}{1+x^2}B_d,\quad \Gamma(B_d)=\Rea(\overline{B_d}\Lambda B_d)=\frac{2|d|}{1+x^2}.
\]
This proves that $B_d$ is a stationary solution for \eqref{flow}.
Using \eqref{defineBd} once again, we have
\[
\Theta_d(+\infty)-\Theta_d(-\infty)=2\pi d.
\]
Thus $\deg B_d=d$. Finally, we know from \eqref{Thetadderivative} that as $|x|\to\infty$,
\[
 B_d(x)-1=O(|x|^{-1}),\quad B_d^{(j)}(x)=O(|x|^{-j-1})\quad(j\ge1).
\]
Consequently $B_d-1\in H^m$ for every $m\ge0$.
\end{proof}
\subsection{Real phases for \texorpdfstring{$s>1/2$}{s > 1/2}} In this subsection, our main objective is to realize the representation \eqref{decomposition} for $s>1/2$.
\begin{lemma}\label{Hsphase}
Let $1/2<s<\infty$, $u_\infty\in\Sone$. Every circle-valued $u\in u_\infty+H^s$ of degree $d$ has a unique representation
\[
 u=u_\infty B_de^{if},\quad f\in H^s(\R;\R).
\]For fixed $d$, the map $f\mapsto u_\infty B_de^{if}-u_\infty$ is Lipschitz on bounded subsets of $H^s(\R;\R)$. There exists a 
sufficiently small neighborhood of $u$ in $H^s$ such that every circle-valued map has degree $d$. Moreover, there exists a positive constant $C$ such that for any two maps $u_1,u_2$ in this neighborhood, their phases satisfy
\[
 C^{-1}\|u_1-u_2\|_{H^s}\le\|f_1-f_2\|_{H^s}\le C\|u_1-u_2\|_{H^s}.
\]

Along every path with $u-u_\infty\in C([0,T];H^s)$, the degree is constant. For $T<\infty$ we also have
\[
 u-u_\infty\in C([0,T];H^s)\cap L^2([0,T];H^1)\quad\Longrightarrow\quad f\in C([0,T];H^s)\cap L^2([0,T];H^1).
\]
Finally, there exists a positive constant $C$ depending only on $d, r$ and $M$ such that if $r=s+1/2$, $f\in H^r$ and $\|f\|_\infty\le M$, then
\begin{equation}\label{Hscomp}
 \|B_de^{if}-1\|_{H^r}\le C_{d,r,M}(1+\|f\|_{H^r}).
\end{equation}
\end{lemma}
\begin{proof}
The proof will be divided into the following four steps.
\proofstep{1}{The continuous phase.}
By Sobolev embedding and density of $C_c^\infty$ in $H^s$, we have $H^s(\R)\subset C_0(\R)$. In particular, $u\to u_{\infty}$ as $x\to\pm\infty$. For $v=\overline{u_\infty}\,\overline{B_d}u$, we get from the assumption and Lemma \ref{2.1} that
\[
 \begin{aligned}
 v-1&=\overline{u_\infty}\,\overline{B_d}(u-u_\infty)+(\overline{B_d}-1)\in H^s,\\
 |v|&=1,\quad v(\pm\infty)=1,\quad \deg v=\deg u-\deg B_d=0.
 \end{aligned}
\]
By the continuous lifting theorem \cite{BM}, we can choose an argument $f$ of $v$ such that
\[
 v=e^{if},\quad f(-\infty)=0,\quad f(+\infty)=2\pi\deg v=0.
\]
Thus $f\in C_0(\R;\R)$.

\proofstep{2}{Sobolev regularity and uniqueness.}
Choose $g\in C_c^\infty(\R;\R)$ with $\|f-g\|_\infty<\pi/4$ and put $w=e^{-ig}v-1$. Since $e^{-ig}-1\in C_c^\infty$, we have
\begin{equation}\label{wapproximation}
 w=(e^{-ig}-1)+e^{-ig}(v-1)\in H^s,\quad 1+w=e^{i(f-g)},\quad \Rea(1+w)\ge 1/\sqrt2.
\end{equation}
Let $\chi$ be a smooth cutoff supported in the right half-plane, equal to one on $\{e^{i\alpha}:|\alpha|\le\pi/4\}$. Put
\[
 A(z)=\chi(1+z)\operatorname{Arg}(1+z),\qquad A(0)=0,
\]
extending $A$ by zero outside its domain. By \eqref{wapproximation}, we know that $f-g=A(w)$.  Hence we can apply  the composition estimate in \cite{BCD,RS} to obtain
\[
 \|f-g\|_{H^s}=\|\operatorname{Arg}(1+w)\|_{H^s} \le C_s\|w\|_{H^s}<\infty.
\]
Together with $g\in C_c^\infty$, this proves $f\in H^s$. If $\widetilde f$ is another such phase, then $f-\widetilde f$ is continuous and takes values in $2\pi\Z$. It is constant on $\R$, and the only constant in $L^2(\R)$ is zero.

\proofstep{3}{Comparison of nearby maps.}
We fix $u_*=u_\infty B_de^{if_*}$ and take $u_1,u_2$ in a small $H^s$ neighborhood of $u_*$. For $j=1,2$, we set $w_j=\overline{u_*}u_j-1$. By using
\[w_j=\overline{u_*}(u_{j}-u_{*})\]
 and Sobolev embedding, we can choose the neighborhood so that 
\[
 \|w_j\|_{H^s}\le C_*\|u_j-u_*\|_{H^s}, \quad \|w_j\|_\infty<1/2.
\]
Since $1+w_j$ stays in an arc about $1$, its degree is zero and $\operatorname{Arg}(1+w_j)\in H^s$. The identity $u_j=u_*(1+w_j)$ and  Step~2 imply
\[
 \deg u_j=\deg u_*=d,\quad f_j=f_*+\operatorname{Arg}(1+w_j).
\]

Integrating the derivative of the logarithm on the segment from $1+w_2$ to $1+w_1$, we find
\[
 f_1-f_2=\Ima\!\left((w_1-w_2)\int_0^1\frac{\dd\rho}{1+w_2+\rho(w_1-w_2)}\right).
\]
Since
\[
 \|(1-\rho)w_2+\rho w_1\|_\infty \le(1-\rho)\|w_2\|_\infty+\rho\|w_1\|_\infty<1/2,
\]
The segment stays in the same disk about $1$.
Therefore, the denominator  has modulus at least $1/2$. We apply the composition estimate to $z\mapsto(1+z)^{-1}-1$, which vanishes at zero. The uniform $H^s$ bound on $w_1,w_2$ yields
\[
 \sup_{0\le\rho\le1} \left\|\frac{1}{1+w_2+\rho(w_1-w_2)}-1\right\|_{H^s}\le C_*.
\]
Thus 
\[\int_0^1\frac{1}{1+w_2+\rho(w_1-w_2)}\dd\rho=1+Q(x),\]
where $Q(x)$ is a bounded $H^s$ function. By the  identity $w_1-w_2=\overline{u_*}(u_1-u_2)$, we obtain
\[
 \|f_1-f_2\|_{H^s} \le C_*\|w_1-w_2\|_{H^s}\le C_*\|u_1-u_2\|_{H^s}.
\]

Conversely, for $\|f\|_{H^s}+\|g\|_{H^s}\le R$, we have
\[
 e^{if}-e^{ig}=i(f-g)\int_0^1e^{i(g+\rho(f-g))}\dd\rho.
\]
Note that $\|g+\rho(f-g)\|_{H^s}\le R$ for $0\le\rho\le1$. Thus $e^{i(g+\rho(f-g))}-1$ is bounded in $H^s$ uniformly in $\rho$. Multiplying first by $f-g$ and then by $u_\infty B_d$, we obtain
\[
 \|u_\infty B_de^{if}-u_\infty B_de^{ig}\|_{H^s}\le C_{d,s,R}\|f-g\|_{H^s}.
\]
If $\|u_j-u_*\|_{H^s}<\delta$, then
\[
 \|f_j\|_{H^s}\le\|f_*\|_{H^s}+C_*\delta,\quad j=1,2.
\]
We may therefore take $R=2(\|f_*\|_{H^s}+C_*\delta)$ in the converse estimate. This proves the two inequalities with a common constant.

\proofstep{4}{Regularity along a path.}
By Step~3, $f\in C([0,T];H^s)$ and the degree is constant along any continuous $H^s$ path. Suppose in addition that $u-u_\infty\in L^2([0,T];H^1)$. At almost every $t$ the lift constructed at order one agrees with $f(t)$ by uniqueness. Thus
\[
 u_x=iu(\Theta_d'+f_x),\quad f_x=\Ima(\bar u u_x)-\Theta_d'.
\]
It follows that
\[
 \int_0^T\|f(t)\|_{H^1}^2\dd t \le T\sup_{0\le t\le T}\|f(t)\|_2^2+2\int_0^T\|u_x(t)\|_2^2\dd t+2T\|\Theta_d'\|_2^2.
\]
This proves the assertion for paths.

Finally, let $r=s+1/2$ and $\|f\|_\infty\le M$. By \cite{BCD,RS},
\[
 \|e^{if}-1\|_{H^r}\le C_{r,M}\|f\|_{H^r}.
\]
Since $B_de^{if}-1=(B_d-1)+B_d(e^{if}-1)$, we obtain
\[
 \|B_de^{if}-1\|_{H^r} \le \|B_d-1\|_{H^r}+C_{d,r}\|e^{if}-1\|_{H^r}\le C_{d,r,M}(1+\|f\|_{H^r}).
\]
This proves \eqref{Hscomp}.
\end{proof}

\subsection{Real phases at \texorpdfstring{$s=1/2$}{s = 1/2}}
At the critical order $s=1/2$, the Poisson extension of $u$ can vanish in the upper half-plane. On smooth bounded domains, Brezis and Nirenberg~\cite[Theorem~A3.2]{BN2} showed that
the harmonic extension of circle-valued VMO data stays uniformly close to $\Sone$ near the boundary. In the upper half-plane, we first show that it is bounded away from zero in a strip adjacent to the boundary. The width of the strip can be chosen uniformly for $H^{1/2}$ data close to $u$.

\begin{lemma}\label{halfLift}
Every circle-valued $u$ with $u-u_\infty\in H^{1/2}$ has a unique representation
\[
 u=u_\infty B_de^{if},\quad d\in\Z,\quad f\in H^{1/2}(\R;\R).
\]
For all sufficiently small \(y>0\), the Poisson extension \(P_yu\) is nowhere zero and
\[
d=\deg\left(\frac{P_yu}{|P_yu|}\right).
\]
Denote this common value by \(\deg u\). If \(u\) extends continuously to the one-point compactification of \(\mathbb R\), then \(d\) agrees with the usual degree of this extension.

For fixed $u_\infty$, the degree is locally constant in $H^{1/2}$ and the map $u-u_\infty\mapsto f$ is continuous in $H^{1/2}$. Conversely, for fixed $d$, the map $f\mapsto u_\infty B_de^{if}-u_\infty$ is continuous from real $H^{1/2}$ to complex $H^{1/2}$.

Along every path with $u-u_\infty\in C([0,T];H^{1/2})$, the degree is constant. For $T<\infty$ we also have
\[
 u-u_\infty\in C([0,T];H^{1/2})\cap L^2([0,T];H^1)\quad\Longrightarrow\quad f\in C([0,T];H^{1/2})\cap L^2([0,T];H^1).
\]
\end{lemma}
\begin{proof}
We use $y$ for the height in the upper half-plane. 

\proofstep{1}{A common strip for nearby maps.} We set $v=u-u_\infty$ and
\[
  V(x,y)=P_yu(x)=u_\infty+(p_y*v)(x).
\]
Since $p_y$ is a probability density and $|u|=1$, we have $|V|\le1$. To obtain a lower bound, we measure the oscillation of a function about its Poisson average by
\[
 \operatorname{Var}_y(u)(x) =\frac12\iint_{\R^2}p_y(z)p_y(w)|u(x-z)-u(x-w)|^2\dd z\dd w.
\]
Expanding the square yields $\operatorname{Var}_y(u)=P_y(|u|^2)-|P_yu|^2$. In particular,
\begin{equation}\label{variance}
 1-|V(x,y)|^2=\operatorname{Var}_y(u)(x).
\end{equation}

 Since
\[
 p_y(z)p_y(w)|z-w|^2 \le\frac{2y^2(z^2+w^2)}{\pi^2(y^2+z^2)(y^2+w^2)}\le\frac4{\pi^2},
\]
we obtain $\sup_x\operatorname{Var}_y(u)(x)\le C[u]_{1/2}^2$ by translating both variables. Note that this estimate is uniform in $y$. On the other hand, recall that \[
\operatorname{Var}_y(u)(x)
=\min_{c\in\mathbb C}\int_{\mathbb R}
p_y(z)\,|u(x-z)-c|^2\,dz .
\]
Choosing $c=u(x)$, we obtain
\[
\operatorname{Var}_y(u)(x)
\leq \int_{\mathbb R}
p_y(z)\,|u(x-z)-u(x)|^2\,dz .
\]
Moreover, since
\[
p_y(z)=\frac{y}{\pi(y^2+z^2)}
\leq \frac{y}{\pi z^2},
\]
it follows that
\[
\operatorname{Var}_y(u)(x)
\leq \frac{y}{\pi}\int_{\mathbb R}
\frac{|\Delta_z u(x)|^2}{z^2}\,dz .
\]
By \eqref{hardy}, we have
\[
 \operatorname{Var}_y(u)(x)\le\frac{4y}{\pi}\|u'\|_2^2.
\]

For a function $\tilde{u}$, we write
\[
\widetilde{u}
=u_\infty+g+(v-g)+(\widetilde{u}-u),
\qquad
v=u-u_\infty .
\]
 Applying the triangle inequality to $\widetilde u-u$, $v-g$ and $g$, we obtain
\[
 \sup_x\operatorname{Var}_y(\widetilde u)(x)^{1/2} \le C\bigl([\widetilde u-u]_{1/2}+[v-g]_{1/2}+\sqrt y\,\|g'\|_2\bigr).
\]
Choose $g$ by density, and then choose $\delta,\varepsilon>0$ such that
\[
 C\bigl(\delta+[v-g]_{1/2}+\sqrt\varepsilon\,\|g'\|_2\bigr)\le 1/\sqrt2 .
\]
 Whenever $\|\widetilde u-u\|_{H^{1/2}}<\delta$, we get from \eqref{variance} that
\[
 |P_y\widetilde u(x)|\ge1/\sqrt2 \quad(x\in\R,\ 0<y\le\varepsilon).
\]

\proofstep{2}{The phase on the strip and its trace.}
Set $S=\R\times(0,\varepsilon)$ and $U=V/|V|$. The map $U$ is well defined by Step 1. For $0<\delta<\varepsilon$,
\[
 \sup_{y\ge\delta,\,\xi\in\R}(1+\xi^2)e^{-y|\xi|}<\infty,
\]
hence $V-u_\infty\in C([\delta,\varepsilon];H^2)$.
The map $z\mapsto z/|z|$ is smooth on a neighborhood of the annulus $1/\sqrt2\le |z|\le1$ and fixes $u_\infty$. We apply the composition estimate to $z\mapsto z/|z|$, then
\[
 U-u_\infty\in C([\delta,\varepsilon];H^2).
\]
By Lemma~\ref{Hsphase},
\[
 \deg U(\cdot,y)=\deg U(\cdot,\varepsilon)=:d.
\]
 Since $\delta$ is arbitrary, the same integer works for all $0<y\le\varepsilon$. At the upper boundary we write
\[
 U(x,\varepsilon)=u_\infty B_d(x)e^{if_\varepsilon(x)}.
\]

 Set
\[
 F(x,y)=f_\varepsilon(x) -\int_y^\varepsilon\Ima\!\left(\frac{V_r(x,r)}{V(x,r)}\right)\dd r.
\]
Since $V$ is smooth and $|V|\ge1/\sqrt2$ on $S$, this integral is well defined for $0<y\le\varepsilon$. Differentiation of $V=|V|U$ yields
\[
 \frac{V_y}{V}=\frac{\partial_y|V|}{|V|}+\bar U U_y,\quad \Rea(\bar U U_y)=\tfrac12\partial_y|U|^2=0.
\]
It follows that
\[
 \bar U U_y=i\Ima\!\left(\frac{V_y}{V}\right)=iF_y,\quad\partial_y(e^{-iF}U)=e^{-iF}(U_y-iUF_y)=0.
\]
The second identity yields the value at $y=\varepsilon$ determines the product on every vertical line:
\[
 e^{-iF(x,y)}U(x,y) =e^{-if_\varepsilon(x)}U(x,\varepsilon)=u_\infty B_d(x).
\]
Differentiating $V=|V|u_\infty B_de^{iF}$ in $x$ and $y$, we find
\begin{equation}\label{Fderivatives}
 F_x=\Ima\!\left(\frac{V_x}{V}\right)-\Theta_d',\quad F_y=\Ima\!\left(\frac{V_y}{V}\right).
\end{equation}

We next show  $F\in H^1(S)$. By Plancherel's identity for $V(\cdot,y)-u_\infty=P_yv$, we can compute the Dirichlet integral of $V$ explicitly. Since $V_{x}$ and $V_{y}$ have Fourier multipliers $i\xi e^{-y|\xi|}$ and $-|\xi|e^{-y|\xi|}$ respectively,
\[
 \int_0^\varepsilon 2|\xi|^2 e^{-2y|\xi|}\dd y =|\xi|(1-e^{-2\varepsilon|\xi|})\le|\xi|.
\]
Therefore,
\begin{equation}\label{stripE}
 \int_0^\varepsilon
   \bigl(\|V_x(\cdot,y)\|_2^2+\|V_y(\cdot,y)\|_2^2\bigr)\dd y\le\|\Lambda^{1/2}v\|_2^2.
\end{equation}
By Step~1, the factor $1/V$ is bounded by $\sqrt2$. \eqref{Fderivatives} and the defining integral for $F$ now yield
\[
 \begin{aligned}
 \|\nabla F\|_{L^2(S)} &\le\sqrt2\,\|\nabla V\|_{L^2(S)}+\sqrt\varepsilon\,\|\Theta_d'\|_2,\\
 \sup_{0<y\le\varepsilon}\|F(\cdot,y)\|_2 &\le\|f_\varepsilon\|_2+\sqrt\varepsilon\,\|F_y\|_{L^2(S)}.
 \end{aligned}
\]
The second inequality follows by Cauchy--Schwarz in $y$. Thus $F\in H^1(S)$. 

Denoting the trace of $F$ at $y=0$ by $f$, we obtain from the trace theorem \cite{AF} and the fundamental theorem of calculus
\[
 \|f\|_{H^{1/2}}\le C_\varepsilon\|F\|_{H^1(S)},\quad \|F(\cdot,y)-f\|_2\le\sqrt y\,\|F_y\|_{L^2(S)}.
\]
To identify the trace, we use $|u|=1$ and
\begin{equation}\label{20270104}
 |U-V|=\bigl|1-|V|\bigr|\le |u-V|,\quad |U-u|\le2|V-u|.
\end{equation}
Using $U=u_\infty B_de^{iF}$ and $|e^{iF}-e^{if}|\le|F-f|$, we obtain
\[
 \begin{aligned}
 \|u-u_\infty B_de^{if}\|_2 &\le \|u-U(\cdot,y)\|_2+\|e^{iF(\cdot,y)}-e^{if}\|_2\le 2\|P_yv-v\|_2+\sqrt y\,\|F_y\|_{L^2(S)}\longrightarrow0.
 \end{aligned}
\]
This proves the asserted representation almost everywhere on $\R$.

\proofstep{3}{Dependence on the boundary map.}
Suppose $u_n-u\to0$ in $H^{1/2}$ with $u_\infty$ fixed. For all large $n$, Step~1 supplies a common strip. We denote the corresponding functions by $V_n,U_n,F_n$. At $y=\varepsilon$, smoothing and the bound $|V_n|\ge1/\sqrt2$ yield
\[
 \|U_n(\cdot,\varepsilon)-U(\cdot,\varepsilon)\|_{H^2} \longrightarrow0.
\]
By Lemma~\ref{Hsphase}, $d_n=d$ for large $n$ and $f_{n,\varepsilon}\to f_\varepsilon$ in $H^2$. The degree is independent of the strip since any two such strips overlap. Thus the degree is locally constant in $H^{1/2}$. 

The terms involving $\Theta_d'$ cancel. Thus, for $\partial=\partial_x$ or $\partial_y$,
\[
 \begin{aligned}
 |\partial F_n-\partial F| &\le\left|\frac{\partial V_n-\partial V}{V_n}\right| +|\partial V|\left|\frac1{V_n}-\frac1V\right|\le\sqrt2\,|\partial(V_n-V)|+2|V_n-V|\,|\partial V|.
 \end{aligned}
\]
Applying \eqref{stripE} to $u_n-u$, the first term tends to zero in $L^2(S)$. For the second term we use
\[
 \|V_n(\cdot,y)-V(\cdot,y)\|_\infty \le\|p_y\|_2\|u_n-u\|_2\longrightarrow0
\]
for every fixed $y>0$. Since $|V_n-V|\le2$ and $\partial V\in L^2(S)$, we conclude by dominated convergence that $\partial F_n\to\partial F$ in $L^2(S)$.

The values at $y=\varepsilon$ fix the constants of integration. Indeed, integration in $y$ yields
\[
 \|F_n-F\|_{L^2(S)} \le\sqrt\varepsilon\,\|f_{n,\varepsilon}-f_\varepsilon\|_2+\varepsilon\|\partial_y(F_n-F)\|_{L^2(S)}.
\]
Thus $F_n\to F$ in $H^1(S)$. For the traces $f_n$ and $f$, the common strip keeps the trace constant independent of $n$, so
\[
 \|f_n-f\|_{H^{1/2}}\le C_\varepsilon\|F_n-F\|_{H^1(S)} \longrightarrow0.
\]

\proofstep{4}{Continuity of exponentiation.}
For a real $g\in H^{1/2}$, the inequality $|e^{ia}-e^{ib}|\le|a-b|$ implies $e^{ig}-1\in H^{1/2}$. Now let $g_n\to g$ in $H^{1/2}$ and put $h_n=g_n-g$. We have $\|e^{ig_n}-e^{ig}\|_2\le\|h_n\|_2$. For the seminorm we take increments of $e^{ig_n}-e^{ig}=(e^{ih_n}-1)e^{ig}$ and obtain
\[
 \begin{aligned}
 \Delta_z(e^{ig_n}-e^{ig})(x) & =(e^{ih_n(x)}-1)\Delta_z(e^{ig})(x)+e^{ig(x-z)}\Delta_z(e^{ih_n})(x).
 \end{aligned}
\]
It follows that
\[
 \begin{aligned}
 |\Delta_z(e^{ig_n}-e^{ig})(x)| & \le|\Delta_z h_n(x)|+|e^{ih_n(x)}-1|\,|\Delta_z g(x)|,\\
 [e^{ig_n}-e^{ig}]_{1/2}^2 & \le 2[h_n]_{1/2}^2+2\iint_{\R^2}|e^{ih_n(x)}-1|^2\frac{|\Delta_z g(x)|^2}{|z|^2}\dd x\dd z\\
 &\le2[h_n]_{1/2}^2+4\iint_{\R^2}\frac{|\Delta_z g(x)|^2}{|z|^2}\dd x\dd z.
 \end{aligned}
\]
The first term tends to zero. The integrand in the second term is bounded by $4[g]_{1/2}^2$. Every subsequence of $h_n$ has a further subsequence converging to zero almost everywhere. Along this further subsequence the integral tends to zero by dominated convergence. Hence the integral tends to zero along the full sequence. Since $B_d$ and $B_d'$ are bounded, the product estimate in \cite{BCD,RS} gives
\[
 \|B_d(e^{ig_n}-e^{ig})\|_{H^{1/2}}\le C_d\|e^{ig_n}-e^{ig}\|_{H^{1/2}}\longrightarrow0.
\]

\proofstep{5}{Identification of the degree and uniqueness.}
If $u$ extends continuously to the compactified line, then it is uniformly continuous on $\R$. For every $\delta>0$ we have
\[
 \|P_yu-u\|_\infty \le\sup_{|z|\le\delta}\|\Delta_z u\|_\infty+2\int_{|z|>\delta}p_y(z)\dd z\le\sup_{|z|\le\delta}\|\Delta_z u\|_\infty+\frac{4y}{\pi\delta}.
\]
We first choose $\delta$ small and then let $y\downarrow0$. Thus \eqref{20270104} gives\[\|U(\cdot,y)-u\|_\infty\le2\|P_yu-u\|_\infty\to0.\] For small $y$, the quotient $\bar u U(\cdot,y)$ stays in the right half-plane and has degree zero. Consequently,
\[
\deg U(\cdot,y)
=\deg u+\deg\bigl(\bar u\,U(\cdot,y)\bigr)
=\deg u .
\]
This shows that the degree defined through the Poisson extension in
Step~2 agrees with the usual degree of a continuous map.

We next consider any representation $u=u_\infty B_ke^{ig}$ with $k\in\Z$ and real $g\in H^{1/2}$. By Step~4, the path
\[
 u_\rho=u_\infty B_ke^{i\rho g},\quad 0\le\rho\le1,
\]
is continuous in $u_\infty+H^{1/2}$. Its degree is locally constant by Step~3 and hence constant on $[0,1]$. We obtain
\[
 d=\deg u=\deg(u_\infty B_k)=k.
\]
Thus two representations must have the same integer. Their phases $f,g$ satisfy
\[
 e^{if}=e^{ig}\quad\Longrightarrow\quad h=\frac{f-g}{2\pi}\in H^{1/2}(\R;\R),\quad h(x)\in\Z \quad\text{a.e.}
\]
By Brezis~\cite[Corollary~1, $p=2$]{Brezis}, $h$ is constant a.e. on every bounded interval. These constants agree on nested intervals. Since $h\in L^2(\R)$, the constant is zero. Thus $f=g$ a.e., and the trace constructed in Step~2 is independent of the strip.

\proofstep{6}{Regularity along a path.}
We now return to the time variable $t$. If $u-u_\infty$ is continuous in $H^{1/2}$ on $[0,T]$, then Step~3 and uniqueness imply that $d$ is constant and $f\in C([0,T];H^{1/2})$. If also $u-u_\infty\in L^2([0,T];H^1)$, then at almost every time Lemma~\ref{Hsphase} supplies an $H^1$ phase. By Step~5 it equals $f(t)$. At those times we have
\[
 f_x=\Ima(\bar u u_x)-\Theta_d',\quad \|f_x(t)\|_2\le\|u_x(t)\|_2+\|\Theta_d'\|_2.
\]
Since $\sup_{0\le t\le T}\|f(t)\|_2<\infty$, integration of the squared bound proves $f\in L^2([0,T];H^1)$.
\end{proof}

\section{Estimates for the phase equation}\label{degEst}
We fix the degree $d$ and use the representations
\[
 u_0=u_\infty B_de^{if_0},\quad u(t)=u_\infty B_de^{if(t)}
\]
from Section~\ref{phases}. If $u_0=u_\infty e^{if_0}$ with $f_0\in H^s(\R;\R)$, $s\ge1/2$, then $\deg u_{0}=0$ by Section~\ref{phases}. 

In this section, our main objective  is to derive an equation for $f$ and to determine which norms of $f$ control its nonlinear term. 

For the moment assume that the phase is smooth and write
\[
 u=e^{i\theta},\quad \theta=\theta_\infty+\Theta_d+f,\quad e^{i\theta_\infty}=u_\infty .
\]
Taking the imaginary part of \eqref{flow} after multiplication by $\bar u$, we obtain
\begin{equation}\label{phase}
 \theta_t(x)+\frac1\pi\PV\int_\R\frac{\sin(\theta(x)-\theta(y))}{|x-y|^2}\dd y=0.
\end{equation}
Here we have used
\[
 \Ima(\bar u u_t)=\theta_t,\quad \Ima\bigl(\overline{u(x)}(u(x)-u(y))\bigr)=\sin(\theta(x)-\theta(y)).
\]

\subsection{The real phase equation}
We set $\Theta=\Theta_d$ and first take $f\in H^2(\R;\R)$. With $\Delta_z v(x)=v(x)-v(x-z)$, the substitution $z=x-y$ transforms \eqref{phase} into
\[
 f_t(x)+\frac1\pi\PV\int_\R \frac{\sin(\Delta_z\Theta+\Delta_z f)}{z^2}\dd z=0.
\]
Since $B_d$ is stationary for \eqref{flow}, we have
\[
 \frac1\pi\PV\int_\R\frac{\sin(\Delta_z\Theta)}{z^2}\dd z=0.
\]
We subtract this identity to isolate the part that depends on $f$.

To separate the linear term $\Lambda f$, we put $F(q)=q-\sin q$, $c(q)=F'(q)=1-\cos q$ and
\begin{equation}\label{degN}
 G_z(f)=F(\Delta_z\Theta+\Delta_z f)-F(\Delta_z\Theta),\quad N_d(f)=\frac1\pi\int_\R G_z(f)\frac{\dd z}{z^2}.
\end{equation}
Since \[\sin(a+b)-\sin a=b-[F(a+b)-F(a)],\]
the tension in \eqref{split} satisfies
\[
 \begin{aligned}
 \tau
 &=\frac1\pi\PV\int_\R\frac{\sin(\Delta_z\Theta+\Delta_z f)-\sin(\Delta_z\Theta)}{z^2}\dd z\\
 &=\frac1\pi\PV\int_\R\frac{\Delta_z f}{z^2}\dd z -\frac1\pi\int_\R\frac{G_z(f)}{z^2}\dd z=\Lambda f-N_d(f).
 \end{aligned}
\]
Recall that  $\theta_\infty$ and $\Theta_d$ are fixed, $\theta_t=f_t=-\tau$, we have therefore reduced \eqref{phase} to
\begin{equation}\label{degEq}
 f_t+\Lambda f=N_d(f),\quad f(0)=f_0.
\end{equation}
Conversely, a smooth solution of \eqref{degEq} satisfies $u_t=iuf_t=-iu\tau$ for $u=u_\infty B_de^{if}$. Since $|u|=1$, we have $\Lambda u=(\Gamma(u)+i\tau)u$, and hence $u$ solves \eqref{flow}.

We explain the convergence of the integrals above. By the fundamental theorem of calculus,
\[
\Delta_z v(x)=\int_0^z v'(x-a)\,da =\int_{0}^{z}v'(x)+\bigl(v'(x-a)-v'(x)\bigr)\,da.
\]
Then
\begin{equation}\label{20261229}
\Delta_z v(x)
=zv'(x)+\int_0^z\bigl(v'(x-a)-v'(x)\bigr)\,da.
\end{equation}
For $v=\Theta+f$,  $v'\in H^1$, we have $v''\in L^2$. By the Cauchy--Schwarz inequality,
\[
|v'(x)-v'(x-r)|
=\left|\int_0^r v''(x-a)\,da\right|
\leq |r|^{1/2}\|v''\|_2 .
\]
Thus we can estimate the remainder by
\begin{equation*}
\begin{aligned}
\left|\int_0^z\bigl(v'(x-a)-v'(x)\bigr)\,da\right|
\leq
\left|\int_0^z |a|^{1/2}\|v''\|_2\,da\right|=\frac{2}{3}|z|^{3/2}\|v''\|_2 .
\end{aligned}
\end{equation*}
 The linear term in \eqref{20261229} is odd in $z$, and both remainders are integrable after division by $z^2$. The same argument applies to $\Theta$ and $f$ separately. For $|z|>1$, boundedness of the phases suffices.

The integral defining $N_d(f)$ is absolutely convergent. Indeed,
\begin{equation}\label{cancellation}
 G_z(f)=\Delta_z f\int_0^1 c\bigl(\Delta_z(\Theta+\lambda f)\bigr)\dd\lambda,\quad 0\le c(q)\le\min\{q^2/2,2\}.
\end{equation}
For $|z|\le1$ we have
\[
 |G_z(f)|\le \tfrac12 |z|^3\|f_x\|_\infty (\|\Theta'\|_\infty+\|f_x\|_\infty)^2.
\]
In the Sobolev estimates we retain two powers of $|z|$. This allows us to estimate the remaining increment in the highest norm of $f$.

For the Sobolev estimates below, it is convenient to set $r=\min\{|z|,1\}$. For $p=2$ or $\infty$, we record the elementary
increment bounds
\[
 \|\Delta_z v\|_p\le |z|\,\|v'\|_p,\quad \|\Delta_z v\|_p\le 2\|v\|_p
\]
whenever the norm on the right is finite. The same inequalities hold in $H^m$. For $d\ne0$ we have $\Theta\notin L^2$, but $\Theta'(x)=2d/(1+x^2)$ belongs to $H^m$ for every finite $m\ge0$. We therefore use
\[
 \Delta_z\Theta=\int_0^z\Theta'(\cdot-a)\dd a,\quad \|\Delta_z\Theta-\Delta_w\Theta\|_{H^m}\le |z-w|\,\|\Theta'\|_{H^m}.
\]
Thus for $f\in H^m$, $m\ge2$, both increments in \eqref{degN} depend continuously on $z$ in $H^m$.
\subsection{\texorpdfstring{$H^2$}{H2} estimates under a gradient bound}
Since $u_x=iu(\Theta'+f_x)$, we have
\[
 \|\Theta'+f_x\|_\infty=\|u_x\|_\infty .
\]
The next lemma derive  an estimate which is linear in $\|f\|_{H^2}$.
\begin{lemma}\label{degSlope}
For every real $f\in H^2$, the integral in \eqref{degN} converges absolutely in $H^2$, and
\begin{equation}\label{degBound}
 \|N_d(f)\|_{H^2}\le C_d\bigl(1+\|\Theta'+f_x\|_\infty^2\bigr)\|f\|_{H^2}.
\end{equation}
\end{lemma}
\begin{proof}
\proofstep{1}{The increments and their coefficients.}
We set
\[
 a=\Delta_z\Theta,\quad b=\Delta_z f,\quad X=a+b,\quad A=\|\Theta'+f_x\|_\infty,\quad D=\|f\|_{H^2},
\]
then $\|f_x\|_\infty\le A+\|\Theta'\|_\infty$. The increment bounds above and $H^1\subset L^\infty$ yield
\[
 \begin{aligned}
 \|b\|_{H^2}&\le2D,&
 \|b\|_\infty+\|b_x\|_2&\le CrD,
& \|b_x\|_\infty\le C_d(1+A).
 \end{aligned}
\]
Indeed, $\|b_x\|_2$ is bounded by $|z|\|f_{xx}\|_2$ for $|z|\le1$ and by $2\|f_x\|_2$ for $|z|>1$. Similarly, we can obtain
\[\|a_x\|_\infty+\|a_x\|_2+\|a_{xx}\|_2\le C_dr.\]

For $0\le\lambda\le1$, the angle $a+\lambda b$ lies between $a$ and $X$.
When $|z|\le1$, we have $|X|\le A|z|$ and $|a|\le\|\Theta'\|_\infty|z|$.  When $|z|>1$, we use $|c|\le2$ and $|\sin X|\le1$. Thus 
\[
 \|c(a+\lambda b)\|_\infty\le C_d(1+A^2)r^2,\quad \|\sin X\|_\infty\le C_d(1+A)r.
\]
Both $c$ and sine are Lipschitz with constant one, so
\[
 \|c(X)-c(a)\|_\infty+\|\sin X-\sin a\|_\infty \le 2\|b\|_\infty\le CrD.
\]

\proofstep{2}{The two spatial derivatives.}
Differentiating with respect to $x$, we obtain
\[
 \begin{aligned}
 G_z(f)&=b\int_0^1c(a+\lambda b)\dd\lambda=F(X)-F(a),\\
 \partial_xG_z(f)&=c(X)b_x+\bigl(c(X)-c(a)\bigr)a_x,\\
 \partial_x^2G_z(f)&=c(X)b_{xx}+\bigl(c(X)-c(a)\bigr)a_{xx}+\sin X\,b_x(b_x+2a_x)+(\sin X-\sin a)a_x^2.
 \end{aligned}
\]
These identities hold in $L^2$ by approximation in $H^2$. By the first line and Step~1,
\[
 \|G_z(f)\|_2\le\|b\|_2 \sup_{0\le\lambda\le1}\|c(a+\lambda b)\|_\infty\le C_d(1+A^2)r^2D.
\]
In the other two lines, the terms with $c(X)$ or $c(X)-c(a)$ satisfy, for $j=1,2$,
\[
 \begin{aligned}
 \|c(X)\partial_x^j b\|_2 &\le C_d(1+A^2)r^2D,\\
 \|\bigl(c(X)-c(a)\bigr)\partial_x^j a\|_2 &\le CrD\,\|\partial_x^j a\|_2\le C_dr^2D.
 \end{aligned}
\]
For the remaining two terms, we use
\[
 \begin{aligned}
 \|\sin X\,b_x(b_x+2a_x)\|_2 &\le\|\sin X\|_\infty\|b_x\|_2\bigl(\|b_x\|_\infty+2\|a_x\|_\infty\bigr)\le C_d(1+A)r\cdot rD\cdot(1+A),\\
 \|(\sin X-\sin a)a_x^2\|_2 &\le \|b\|_\infty\|a_x\|_\infty\|a_x\|_2\le C_dr^3D.
 \end{aligned}
\]
Since $r\le1$ and $(1+A)^2\le2(1+A^2)$, we conclude that
\[
 \|G_z(f)\|_{H^2}\le C_d(1+A^2)r^2D.
\]
Finally,
\[
\begin{aligned}
\int_{\mathbb R}
\frac{\|G_z(f)\|_{H^2}}{\pi|z|^2}\,dz
&\leq C_d(1+A^2)D
\int_{\mathbb R}\frac{r^2}{\pi z^2}\,dz\\
&=\frac{4C_d}{\pi}(1+A^2)D
<\infty .
\end{aligned}
\]
This proves that the integral converges absolutely in $H^2$ and yields \eqref{degBound}.
\end{proof}

\subsection{Higher Sobolev estimates for \texorpdfstring{$s\geq 2$}{s >= 2}}
The next estimate propagates higher regularity on every interval on which $\|f\|_{H^2}$ is bounded. 
\begin{lemma}\label{degHigh}
Let $2\le m<\infty$ and $K\ge1$. For real $f\in H^m$ with $\|f\|_{H^2}\le K$, the integral \eqref{degN} converges absolutely in $H^m$ and
\begin{equation}\label{degHighBd}
 \|N_d(f)\|_{H^m}\le C_{d,m}(K)\|f\|_{H^m}.
\end{equation}
Moreover, $N_d:H^m\to H^m$ is smooth and Lipschitz on bounded sets.
\end{lemma}
\begin{proof}
By \eqref{cancellation} and $1-\cos p=\tfrac12|e^{ip}-1|^2$, the integrand is a product of three increments, averaged in $\lambda$. We estimate one factor in $H^m$ and the other two in $L^\infty$.

\proofstep{1}{The Sobolev norms of the factors.}
As in the preceding proof, we put $a=\Delta_z\Theta$, $b=\Delta_z f$ and $r=\min\{|z|,1\}$. We set $D=\|f\|_{H^2}$ and $S=\|f\|_{H^m}$. Since $D\le K$ and $D\le S$, we have
\begin{equation}\label{lowHigh}
 D(1+S)\le(1+K)S.
\end{equation}
This elementary inequality will keep the bound linear in $S$.

For $p,q\in H^m$ and real $v\in H^m$ with $\|v\|_\infty\le M$, we have
\[
 \begin{aligned}
 \|pq\|_{H^m} &\le C_m\bigl(\|p\|_\infty\|q\|_{H^m} +\|q\|_\infty\|p\|_{H^m}\bigr),\\
 \|e^{iv}-1\|_{H^m}&\le C_m(M)\|v\|_{H^m}.
 \end{aligned}
\]
Here we have applied the product and composition estimates in \cite[Chapter~2]{BCD} and \cite{RS}. See also the commutator estimates of Kato and Ponce~\cite{KP}. 
The increment of the unknown phase satisfies
\[
 \|b\|_\infty\le CrD,\quad \|b\|_{H^m}\le2S.
\]

For the fixed phase, $\|\Delta_z\Theta\|_{H^m}$ may grow with $|z|$. On the other hand, notice that
\[
 \begin{aligned}
 e^{ia}-1 &= B_d(x)\overline{B_d(x-z)}-1= (B_d(x)-1)\overline{B_d(x-z)}+\overline{B_d(x-z)}-1.
 \end{aligned}
\]
Since translations preserve the $H^m$ norm of $B_d-1$, the product estimate implies 
\[\|e^{ia}-1\|_{H^m}\le C_{d,m}.\] Here we separate the constant part of $\overline{B_d(x-z)}$ before applying the estimate. For real $a$, we have
\[
|e^{ia}-1|\leq |a|,
\qquad
|e^{ia}-1|\leq 2.
\]
On the other hand,
\[
a=\Delta_z\Theta
=\int_0^z\Theta'(x-t)\,dt,
\]
and hence
\[
|a|\leq |z|\,\|\Theta'\|_\infty .
\]
Since
\[
\Theta'(x)=\frac{2d}{1+x^2},
\qquad
\|\Theta'\|_\infty=2|d|,
\]
we obtain
\[
\|e^{ia}-1\|_\infty
\leq
\min\{2|d|\,|z|,\,2\}
\leq C_d r.
\]

For $0\le\lambda\le1$ we now set
\[
 W_\lambda=e^{i(a+\lambda b)}-1=(e^{ia}-1)+e^{ia}(e^{i\lambda b}-1).
\]
 The estimates above yield
\[
 \begin{aligned}
 \|W_\lambda\|_\infty &\le\|e^{ia}-1\|_\infty+\|b\|_\infty\le C_d(K)r,\\
 \|W_\lambda\|_{H^m} &\le C_{d,m}\bigl(1+\|e^{i\lambda b}-1\|_{H^m}\bigr)\le C_{d,m}(K)(1+S).
 \end{aligned}
\]

\proofstep{2}{The estimate at order $m$.}
By \eqref{cancellation},
\[
 c(a+\lambda b)=\tfrac12 W_\lambda\overline{W_\lambda}, \quad G_z(f)=\tfrac12\int_0^1 bW_\lambda\overline{W_\lambda}\dd\lambda.
\]
We apply the product estimate to $bW_\lambda\overline{W_\lambda}$ twice. When the $H^m$ norm falls on $b$, both copies of $W_\lambda$ contribute a factor $r$. When it falls on $W_\lambda$ or its conjugate, we use $\|b\|_\infty\le CrD$ for the second factor of $r$. Thus
\[
 \begin{aligned}
 \|bW_\lambda\overline{W_\lambda}\|_{H^m} &\le C_m\bigl(\|b\|_{H^m}\|W_\lambda\|_\infty^2+\|b\|_\infty\|W_\lambda\|_\infty\|W_\lambda\|_{H^m}\bigr)\\
 &\le C_{d,m}(K)r^2\bigl(S+D(1+S)\bigr)\\
 &\le C_{d,m}(K)r^2S,
 \end{aligned}
\]
where we used \eqref{lowHigh} in the last line. Integration first in $\lambda$ and then against $\dd z/(\pi z^2)$ proves \eqref{degHighBd} and absolute convergence in $H^m$.

\proofstep{3}{Derivatives with respect to the phase.}
For the rest of this proof we work on a ball $\|f\|_{H^m}\le R$. The constants in the derivative estimates may depend on $R$. For fixed $z$ the map $f\mapsto G_z(f)$ is smooth on $H^m$. For $k\ge1$,
\[
 D^kG_z(f)[h_1,\ldots,h_k] =F^{(k)}(X)\prod_{j=1}^k\Delta_z h_j,\quad X=a+b.
\]
We first take $\|h_j\|_{H^m}\le1$ and denote $P:=\prod_{j=1}^k\Delta_z h_j$. Since \(m\ge2\), the Sobolev embedding \(H^{m-1}\hookrightarrow L^\infty\) holds. Hence for each $j$, $\Delta_z h_j$ has $L^\infty$ norm at most $Cr$ and $H^m$ norm at most $2$. Applying the product estimate to successive factors, we obtain
\[
 \|P\|_\infty\le C_kr^k,\quad \|P\|_{H^m}\le C_{m,k}r^{k-1}.
\]
In the second inequality each summand places exactly one increment in $H^m$ and all other increments in $L^\infty$.

The first two derivatives of $F$ require separate estimates. By Step~1 and the identities $c(X)=|W_1|^2/2$, $\sin X=\Ima W_1$,
\[
 \begin{aligned}
 \|c(X)\|_\infty&\le Cr^2,& \|c(X)\|_{H^m}&\le Cr,\\
 \|\sin X\|_\infty&\le Cr,& \|\sin X\|_{H^m}&\le C.
 \end{aligned}
\]
Here and below $C$ may depend on $d,m,R$ and $k$. We can now see the two powers of $r$ in each case.
\begin{enumerate}
\item For $k=1$, we have $F'(X)=c(X)$, so
\[
 \|c(X)P\|_{H^m} \le C\bigl(r^2\|P\|_{H^m}+r\|P\|_\infty\bigr)\le Cr^2.
\]
\item For $k=2$, we have $F''(X)=\sin X$, so
\[
 \|\sin X\,P\|_{H^m}\le C\bigl(r\|P\|_{H^m}+\|P\|_\infty\bigr)\le Cr^2.
\]
\item For $k\ge3$, the coefficient $F^{(k)}(X)$ is a signed sine or cosine. Since $\cos X=1-c(X)$, each coefficient is a bounded multiplier on $H^m$. Hence
\[
 \|F^{(k)}(X)P\|_{H^m}\le C\|P\|_{H^m}\le Cr^{k-1}\le Cr^2.
\]
\end{enumerate}
By multilinearity we have proved
\begin{equation}\label{varBound}
 \|D^kG_z(f)[h_1,\ldots,h_k]\|_{H^m}\le C_{d,m,R,k}\min\{|z|^2,1\}\prod_{j=1}^k\|h_j\|_{H^m}.
\end{equation}

\proofstep{4}{Differentiation under the integral.}
We put $\mathcal L_0=N_d$ and, for $k\ge1$, define
\[
 \mathcal L_k(f)[h_1,\ldots,h_k]=\frac1\pi\int_\R D^kG_z(f)[h_1,\ldots,h_k]\frac{\dd z}{z^2}.
\]
For fixed directions the numerator is continuous in $z$ with values in $H^m$. By \eqref{varBound},
\[
  \int_{\mathbb R}
  \left\|D^kG_z(f)[h_1,\dots,h_k]\right\|_{H^m}
  \frac{dz}{z^2}
  \le C_{d,m,R,k}
  \left(\prod_{j=1}^k\|h_j\|_{H^m}\right)
  \int_{\mathbb R}\frac{\min\{|z|^2,1\}}{z^2}\,dz
  <\infty.
\]
Thus the integral converges absolutely in \(H^m\), and \(\mathcal L_k(f)\)
is a bounded \(k\)-linear map for $k\geq 1$.

For \(k\ge 0\), we define
\[
  \|\mathcal L_k(f)\|_{\mathrm{op}}
  :=
  \sup_{\substack{\|h_j\|_{H^m}\le1\\1\le j\le k}}
  \left\|\mathcal L_k(f)[h_1,\dots,h_k]\right\|_{H^m}.
\]
If $k=0$ the norm is the $H^m$ norm. If $k\geq 1$, the finiteness of this quantity is equivalent to the boundedness of
\(\mathcal L_k(f)\) as a \(k\)-linear map.

We now prove by induction that $D^kN_d=\mathcal L_k$ for every $k\ge0$. For $k=0$, we use $D^0G_z=G_z$. 

Suppose we have proved the claim for $k$. We fix $k$ directions of norm at most one and suppress them in the following formulas. For $f$ and $f+h$ in the ball of radius $R$, the entire segment between them lies in the same ball. Applying Taylor's formula on this segment, we obtain
\[
 \begin{aligned}
 &D^kG_z(f+h)-D^kG_z(f)-D^{k+1}G_z(f)[h]=\int_0^1(1-\lambda) D^{k+2}G_z(f+\lambda h)[h,h]\dd\lambda.
 \end{aligned}
\]
The derivative bound \eqref{varBound} therefore gives
\[
  \left\|
  D^kG_z(f+h)-D^kG_z(f)-D^{k+1}G_z(f)[h]
  \right\|_{H^m}
  \le Cr^2\|h\|_{H^m}^2.
\]
Similarly, the fundamental theorem of calculus gives
\[
  D^kG_z(f+h)-D^kG_z(f)
  =\int_0^1D^{k+1}G_z(f+\lambda h)[h]\,d\lambda,
\]
and hence
\[
  \left\|D^kG_z(f+h)-D^kG_z(f)\right\|_{H^m}
  \le Cr^2\|h\|_{H^m}.
\]
Integrating both bounds against $\dd z/(\pi z^2)$ before taking the supremum over the unit directions, we obtain
\[
 \begin{aligned}
 \|\mathcal L_k(f+h)-\mathcal L_k(f)\|_{\mathrm{op}} &\le C\|h\|_{H^m},\\
 \|\mathcal L_k(f+h)-\mathcal L_k(f)-\mathcal L_{k+1}(f)[h,\cdot]\|_{\mathrm{op}} &\le C\|h\|_{H^m}^2.
 \end{aligned}
\]
The first estimate shows that every \(\mathcal L_k\) is continuous on the
ball. For \(k=0\), it also shows that \(N_d\) is Lipschitz on the ball. The
second estimate gives $ D\mathcal L_k=\mathcal L_{k+1}$.
Starting from \(\mathcal L_0=N_d\), induction yields
\(D^kN_d=\mathcal L_k\) for every \(k\ge1\). Since each \(\mathcal L_k\) is
continuous, \(N_d\) is smooth on \(H^m\). Finally, every bounded set is
contained in a ball, so \(N_d\) is Lipschitz on bounded sets.
\end{proof}

\subsection{Nonlinear estimates for \texorpdfstring{$0\le s\le1$}{0 <= s <= 1}} For $f\in H^1$, we cannot rely on the $L^\infty$ increment bounds used
in the preceding sections. Instead, we estimate the integral kernel in
$L^2$ by means of Lemma 2.1. 

We take locally absolutely continuous real functions $v,w,h$ with $v',w',h'\in L^2$. In a kernel we use $\delta v=v(x)-v(y)$ and similarly for $w,h$. By Cauchy--Schwarz and \eqref{hardy},
\[
 \begin{aligned}
 \frac1\pi\int_\R\frac{|\delta v\,\delta h|}{|x-y|^2}\dd y &\le\frac1\pi
 \left(\int_\R\frac{|\delta v|^2}{|x-y|^2}\dd y\right)^{1/2} \left(\int_\R\frac{|\delta h|^2}{|x-y|^2}\dd y\right)^{1/2}\le\frac4\pi\|v'\|_2\|h'\|_2.
 \end{aligned}
\]
Only the derivatives of $v$ and $h$ occur on the right. This is important when $v=\Theta+f$ and $d\ne0$.

We apply this calculation to the coefficient $c=F'$. Since $c$ is even, $c(\delta v)$ is symmetric in $x,y$. The inequalities
\[
 0\le c(p)\le\tfrac12 p^2,\quad |c(p)-c(q)|\le (|p|+|q|)|p-q|
\]
imply, in the notation of Lemma~\ref{kernels},
\begin{align}
 M_{c(\delta v)}&\le C\|v'\|_2^2,\label{row}\\
 M_{c(\delta v)-c(\delta w)}
 &\le C(\|v'\|_2+\|w'\|_2)\|v'-w'\|_2.\label{rowDiff}
\end{align}
Here in \eqref{rowDiff}, we used the product bound for $\delta v\,\delta(v-w)$ and $\delta w\,\delta(v-w)$.

The next lemma estimates the difference of two nonlinear terms in $H^s$ for $0\leq s<1$. 

\begin{lemma}\label{Hsnonlin}
For the continuous representative of each real $f\in H^1$, the integral \eqref{degN} converges absolutely at every $x$ and defines a function $N_d(f)\in H^1$. The map $N_d:H^1\to H^1$ is locally Lipschitz. For $0\le s\le1$ and real $f,g\in H^1$, we have
\begin{equation}\label{Hsdiff}
 \|N_d(f)-N_d(g)\|_{H^s} \le C_s\bigl(\|\Theta_d'\|_2+\|f'\|_2+\|g'\|_2\bigr)^2\|f-g\|_{H^s}.
\end{equation}
In particular,
\begin{equation}\label{Hsbound}
 \|N_d(f)\|_{H^s} \le C_{d,s}(1+\|f\|_{H^1}^2)\|f\|_{H^s}.
\end{equation}
\end{lemma}
\begin{proof}
\proofstep{1}{The linear operator on $L^2$.}
For $v$ as above we set
\[
 L_vh=T_{c(\delta v)}h =\frac1\pi\int_\R\frac{c(\delta v)\,\delta h}{|x-y|^2}\dd y.
\]
For $h\in L^2$ the integral converges absolutely almost everywhere by \eqref{row} and Lemma~\ref{kernels}. We have
\begin{equation}\label{Lend}
 \|L_vh\|_2\le C\|v'\|_2^2\|h\|_2.
\end{equation}
Applying the same lemma to the difference of the two coefficients in \eqref{rowDiff}, we obtain
\[
 \|(L_v-L_w)h\|_2 \le C(\|v'\|_2+\|w'\|_2)\|v'-w'\|_2\|h\|_2.
\]

\proofstep{2}{The weak derivative of $L_vh$.}
We take real $h\in H^1$. Our aim is to prove
\[
 (L_vh)'=L_vh'+T_{\sin(\delta v)\,\delta h}v'.
\]
The first term comes from translating $h$. The second comes from translating $v$ inside the coefficient $c(\delta v)$. Both terms make sense in $L^2$. 

For fixed $\eta\ne0$ write $\widetilde v=v(\cdot-\eta)$ and $\widetilde h=h(\cdot-\eta)$. Put $D_\eta v=(v-\widetilde v)/\eta$ and define $D_\eta h$ analogously. We have
\[
 D_\eta v=\int_0^1v'(\cdot-\lambda\eta)\dd\lambda \longrightarrow v'\quad\text{in }L^2
\]
by continuity of translations of $v'$. This argument requires only $v'\in L^2$. It applies to $h$ as well.

The simultaneous translation of $x$ and $y$ leaves $x-y$ unchanged. Thus $(L_vh)(\cdot-\eta)=L_{\widetilde v}\widetilde h$ and
\[
 D_\eta(L_vh)=L_{\widetilde v}D_\eta h+\frac{(L_v-L_{\widetilde v})h}{\eta}.
\]
Since $D_\eta h\to h'$ and $\widetilde v'\to v'$ in $L^2$, the first term tends to $L_vh'$ in $L^2$ by Step~1. For the second term we use $c'=\sin$ to obtain
\[
 \begin{aligned}
 \frac{c(\delta v)-c(\delta \widetilde v)}{\eta}\,\delta h &=A_\eta\,\delta(D_\eta v),\\
 A_\eta&=\delta h\int_0^1 \sin\bigl(\delta \widetilde v+\lambda(\delta v-\delta \widetilde v)\bigr)\dd\lambda.
 \end{aligned}
\]
Thus $(L_v-L_{\widetilde v})h/\eta=T_{A_\eta}D_\eta v$. The coefficient $A_\eta$ is symmetric. Since sine is Lipschitz,
\[
 \begin{aligned}
 |A_\eta-\sin(\delta v)\,\delta h|&\le|\delta h|\,|\delta(\widetilde v-v)|,\\
 M_{A_\eta-\sin(\delta v)\,\delta h} &\le C\|h'\|_2\|\widetilde v'-v'\|_2\longrightarrow0.
 \end{aligned}
\]

By Lemma~\ref{kernels} and the convergence of $D_\eta v$,
\begin{align*}
 \|T_{A_\eta}D_\eta v-T_{\sin(\delta v)\,\delta h}v'\|_2 &\le 2M_{A_\eta}\|D_\eta v-v'\|_2+2M_{A_\eta-\sin(\delta v)\,\delta h}\|v'\|_2\longrightarrow0 .
\end{align*}
The $L^2$ limit of the difference quotients is therefore the weak derivative. In particular,
\begin{equation}\label{Lderivative}
 (L_vh)'=L_vh'+T_{\sin(\delta v)\,\delta h}v'\quad\text{in }L^2 .
\end{equation}

\proofstep{3}{The $H^1$ bounds.}
By Step~2,
\[
 \begin{aligned}
 \|(L_vh)'\|_2&\le \|L_vh'\|_2+\|T_{\sin(\delta v)\,\delta h}v'\|_2\le C\|v'\|_2^2\|h'\|_2+C\|v'\|_2\|h'\|_2\|v'\|_2.
 \end{aligned}
\]
Combining this with \eqref{Lend} proves $\|L_vh\|_{H^1}\le C\|v'\|_2^2\|h\|_{H^1}$.

Applying \eqref{Lderivative} first to $v$ and then to $w$, we find
\begin{align*}
 ((L_v-L_w)h)'={}&(L_v-L_w)h'+T_{(\sin(\delta v)-\sin(\delta w))\,\delta h}v'+T_{\sin(\delta w)\,\delta h}(v'-w').
\end{align*}
Step~1 controls the first term. For the remaining coefficients we have
\[
 \begin{aligned}
 M_{(\sin(\delta v)-\sin(\delta w))\,\delta h}&\le C\|v'-w'\|_2\|h'\|_2,\\
 M_{\sin(\delta w)\,\delta h}&\le C\|w'\|_2\|h'\|_2.
 \end{aligned}
\]
Multiplying these bounds by $2\|v'\|_2$ and $2\|v'-w'\|_2$, respectively, and using the $L^2$ estimate in Step~1, we conclude
that
\[
 \|(L_v-L_w)h\|_{H^1}\le C(\|v'\|_2+\|w'\|_2)\|v'-w'\|_2\|h\|_{H^1}.
\]

\proofstep{4}{Interpolation at a fixed phase.}
We have estimated the linear operator $L_v$ on $L^2$ and $H^1$. Its real kernel also acts on complex functions. Complex interpolation with $[L^2,H^1]_s=H^s$ for $0<s<1$ \cite{BCD,RS} yields
\[
 \|L_v\|_{H^s\to H^s}
 \le C_s\|L_v\|_{L^2\to L^2}^{1-s}\|L_v\|_{H^1\to H^1}^{s}\le C_s\|v'\|_2^2.
\]
The same interpolation for $L_v-L_w$ implies
\[
 \|L_v-L_w\|_{H^s\to H^s}\le C_s(\|v'\|_2+\|w'\|_2)\|v'-w'\|_2.
\]
Steps 1 and 3 cover the endpoints $s=0,1$.

\proofstep{5}{The nonlinear difference.}
We now set $h=f-g$ and $v_\lambda=\Theta+g+\lambda h$ for $0\le\lambda\le1$.  Since $F'=c$, we have
\[
 G_z(f)-G_z(g)=\Delta_z h\int_0^1c(\Delta_z v_\lambda)\dd\lambda.
\]
We justify the exchange of the $z$ and $\lambda$ integrals. By Cauchy--Schwarz on the interval with endpoints $x-z$ and $x$, we have for $|z|\le1$
\[
 |\Delta_z v_\lambda(x)|\le |z|^{1/2}\|v_\lambda'\|_2,\quad |\Delta_z h(x)|\le |z|^{1/2}\|h'\|_2.
\]
Using $c(q)\le\min\{q^2/2,2\}$, we obtain
\[
 \frac{c(\Delta_z v_\lambda(x))|\Delta_z h(x)|}{z^2}\le
 \begin{cases}
 \tfrac12\|v_\lambda'\|_2^2\|h'\|_2\,|z|^{-1/2}, &0<|z|\le1,\\
 4\|h\|_\infty |z|^{-2}, &|z|>1.
 \end{cases}
\]
Since $\|v_\lambda'\|_2\le\|\Theta'\|_2+\|f'\|_2+\|g'\|_2$, the bound is integrable in $z$ uniformly in $x$ and $\lambda$. Taking $g=0$ first proves absolute convergence of \eqref{degN} at every $x$. Fubini's theorem now yields
\[
 N_d(f)-N_d(g)=\int_0^1 L_{v_\lambda}h\dd\lambda.
\]

To interpret the formula in $H^1$, we recall from Step~3 that
\[
 \|(L_{v_\lambda}-L_{v_\mu})h\|_{H^1}\le C(\|v_\lambda'\|_2+\|v_\mu'\|_2)|\lambda-\mu|\,\|h'\|_2\|h\|_{H^1}.
\]
Thus the integral exists in $H^1$. For fixed $\lambda$ the preceding arguments imply continuity in $x$ by dominated convergence. Since evaluation at $x$ is continuous on $H^1$, the two integrals agree. For $g=0$ we conclude that $N_d(f)\in H^1$. On $H^2$ this is precisely the operator of Lemma~\ref{degSlope}.

Finally, by Step~4,
\[
 \|N_d(f)-N_d(g)\|_{H^s}\le C_s\|h\|_{H^s}\int_0^1\|v_\lambda'\|_2^2\dd\lambda.
\]
This proves \eqref{Hsdiff} and, at $s=1$, local Lipschitz continuity on $H^1$. Since $N_d(0)=0$, we obtain \eqref{Hsbound} by setting $g=0$.
\end{proof}
\begin{remark}
Observe that for $1/2\le s\le1$ the coefficient in \eqref{Hsdiff} is integrable in time. Indeed,
\[
 \int_0^T(\|\Theta_d'\|_2+\|f_x\|_2+\|g_x\|_2)^2\dd t\le 3T\|\Theta_d'\|_2^2+3\int_0^T(\|f_x\|_2^2+\|g_x\|_2^2)\dd t .
\]
This  estimate will be used at $s=1/2$ in Section~\ref{local}.
\end{remark}

\subsection{Nonlinear estimates for \texorpdfstring{$1<s<2$}{1 < s < 2}}
\begin{lemma}\label{Hsabove}
Let $1<s<2$ and $M\ge1$. The operator $N_d$ of Lemma~\ref{Hsnonlin} is a locally Lipschitz map from real $H^s$ into $H^s$. More precisely, for real $f,g\in H^s$ with $\|f\|_{H^1}+\|g\|_{H^1}\le M$, we have
\begin{equation}\label{HsAdiff}
 \|N_d(f)-N_d(g)\|_{H^s}\le C_{d,s,M}\bigl(\|f-g\|_{H^s}+(1+\|f\|_{H^s}+\|g\|_{H^s})\|f-g\|_{H^1}\bigr).
\end{equation}
In particular, if $\|f\|_{H^1}\le M$, then
\begin{equation}\label{HsAbound}
 \|N_d(f)\|_{H^s}\le C_{d,s,M}\|f\|_{H^s}.
\end{equation}
\end{lemma}
\begin{proof}
We measure the extra fraction of a derivative by the $H^1$ norms of spatial increments. We first do this for $L_vh$ at a fixed phase $v$. We then average along the segment between $g$ and $f$, using the identity already proved in $H^1$.

\proofstep{1}{The fractional Sobolev norm.}
Let $\sigma=s-1\in(0,1)$. By the fractional norm formula \cite[Proposition~3.4]{DNPV} for $w$ and $w'$, we have
\begin{equation}\label{HsAnorm}
 \|w\|_{H^s}^2\asymp_s\|w\|_{H^1}^2+\int_\R\frac{\|\Delta_z w\|_{H^1}^2}{|z|^{1+2\sigma}}\dd z.
\end{equation}
Indeed, the integral has Fourier weight $C_\sigma(1+|\xi|^2)|\xi|^{2\sigma}$, and
\[
 (1+|\xi|^2)(1+|\xi|^{2\sigma})\asymp_s (1+|\xi|^2)^{1+\sigma}.
\]
In particular, we can start with $w\in H^1$ and prove $w\in H^s$ by showing that the integral in \eqref{HsAnorm} is finite.

\proofstep{2}{Translation of the operator.}
We take $f,h\in H^s$ with $\|f\|_{H^1}\le M$, and put $v=\Theta+f$. For a fixed $z$, we set $w=v(\cdot-z)$. By the proof of Step~3 in Lemma~\ref{Hsnonlin},
\[
 \begin{aligned}
 \|L_v h\|_{H^1}&\le C\|v'\|_2^2\|h\|_{H^1},\\
 \|(L_v-L_w)h\|_{H^1}&\le C(\|v'\|_2+\|w'\|_2)\|v'-w'\|_2\|h\|_{H^1}.
 \end{aligned}
\]
 Since $\|w'\|_2=\|v'\|_2\le\|\Theta'\|_2+M$, the constants are independent of the translation.

By the change of variables used in the preceding proof, $(L_vh)(\cdot-z)=L_w(h(\cdot-z))$. Subtracting this equality from $L_vh$ and inserting $L_v(h(\cdot-z))$, we have
\[
 \Delta_z(L_vh)=L_v(\Delta_z h)+(L_v-L_w)(h(\cdot-z)).
\]
In the first term the increment falls on $h$. In the second we have $v'-w'=\Delta_z v'$, while the $H^1$ norm of $h$ is unchanged by translation. Hence
\[
 \|\Delta_z(L_vh)\|_{H^1}\le C_{d,M}\bigl(\|\Delta_z h\|_{H^1}+\|\Delta_z v'\|_2\|h\|_{H^1}\bigr).
\]

\proofstep{3}{The estimate for $L_vh$ in $H^s$.}
We square the last bound and integrate in $z$ with the weight in \eqref{HsAnorm}. The two integrals on the right are controlled separately,
\[
 \begin{aligned}
 \int_\R\frac{\|\Delta_z h\|_{H^1}^2}{|z|^{1+2\sigma}}\dd z &\le C_s\|h\|_{H^s}^2,\quad\int_\R\frac{\|\Delta_z v'\|_2^2}{|z|^{1+2\sigma}}\dd z\le C_s\|v'\|_{H^\sigma}^2\le C_{d,s}(1+\|f\|_{H^s})^2.
 \end{aligned}
\]
In the second integral we used $v'=\Theta'+f'$, $\Theta'\in H^1\subset H^\sigma$ and $f'\in H^\sigma$. Combining these estimates with the $H^1$ bound for $L_vh$, we obtain $L_vh\in H^s$ and
\begin{equation}\label{HsALin}
 \|L_{\Theta+f}h\|_{H^s}\le C_{d,s,M}\bigl(\|h\|_{H^s}+(1+\|f\|_{H^s})\|h\|_{H^1}\bigr).
\end{equation}

\proofstep{4}{Integration along the segment of phases.}
Set $h=f-g$, $v_\lambda=\Theta+(1-\lambda)g+\lambda f$. By Step~5 of the proof of Lemma~\ref{Hsnonlin},
\[
 W=N_d(f)-N_d(g)=\int_0^1 L_{v_\lambda}h\dd\lambda\quad\text{in }H^1.
\]
We need an $H^s$ estimate for this $H^1$ integral. For each fixed $z$, the operator $\Delta_z$ is bounded on $H^1$, and Cauchy--Schwarz in $\lambda$ implies
\[
 \begin{aligned}
 \|W\|_{H^1}^2 &\le\int_0^1\|L_{v_\lambda}h\|_{H^1}^2\dd\lambda,\\
 \|\Delta_z W\|_{H^1}^2 &\le\int_0^1\|\Delta_z(L_{v_\lambda}h)\|_{H^1}^2\dd\lambda.
 \end{aligned}
\]
The integrand in the second line is continuous in $(z,\lambda)$ by continuity of translation and the $H^1$ operator estimate. Integrating in $z$ and using Tonelli's theorem, we obtain
\[
 \begin{aligned}
 \int_\R\frac{\|\Delta_z W\|_{H^1}^2}{|z|^{1+2\sigma}}\dd z &\le\int_0^1\!\int_\R\frac{\|\Delta_z(L_{v_\lambda}h)\|_{H^1}^2}{|z|^{1+2\sigma}}\dd z\dd\lambda\le C_s\sup_{0\le\lambda\le1}\|L_{v_\lambda}h\|_{H^s}^2,
 \end{aligned}
\]
where the last inequality follows from \eqref{HsAnorm}.

Along the segment we have
\[
 \|(1-\lambda)g+\lambda f\|_{H^1}\le M,\quad\|(1-\lambda)g+\lambda f\|_{H^s}\le\|f\|_{H^s}+\|g\|_{H^s}.
\]
Thus \eqref{HsALin} bounds the supremum. Applying \eqref{HsAnorm} to $W$ proves $W\in H^s$ and
\[
 \begin{aligned}
 \|W\|_{H^s} &\le C_s\sup_{0\le\lambda\le1}\|L_{v_\lambda}h\|_{H^s}\le C_{d,s,M}\bigl(\|h\|_{H^s}+(1+\|f\|_{H^s}+\|g\|_{H^s})\|h\|_{H^1}\bigr).
 \end{aligned}
\]
This is \eqref{HsAdiff}. On a bounded $H^s$ set, $\|f-g\|_{H^1}\le C_s\|f-g\|_{H^s}$ proves local Lipschitz continuity. Finally, for $g=0$ we have $N_d(0)=0$ and
\[
 (1+\|f\|_{H^s})\|f\|_{H^1}\le (C_s+M)\|f\|_{H^s}.
\]
This proves \eqref{HsAbound}.
\end{proof}
\section{Local solutions and smoothing}\label{local}
In this section, our main objective is to use the estimates in Section \ref{degEst} to consider the local existence and the smoothness of the solution to the same phase equation \eqref{degEq} for every degree and every initial Sobolev order.

In the beginning, we introduce the notation of mild solutions. This will allow us to identify
solutions constructed at different starting times.
\subsection{The mild equation and the Poisson semigroup}
Recall that $P_t=e^{-t\Lambda}$ is the Poisson semigroup associated with $\Lambda$.
For a smooth solution $f$ of \eqref{degEq} and $0<a<t$, we have
\[
 \frac{\dd}{\dd a}\bigl(P_{t-a}f(a)\bigr)
 =P_{t-a}\bigl(f_t(a)+\Lambda f(a)\bigr)
 =P_{t-a}N_d(f(a)).
\]
Integration from $0$ to $t$ yields Duhamel's formula. 

When $1/2\le s<1$, the initial phase may not belong to $H^1$. But the above formula requires only that $N_d(f(a))$ be defined
for almost every $a$ and integrable in time with values in $H^s$. This inspires to define mild solutions in the following way.
\begin{definition}
Let $d\in\Z$, $1/2\le s<\infty$, $0<T<\infty$ and
$f_0\in H^s(\R;\R)$.\label{mild} A real function
\[
 f\in C([0,T];H^s)\cap L^2([0,T];H^1)
\]
is called a \emph{mild solution} of \eqref{degEq} on $[0,T]$ with initial
value $f_0$ if $N_d(f)\in L^1([0,T];H^s)$ and, for every $t\in[0,T]$,
\begin{equation}\label{mildEq}
 f(t)=P_t f_0+\int_0^t P_{t-a}N_d(f(a))\dd a
 \qquad\text{in }H^s.
\end{equation}
The integral is a Bochner integral in $H^s$.
\end{definition}

We shall use the following estimates for the Poisson semigroup.
The gain of half a spatial derivative in $L^2$ in time will be
important when dealing with $s=1/2$.
\begin{lemma}\label{linear}
For $r\ge0$, $0<T\le1$, and $h\in H^r$, we have
\[
 \|P_\cdot h\|_{C([0,T];H^r)}
 +\|P_\cdot h\|_{L^2([0,T];H^{r+1/2})}\le C_r\|h\|_{H^r}
\]
and
\[
 \left\|\int_0^tP_{t-a}G(a)\dd a\right\|_{C([0,T];H^r)}
 +\left\|\int_0^tP_{t-a}G(a)\dd a\right\|_{L^2([0,T];H^{r+1/2})}\le C_r\|G\|_{L^1([0,T];H^r)}.
\]
For arbitrary $T<\infty$ the same bounds hold with a constant
$C_{r,T}$. 
 For each fixed $h$,
\begin{equation}\label{linSmall}
 \|P_\cdot h\|_{L^2([0,T];H^{r+1/2})}\longrightarrow0
 \quad\text{as }T\downarrow0.
\end{equation}
If $f\in C([0,T];H^r)$ satisfies the mild equation with 
$G\in L^1([0,T];H^r)$, then
\begin{equation}\label{localE}
 \tfrac12\|f(t)\|_{H^r}^2+
 \int_0^t\|\Lambda^{1/2}f(a)\|_{H^r}^2\dd a
 =\tfrac12\|f(0)\|_{H^r}^2+
 \int_0^t\langle G(a),f(a)\rangle_{H^r}\dd a.
\end{equation}
\end{lemma}

\begin{proof}
 For $0<T\le1$,
\[
 \int_0^T e^{-2t|\xi|}\dd t
 =\frac{1-e^{-2T|\xi|}}{2|\xi|}
 \le\min\{T,(2|\xi|)^{-1}\}\le C(1+\xi^2)^{-1/2}.
\]
Hence
\begin{equation}\label{20261231}
 \int_0^T\|P_th\|_{H^{r+1/2}}^2\dd t
 \le C_r\int_\R(1+\xi^2)^{r+1/2}|\widehat h(\xi)|^2
              \frac{1-e^{-2T|\xi|}}{2|\xi|}\dd\xi\le C_r\|h\|_{H^r}^2.
\end{equation}
For each fixed $\xi$ the time integral tends to zero as $T\downarrow0$,
so \eqref{linSmall} follows by dominated convergence.

If $T>1$, then $$\min\{T,(2|\xi|)^{-1}\}\le C T(1+\xi^2)^{-1/2}.$$
For the inhomogeneous term, Minkowski's inequality gives
\[
 \left\|\int_0^tP_{t-a}G(a)\dd a\right\|_{L^2([0, T];H^{r+1/2})}
 \le\int_0^T\|P_\cdot G(a)\|_{L^2([0,T-a];H^{r+1/2})}\dd a.
\]
For each fixed $a$, it follows from \eqref{20261231} that
\[\|P_\cdot G(a)\|_{L^2(0,T-a;H^{r+1/2})}\leq C_{r, T}\|G(a)\|_{H^{r}}\]
Integrating with respect to $a$ gives
\[\left\|\int_0^tP_{t-a}G(a)\dd a\right\|_{L^2([0, T];H^{r+1/2})}
 \le  C_{r, T}\|G\|_{L^{1}([0, T];H^{r})}.\]

Since
\[
\|P_s h\|_{H^r}^2
\simeq
\int_{\mathbb R}(1+\xi^2)^r e^{-2s|\xi|}
|\widehat h(\xi)|^2\,d\xi
\leq
\int_{\mathbb R}(1+\xi^2)^r
|\widehat h(\xi)|^2\,d\xi .
\]
That is,
\[
\|P_s h\|_{H^r}\leq C_r\|h\|_{H^r}.
\]
Consequently, for every $t\leq T$,
\[
\begin{aligned}
\left\|\int_0^tP_{t-a}G(a)\dd a\right\|_{H^r}
&\leq \int_0^t \|P_{t-a}G(a)\|_{H^r}\,da\\
&\leq C_r\int_0^t \|G(a)\|_{H^r}\,da\\
&\leq C_r\|G\|_{L^1([0,T];H^r)} .
\end{aligned}
\]
Taking the supremum over $t\in[0,T]$ yields
\[
\sup_{0\leq t\leq T}
\left\|\int_0^tP_{t-a}G(a)\dd a\right\|_{H^r}
\leq C_r\|G\|_{L^1([0,T];H^r)} .
\]
Approximating $G$ by step
functions proves continuity in $H^r$ up to zero.

For the energy identity, let $Q_N$ be the Fourier projection onto
$|\xi|\le N$. By the mild solution formula, $Q_Nf\in W^{1,1}([0,T];H^r)$ and
\[
 \partial_t Q_Nf+\Lambda Q_Nf=Q_NG .
\]
Testing this equation against $Q_Nf$ in $H^r$, we obtain
\[
 \frac{1}{2}\frac{\dd}{\dd t}\|Q_Nf\|_{H^r}^2
 +\|\Lambda^{1/2}Q_Nf\|_{H^r}^2
 =\langle Q_NG,Q_Nf\rangle_{H^r}.
\]
Integrate from $0$ to $t$. The endpoint terms converge strongly,
the dissipation increases with $N$, and
\[
 |\langle Q_NG(a),Q_Nf(a)\rangle_{H^r}|
 \le\|G(a)\|_{H^r}\sup_{b\le T}\|f(b)\|_{H^r}\in L^1(0,T).
\]
This proves \eqref{localE} by monotone and dominated convergence.
The inequality
\[
 \|f\|_{H^{r+1/2}}^2\le C_r
 (\|f\|_{H^r}^2+\|\Lambda^{1/2}f\|_{H^r}^2)
\]
also identifies the integrated Sobolev regularity.
\end{proof}

\subsection{Comparison of mild solutions} In this subsection, we derive some Lipschitz properties of the maps by using the nonlinear estimates of Section~\ref{degEst}.
\begin{lemma}\label{compare}
Let $s\ge1/2$ and $M\ge1$. If $f,g\in H^s\cap H^1$ are real and
$\|f\|_{H^s}+\|g\|_{H^s}\le M$, then
\begin{equation}\label{unifDiff}
 \|N_d(f)-N_d(g)\|_{H^s}
 \le C_{d,s,M}(1+\|f\|_{H^1}^2+\|g\|_{H^1}^2)
                                  \|f-g\|_{H^s}.
\end{equation}
Consequently mild solutions are unique in
$C([0,T];H^s)\cap L^2([0,T];H^1)$.
\end{lemma}

\begin{proof}
For $s\le1$ this follows from \eqref{Hsdiff}. If $1<s<2$, this can be obtained by using
\eqref{HsAdiff} and $\|f-g\|_{H^1}\le C_s\|f-g\|_{H^s}$.
For $s\ge2$ the assertion follows from Lemma~\ref{degHigh}.

It remains to prove mild solutions are unique in
$C([0,T];H^s)\cap L^2([0,T];H^1)$. Indeed, we choose $M$ large enough so that $M\ge \|f\|_{C([0,T];H^s)}$. Since $N_d(0)=0$, it follows from \eqref{unifDiff} that
\[
 \|N_d(f)\|_{L^1([0,T];H^s)}
 \le C_{d,s,M}\bigl(T+\|f\|_{L^2([0,T];H^1)}^2\bigr)
                              \|f\|_{C([0,T];H^s)}.
\]
 
Let $f$ and $g$ be two mild solutions. Then
\[
f(t)=P_tf(0)+\int_0^tP_{t-a}N_d(f(a))\,da,
\]
and
\[
g(t)=P_tg(0)+\int_0^tP_{t-a}N_d(g(a))\,da .
\]
Subtracting these two identities gives
\[
\begin{aligned}
f(t)-g(t)
=P_t\bigl(f(0)-g(0)\bigr)+\int_0^tP_{t-a}
\bigl(N_d(f(a))-N_d(g(a))\bigr)\,da .
\end{aligned}
\]
Using the contractivity of $P_t$ on $H^s$, we obtain
\[
\begin{aligned}
\|f(t)-g(t)\|_{H^s}
\leq\|f(0)-g(0)\|_{H^s}+\int_0^t
\|N_d(f(a))-N_d(g(a))\|_{H^s}\,da .
\end{aligned}
\]
Choose $M$ large enough
to bound the $H^s$-norms of both $f$ and $g$. It follows from the difference estimate \eqref{unifDiff} that
\[
\begin{aligned}
\|f(t)-g(t)\|_{H^s}
\leq{}&\|f(0)-g(0)\|_{H^s}\\
&+C_{d,s,M}\int_0^t
\left(1+\|f(a)\|_{H^1}^2+\|g(a)\|_{H^1}^2\right)\\
&\hspace{42mm}\times
\|f(a)-g(a)\|_{H^s}\,da .
\end{aligned}
\]
We set
\[
\alpha(a)
=C_{d,s,M}
\left(
1+\|f(a)\|_{H^1}^2+\|g(a)\|_{H^1}^2
\right).
\]
It is integrable. Hence we can apply Gronwall's inequality to obtain
\[
\|f(t)-g(t)\|_{H^s}
\leq
\|f(0)-g(0)\|_{H^s}
\exp\left(\int_0^t \alpha(a)\,da\right)
\]
This proves uniqueness and the corresponding exponential difference bound.
\end{proof}
 The next lemma shows how to recover the initial term
when the mild equation is known only away from zero.
\begin{lemma}\label{phaseStab}
Let $s\ge1/2$, $0<T<\infty$ and $d\in\Z$. For $0<t\le T$, we set
\[
 Y_t^s=\{f\in C([0,t];H^s)\cap L^2([0,T];H^1):\|f\|_{Y_t^s}=\|f\|_{C([0,t];H^s)}+\|f\|_{L^2([0,T];H^1)}<\infty\}.
\]
Assume $f\in Y_T^s$ is a  mild solution of \eqref{degEq} on each
$[\varepsilon,T]$, $0<\varepsilon<T$, then $f$ satisfies \eqref{mildEq} from time zero and is uniquely determined by $f(0)$.

Moreover, there exist $\rho>0$ and $K\ge1$, depending only on
$d,s,T$ and $\|f\|_{Y_T^s}$, such that for any two solutions with
\[
 \max_{j=1,2}\|g_j(0)-f(0)\|_{H^s}<\rho
\]
we have
\[
 \|g_1-g_2\|_{Y_T^s}\le K\|g_1(0)-g_2(0)\|_{H^s}.
\]
\end{lemma}
\begin{proof}
We first recover the mild equation at zero. We then estimate two solutions under a
common bound in $Y_t^s$. 

\proofstep{1}{The mild equation at time zero.}
Taking $g$ to be zero in \eqref{unifDiff}, we have
\[
 \|N_d(f(r))\|_{H^s}
 \le C(1+\|f(r)\|_{H^1}^2)\|f(r)\|_{H^s}
\]
for almost every $r$. The right side belongs to $L^1(0,T)$. For $0<\varepsilon<t\le T$ we have
\[
 f(t)=P_{t-\varepsilon}f(\varepsilon)+\int_\varepsilon^t P_{t-r}N_d(f(r))\dd r.
\]
By strong continuity of the semigroup and
continuity of $f$, the first term of the right hand side tends to $P_tf(0)$ in $H^s$ as $\varepsilon$ tends to $0$. As for the second term of the right hand, we have
\[
 \left\|\int_0^\varepsilon P_{t-r}N_d(f(r))\dd r\right\|_{H^s}
 \le\int_0^\varepsilon\|N_d(f(r))\|_{H^s}\dd r\longrightarrow0.
\]
Thus the mild equation holds from zero. Uniqueness now follows from Lemma~\ref{compare}.

\proofstep{2}{An estimate for the difference.}
Fix $M=1+\|f\|_{Y_T^s}$ and suppose for the moment that $\|g_j\|_{Y_t^s}\le M$ for
$j=1,2$. We set $w=g_1-g_2$ and
\[A(r)=C_{d,s,2M}
 \bigl(1+\|g_1(r)\|_{H^1}^2+\|g_2(r)\|_{H^1}^2\bigr).\]
By \eqref{unifDiff},
\begin{align*}
 \|N_d(g_1(r))-N_d(g_2(r))\|_{H^s}
 &\le A(r)\|w(r)\|_{H^s},\\
 \int_0^T A(r)\dd r&\le C_{d,s,2M}(T+2M^2).
\end{align*}
Applying \eqref{localE} to $w$ with source $N_d(g_1)-N_d(g_2)$, we obtain
\begin{align*}
 \tfrac12\|w(b)\|_{H^s}^2-\tfrac12\|w(0)\|_{H^s}^2=\int_0^b\langle N_d(g_1)-N_d(g_2),w\rangle_{H^s}\dd r-\int_0^b\|\Lambda^{1/2}w\|_{H^s}^2\dd r
 \quad(0\le b\le t).
\end{align*}
In particular $\|w\|_{H^s}^2$ is absolutely continuous and for almost
every $r\in(0,t)$,
\[
 \frac{\dd}{\dd r}\|w(r)\|_{H^s}^2
 +2\|\Lambda^{1/2}w(r)\|_{H^s}^2
 \le 2A(r)\|w(r)\|_{H^s}^2.
\]
With $\mu(r)=\exp(-2\int_0^r A(a)\dd a)$ this becomes
\[
 \frac{\dd}{\dd r}\bigl(\mu(r)\|w(r)\|_{H^s}^2\bigr)
 +2\mu(r)\|\Lambda^{1/2}w(r)\|_{H^s}^2\le0.
\]
Integrating from $0$ to $b\le t$ and using $\mu(r)\ge\mu(t)$, we obtain
\begin{equation}\label{1}
 \|w(b)\|_{H^s}^2+
 2\int_0^b\|\Lambda^{1/2}w(r)\|_{H^s}^2\dd r
 \le \exp\!\left(2\int_0^t A(r)\dd r\right)\|w(0)\|_{H^s}^2.
\end{equation}

By Plancherel's theorem and the equivalence of Sobolev norms,
\begin{equation}\label{3}
 \|w\|_{H^1}^2
\simeq
\int_{\mathbb R}(1+\xi^2)|\widehat w(\xi)|^2\,d\xi .   
\end{equation}
Due to the restriction $s\ge1/2$, we have
\[
 1+\xi^2\le (1+|\xi|)(1+\xi^2)^s.
\]
Substituting this elementary inequality into \eqref{3}, we obtain
\[
\begin{aligned}
\|w\|_{H^1}^2
&\leq C\int_{\mathbb R}
(1+|\xi|)(1+\xi^2)^s|\widehat w(\xi)|^2\,d\xi\\
&=C\int_{\mathbb R}
(1+\xi^2)^s|\widehat w(\xi)|^2\,d\xi+C\int_{\mathbb R}
|\xi|(1+\xi^2)^s|\widehat w(\xi)|^2\,d\xi .
\end{aligned}
\]
The first term is equivalent to $\|w\|_{H^s}^2$. For the second term,
we use
\[
\widehat{\Lambda^{1/2}w}(\xi)
=|\xi|^{1/2}\widehat w(\xi),
\]
which gives
\[
\begin{aligned}
\|\Lambda^{1/2}w\|_{H^s}^2
&\simeq
\int_{\mathbb R}(1+\xi^2)^s
\left||\xi|^{1/2}\widehat w(\xi)\right|^2\,d\xi=\int_{\mathbb R}
|\xi|(1+\xi^2)^s|\widehat w(\xi)|^2\,d\xi .
\end{aligned}
\]
Integrating the preceding inequality over $[0,t]$ gives
\[
\begin{aligned}
\int_0^t\|w(r)\|_{H^1}^2\,dr
\leq C_s\Bigg(
\int_0^t\|w(r)\|_{H^s}^2\,dr+\int_0^t\|\Lambda^{1/2}w(r)\|_{H^s}^2\,dr
\Bigg).
\end{aligned}
\]
Recall that
\[
\|w(r)\|_{H^s}
\leq \sup_{0\leq b\leq t}\|w(b)\|_{H^s},
\]
thus for every $t\leq T$,
\[
\int_0^t\|w(r)\|_{H^s}^2\,dr
\leq t\sup_{0\leq b\leq t}\|w(b)\|_{H^s}^2
\leq T\sup_{0\leq b\leq t}\|w(b)\|_{H^s}^2.
\]
 Consequently,
\begin{equation}\label{2}
\int_0^t\|w(r)\|_{H^1}^2\,dr
\leq C_s\left(
T\sup_{0\leq b\leq t}\|w(b)\|_{H^s}^2
+\int_0^t\|\Lambda^{1/2}w(r)\|_{H^s}^2\,dr
\right).
\end{equation}
Combining \eqref{1} and \eqref{2}, we arrive at
\begin{equation}\label{pair-stab}
 \|g_1-g_2\|_{Y_t^s}\le K\|g_1(0)-g_2(0)\|_{H^s}
\end{equation}
for some positive constant $K\geq 1$ depending only on $d,s,T,M$.
In particular, $K$ is independent of $t\in(0,T]$.

\proofstep{3}{A common bound near the fixed solution.}
We take $\rho=1/(2K)$ and compare a solution $g$ with $f$. The function
$t\mapsto\|g-f\|_{Y_t^s}$ is continuous, with \[\|g-f\|_{Y_t^s}\to \|g(0)-f(0)\|_{H^s}\]
as $t\to 0$. If
$\|g(0)-f(0)\|_{H^s}\leq \rho$ and $\|g-f\|_{Y_t^s}$
 first reaches one at
$t_*\le T$, then $\|g\|_{Y_{t_*}^s}\le M$. By \eqref{pair-stab} this would imply
\[
 1=\|g-f\|_{Y_{t_*}^s}
 \le K\|g(0)-f(0)\|_{H^s}<\tfrac12.
\]
Thus every such $g$ lies in the ball of radius $M$ in $Y_T^s$. Applying Step~2 to
$g_1$ and $g_2$ on $[0,T]$ proves the result.
\end{proof}

\subsection{Smoothing of \texorpdfstring{$H^1$}{H1} solutions} In this subsection, we prove the local existence and the regularity of solutions. 
\begin{lemma}\label{localH1}
Let $f_0\in H^1(\R;\R)$. Then \eqref{degEq} has a unique maximal
mild solution $f$. On each compact interval $[0,T]$ of existence,
\[
 f\in C([0,T];H^1)\cap C^1([0,T];L^2)
       \cap L^2([0,T];H^{3/2}).
\]
It satisfies \eqref{localE} for $r=1$, $G=N_d(f)$, and is smooth at
positive times with all Sobolev norms continuous there. On bounded
sets of initial data the existence time has a uniform positive lower
bound and the solution map is locally Lipschitz into $C([0,T];H^1)$ on a common time interval.

The map $u=u_\infty B_de^{if}$ solves \eqref{flow} in $L^2$ and is
unique among circle-valued solutions with the same initial map and
\[
 u-u_\infty\in C([0,T];H^1)\cap C^1([0,T];L^2).
\]
\end{lemma}
\begin{proof}
\proofstep{1}{Local existence and continuation.}
For $r\geq1$, the operator $\Lambda$ on $H^r$ is nonnegative and
self-adjoint, with domain $H^{r+1}$. 
Moreover, since
\[
\widehat{\Lambda P_th}(\xi)
=|\xi|e^{-t|\xi|}\widehat h(\xi)
\]
and
\[
|\xi|e^{-t|\xi|}\leq\frac1{et},
\]
we have
\[
\sup_{t>0}t\|\Lambda P_t\|_{H^r\to H^r}
\leq e^{-1}.
\]
Therefore, $P_t$ is an analytic contraction semigroup on $H^r$.

For $r=1$,  Lemma~\ref{Hsnonlin} shows that $N_d$ is Lipschitz on bounded subsets
of $H^1$. Consequently, the local existence and continuation theorems of Henry~\cite[Theorems~3.3.3 and 3.3.4]{Henry} is applicable. Equivalently, one may use
\cite[Chapter~6, \S1]{Pazy}. If a strictly positive operator is required, we replace $\Lambda$ by
$I+\Lambda$ and rewrite the equation as
\[
f_t+(I+\Lambda)f=N_d(f)+f.
\]
The nonlinearity $N_d(f)$ is replaced by $N_d(f)+f$, without
changing its local Lipschitz property. These results yield a unique
maximal solution.

To make the local existence time and dependence on the initial data
explicit, suppose that $\|f_0\|_{H^1}\leq R$. Let $L$ be a Lipschitz
constant of $N_d$ on the ball of radius $2R+1$. Since $N_d(0)=0$ and
$P_t$ is a contraction semigroup, the local existence time can be
chosen uniformly for all data in the ball of radius $R$, with
$T\leq1$ and $LT\leq1/2$.

If $f$ and $g$ are two solutions, subtraction of their mild formulas
and the contractivity of $P_t$ give
\[
\|f(t)-g(t)\|_{H^1}
\leq
\|f_0-g_0\|_{H^1}
+L\int_0^t\|f(a)-g(a)\|_{H^1}\,da .
\]
By Gronwall's inequality,
\[
\|f(t)-g(t)\|_{H^1}
\leq e^{LT}\|f_0-g_0\|_{H^1}.
\]
Since $LT\leq1/2$ and $e^{1/2}<2$, we obtain
\[
\sup_{0\leq t\leq T}
\|f(t)-g(t)\|_{H^1}
\leq2\|f_0-g_0\|_{H^1}
\]
for all initial data in the ball of radius $R$.

On every compact interval of existence, $f$ is continuous with values
in $H^1$. By Lemma \ref{degHigh}, the function $G:=N_d(f)$ is also continuous with values in $H^1$. Differentiating the mild solution formula in $L^2$ gives
\[
f_t=-\Lambda f+G.
\]
The function $\Lambda f$ is also continuous in
$L^2$. Moreover, $G$ is continuous in $H^1$ and hence in $L^2$.
Consequently,
\[
f_t=-\Lambda f+G\in C(L^2).
\]
At $t=0$, the time derivative is understood as the right derivative.

Applying Lemma~\ref{linear} with $r=1$, we can obtain  
that both the linear term and the Duhamel integral belong to
$L^2([0,T];H^{3/2})$. Therefore, $f\in L^2([0,T];H^{3/2})$
and the energy identity \eqref{localE} holds with $r=1$.

\proofstep{2}{Smoothing.} For each integer $k\ge1$, we get from Lemmas~\ref{Hsnonlin} and~\ref{degHigh} that $N_d$ is Lipschitz on bounded subsets of $H^k$. Suppose that
\[
  f\in C([a,T];H^k).
\]
Then \(f(a)\in H^k\), and the continuity of \(N_d\) on \(H^k\) gives
\[
  N_d(f)\in C([a,T];H^k).
\]
Consequently, every term in the mild formulation belongs to \(H^k\). In particular, the mild equation can be interpreted in \(H^k\). The interior regularity theorem for analytic semigroups (see \cite[Chapter~3]{Henry}, \cite[Chapter~7]{Lunardi})
yields, for every \(0<\delta<T-a\),
\[
  f\in C([a,T];H^k)
  \quad\Longrightarrow\quad
  f\in C([a+\delta,T];H^{k+1})
  \cap C^1([a+\delta,T];H^k).
\]
Thus one spatial derivative is gained, provided that $t$ stays away from the left endpoint. 

Starting from the local \(H^1\) solution, we apply this 
successively. Each application increases the spatial derivative order by one once we  shift  the left endpoint by an arbitrarily small interval. Hence, for every integer \(k\ge1\) and every \(0<\tau<T\),
\[
  f\in C([\tau,T];H^k)\cap C^1([\tau,T];H^{k-1}).
\]

We now use the  spatial regularity just obtained. Since \(N_d\)
is smooth on \(H^k\) for every integer \(k\ge2\), the chain rule applies
on sufficiently regular shifted intervals. Differentiating the phase
equation in time gives, for sufficiently large \(k\),
\[
  f_{tt}=-\Lambda f_t+DN_d(f)[f_t]
  \qquad\text{in }H^{k-1},
\]
where \(DN_d(f)[f_t]\) denotes the Fr\'echet derivative of \(N_d\) at \(f\),
applied to the direction \(f_t\).  Starting the spatial bootstrap at a sufficiently high order,
we therefore obtain
\[
  \partial_t^\ell f\in C([\tau,T];H^r)
\]
for every finite choice of integers \(\ell\ge0\), \(r\ge1\), and every
\(0<\tau<T\). Sobolev embedding then gives the desired smoothness in space
and time for \(t>0\).
\proofstep{3}{Return to the map.}
By Lemma~\ref{Hsphase}, $u-u_\infty\in C(H^1)$. With
$w=f(t+h)-f(t)$ we have
\[
 \|u(t+h)-u(t)-iu(t)w\|_2
 \le \tfrac12\|w\|_\infty\|w\|_2=o(|h|).
\]
Hence $u_t=iuf_t\in C(L^2)$. To justify the two identities
\[
 \tau=\Lambda f-N_d(f),\qquad \Gamma(u)=\Rea(\bar u\Lambda u),
\]
take $f_n\in C_c^\infty$ converging to $f$ in $H^1$ and set
$u_n=u_\infty B_de^{if_n}$. Then $u_n-u\to0$ in $H^1$, and
\[
 \|\bar u_n\Lambda u_n-\bar u\Lambda u\|_2
 \le\|u_n-u\|_\infty\|\Lambda u\|_2+\|\Lambda(u_n-u)\|_2
 \longrightarrow0.
\]
For the imaginary part, we use Lemma~\ref{Hsnonlin} to pass to the
limit in $\Lambda f_n-N_d(f_n)$. For the real part, we use
\eqref{hardy} and Cauchy--Schwarz to obtain
\[
 \|\Gamma(u_n)-\Gamma(u)\|_\infty
 \le C(\|(u_n)_x\|_2+\|u_x\|_2)\|(u_n-u)_x\|_2\to0,
\]
while $\Rea(\overline{u_n}\Lambda u_n)$ converges in $L^2$.
 This proves the map
equation in $L^2$. The composition estimate \eqref{Hscomp}
transfers the integrated $H^{3/2}$ regularity.

For a competing map with $v-u_\infty\in C(H^1)\cap C^1(L^2)$,
uniform continuity in time preserves degree locally and hence
throughout its interval. Lemma~\ref{Hsphase} supplies its phase
$g\in C(H^1)$. For nearby times,
\[
 g(t+h)-g(t)=\operatorname{Arg}(\overline{v(t)}v(t+h)).
\]
The Taylor remainder in $L^2$ is at most
$C\|v(t+h)-v(t)\|_\infty\|v(t+h)-v(t)\|_2=o(|h|)$.
Thus $g_t=\Ima(\bar v v_t)\in C(L^2)$, and the tangential
equation is $g_t+\Lambda g=N_d(g)$.
Integration of $\partial_r(P_{t-r}g(r))=P_{t-r}N_d(g(r))$
in $L^2$ proves the mild formula. Every term belongs to $H^1$.
Lemma~\ref{compare} therefore identifies $g$ with $f$.
\end{proof}

\subsection{Higher regularity and continuation}
We now prove the continuation criterion used in the blow-up argument.
\begin{lemma}\label{degLocal}
Assume $u_{\infty}\in S^{1}$ is fixed and $u_0:\R\to\Sone$ satisfy $u_0-u_\infty\in H^2$. There exists a
unique maximal strong solution of \eqref{flow} on $[0,T_*)$ with
\[
 u-u_\infty\in C([0,T_*);H^2)\cap C^1([0,T_*);H^1).
\]
If $u_0-u_\infty\in H^m$ for an integer $m\ge2$, then for every $T<T_*$
\[
 u-u_\infty\in C([0,T];H^m)\cap C^1([0,T];H^{m-1})
                 \cap L^2([0,T];H^{m+1/2}).
\]
If $T_*<\infty$, then
\begin{equation}\label{degCont}
 \sup_{t<T_*}\|u_x(t)\|_\infty=\infty.
\end{equation}
\end{lemma}

\begin{proof}
By Lemma~\ref{Hsphase}, $u_0=u_\infty B_de^{if_0}$ for some $f_0\in H^2$.
By Lemma~\ref{degHigh}, we can use Lemma~\ref{localH1} with $r=2$. Let $[0,T_*)$ be the maximal interval for
the initial phase $f_{0}$. Differentiating \eqref{mildEq} in $H^1$ and using
the algebra property of $H^1$, we obtain
\[
 f_t=-\Lambda f+N_d(f)\in C(H^1).
\]
Let $u=u_\infty B_de^{if}$, then $u_t=iuf_t\in C(H^1)$. By Lemma~\ref{localH1} this is
the unique solution in the stated strong class.

Let $T<T_*$ and $K=1+\sup_{[0,T]}\|f\|_{H^2}$. If $u_0-u_\infty\in H^m$, then $f_0\in H^m$
by Lemma~\ref{Hsphase}. As long as both solutions exist in $[0,T]$, \eqref{degHighBd} yields
\begin{align*}
 \|f(t)\|_{H^m}
 &\le\|f_0\|_{H^m}+C_{d,m}(K)\int_0^t\|f(r)\|_{H^m}\dd r,\\
 \|f(t)\|_{H^m}
 &\le\|f_0\|_{H^m}e^{C_{d,m}(K)t}.
\end{align*}
 By Lemma~\ref{linear} and \eqref{Hscomp},
\[
 f,\ u-u_\infty\in L^2([0,T];H^{m+1/2}).
\]
Since $\Lambda f\in C(H^{m-1})$ and $N_d(f)\in C(H^m)$,
the two derivative formulas above hold in $C(H^{m-1})$ as well.

To prove \eqref{degCont}, we apply Lemma~\ref{degSlope} and Gronwall's inequality to the mild equation. Then
\[
 \|f(t)\|_{H^2}\le\|f_0\|_{H^2}
 \exp\!\left(C_dt+C_d\int_0^t
                    \|\Theta_d'+f_x(r)\|_\infty^2\dd r\right).
\]
Suppose $T_*<\infty$ and $\sup_{t<T_*}\|u_x(t)\|_\infty\le A$.
It follows that
\[
 \sup_{t<T_*}\|f(t)\|_{H^2}
 \le \|f_0\|_{H^2}\exp\bigl(C_d(1+A^2)T_*\bigr)=:K_* .
\]
The continuation theorem in Lemma~\ref{localH1}, applied
in $H^2$, now extends $f$ beyond $T_*$. This contradicts maximality.

Conversely, it follows from Lemma~\ref{Hsphase} that a strong extension of $u$ has a
continuous $H^2$ phase. By Lemma~\ref{localH1} it satisfies the mild
equation in $H^1$. Since $N_d$ is continuous on $H^2$, All terms of that equation belong to $H^2$. Thus the phase extends in $H^2$
whenever the map extends in the strong class. The two maximal
intervals coincide.
\end{proof}

\subsection{Local existence for \texorpdfstring{$s>1/2$}{s > 1/2}}
We now treat general initial phases in $H^s$ with $s>1/2$.
\begin{lemma}\label{localHs}
Put $\alpha=\max\{1-s,0\}$.  Let $1/2<s<\infty$ and let $f_0\in H^s$ be real.
There is a unique local mild solution of \eqref{degEq} satisfying
\begin{equation*}
 f\in C([0,T];H^s)\cap C((0,T];H^1),\qquad
 \sup_{0<t\le T}t^\alpha\|f(t)\|_{H^1}<\infty.
\end{equation*}
The time $T$ is bounded below on bounded sets of $H^s$, and the
solution map is locally Lipschitz in the displayed norm.
The solution is smooth for positive times and satisfies
\eqref{localE} with $r=s$ and $G=N_d(f)$.
For $s\ge1$, let $u=u_\infty B_de^{if}$. Then $f$ and $u-u_\infty$ belong to
$C^1([0,T];H^{s-1})$, with the equation in $L^2$ at zero.
\end{lemma}

\begin{proof}
If $s\ge1$, then $H^s\subset H^1$ and $\alpha=0$. Lemmas~\ref{Hsnonlin}, \ref{Hsabove} and~\ref{degHigh}
ensure that $N_d$ is Lipschitz on bounded sets in $H^s$.
Step~1 of the proof of Lemma~\ref{localH1} therefore applies
with $r=s$.

Suppose now that $1/2<s<1$, so $0<\alpha=1-s<1/2$. For $T\le1$,
we use the norm
\begin{equation}\label{Xnorm}
 \|f\|_{X_T}=\sup_{0\le t\le T}\|f(t)\|_{H^s}
              +\sup_{0<t\le T}t^\alpha\|f(t)\|_{H^1}.
\end{equation}
Let
\[\mathcal X=\{ f\in C([0,T];H^s)\cap C((0,T];H^1):\|f\|_{X_{T}}<\infty\}.\]
Under this norm, a Cauchy sequence converges uniformly in $H^s$ on $[0,T]$
and in $H^1$ on $[\delta,T]$ for every $\delta>0$. The limits agree in
$L^2$, and the weighted bound passes to the limit. Hence $\mathcal X$
is complete. 

Since the Fourier multiplier of \(P_t\) is \(e^{-t|\xi|}\), we have
\[
  \|P_t h\|_{H^1}^2
  \simeq
  \int_{\mathbb R}(1+\xi^2)e^{-2t|\xi|}
  |\widehat h(\xi)|^2\,d\xi.
\]
We rewrite 
\[
  (1+\xi^2)e^{-2t|\xi|}
  =
  \left[(1+\xi^2)^{1-s}e^{-2t|\xi|}\right](1+\xi^2)^s.
\]
Since \(1-s=\alpha\), the high-frequency part satisfies
\[
  \sup_{\rho\ge0}\rho^{2\alpha}e^{-2t\rho}
  =C_\alpha t^{-2\alpha}.
\]
For \(0<t\le1\), the low-frequency part is bounded directly by
\(C_st^{-2\alpha}\). Consequently,
\[
  (1+\xi^2)^{1-s}e^{-2t|\xi|}
  \le C_st^{-2\alpha},
\]
Combining this with Plancherel's theorem, we have the multiplier estimate
\[
 \|P_t h\|_{H^1}\le C_st^{-\alpha}\|h\|_{H^s},\qquad 0<t\le1,
\]

On a ball of radius $M\ge1$,
we get from Lemma~\ref{compare}
\[
 \|N_d(f(r))-N_d(g(r))\|_{H^s}
       \le C_{d,s,M}r^{-2\alpha}\|f-g\|_{X_T}.
\]
Since $P_t$ is an analytic contraction semigroup,
\begin{align}\label{duhamelIntegral}
\left\|\int_{0}^{t}P_{t-r}(N_d(f(r))-N_d(g(r)))dr\right\|_{H^{s}}&\leq C_{d,s, M}\|f-g\|_{X_T}\int_{0}^{t}r^{-2\alpha}dr\\ \notag
&=\frac{C_{d,s, M}t^{1-2\alpha}}{1-2\alpha}\|f-g\|_{X_T}.\\
t^{\alpha}\left\|\int_{0}^{t}P_{t-r}(N_d(f(r))-N_d(g(r)))dr\right\|_{H^{1}}&\leq C_{d,s, M}\|f-g\|_{X_T} t^\alpha\int_0^t(t-r)^{-\alpha}r^{-2\alpha}\dd r\notag\\ 
&=C_{d,s, M}\|f-g\|_{X_T}t^{1-2\alpha}\int_0^1(1-\rho)^{-\alpha}\rho^{-2\alpha}\dd\rho \notag.
\end{align}
The second integral is finite due to $\alpha<1/2$. 

Denote the right hand
side of \eqref{mildEq} by $\Phi(f)$. We conclude that
\begin{equation}\label{Xdiff}
 \|\Phi(f)-\Phi(g)\|_{X_T}
 \le C_{d,s,M}T^{1-2\alpha}\|f-g\|_{X_T}.
\end{equation}
By Lemma~\ref{linear}, the integral in $\Phi(f)$ is continuous
in $H^s$ and vanishes at $t=0$. For $t\in[\delta,T]$ write
\[
 \Phi(f)(t)=P_{t-\delta/2}\Phi(f)(\delta/2)
       +\int_{\delta/2}^t P_{t-r}N_d(f(r))\dd r .
\]
The first term is continuous in $H^1$ by smoothing and the second
by continuity of $N_d(f)$ in $H^1$ on $[\delta/2,T]$.
Hence $\Phi(f)\in\mathcal X$.

We choose $M=2C_s\|f_0\|_{H^s}+1$ and then $T$ so that
the coefficient in \eqref{Xdiff} is at most $1/4$.
Since $N_d(0)=0$, the ball
\[
  \mathcal B_M:=\{f\in\mathcal X:\|f\|_{X_T}\le M\},
\]
is preserved and the map is a
contraction. The difference estimate with distinct initial
values proves local Lipschitz dependence. Moreover,
\[
 \int_0^T\|f(r)\|_{H^1}^2\dd r
       \le\frac{M^2T^{1-2\alpha}}{1-2\alpha}.
\]
In both cases, we can use Lemma~\ref{compare} and Lemma~\ref{linear} to get the uniqueness
and the energy identity.
Restarting the mild equation at any positive time and using
Lemma~\ref{localH1} proves the smoothness of the solution.

If $s\ge1$, then $G=N_d(f)\in C([0,T];H^s)$. Since
\[
 \|\Lambda P_{t-r}G(r)\|_{H^{s-1}}\le\|G(r)\|_{H^s},\qquad
 \frac{P_tf_0-f_0}{t}\longrightarrow-\Lambda f_0
                      \quad\text{in }H^{s-1},
\]
we may differentiate to obtain $f_t=-\Lambda f+G\in C([0,T];H^{s-1})$,
including the right derivative at zero.
By interpolation between the $L^2$ multiplier bound and the $H^s$
algebra estimate,
\[
 \|vw\|_{H^{s-1}}\le C_s\|v\|_{H^s}\|w\|_{H^{s-1}}.
\]
For $w=f(t+h)-f(t)$, write
\[
 e^{iw}-1-iw=-w^2\int_0^1(1-r)e^{irw}\dd r.
\]
Since $\sup_{0\le r\le1}\|e^{irw}-1\|_{H^s}$ remains bounded as
$h\to0$, the multiplier estimate implies
\[
 \|e^{iw}-1-iw\|_{H^{s-1}}
 \le C\|w\|_{H^s}\|w\|_{H^{s-1}}=o(|h|).
\]
This proves $u_t=iuf_t\in C(H^{s-1})$. Its $L^2$ equation
up to zero follows from Lemma~\ref{localH1}.
\end{proof}

\subsection{Local existence at \texorpdfstring{$s=1/2$}{s = 1/2}}
For $s=1/2$ we have $2\alpha=1$, and the first integral in
\eqref{duhamelIntegral} diverges. However, \eqref{linSmall} implies
\[
 \lim_{T\downarrow0}\int_0^T\|P_tf_0\|_{H^1}^2\dd t=0 .
\]
The next lemma indicates that we can use this smallness to solve the equation for arbitrary
$f_0\in H^{1/2}$.

\begin{lemma}\label{halfLocal}
For real $f_0\in H^{1/2}$, equation \eqref{degEq} has a unique local
mild solution in $C([0,T];H^{1/2})\cap L^2([0,T];H^1)$.
The time $T$ can be chosen uniformly in a sufficiently small
$H^{1/2}$ neighborhood of $f_0$, and the solution map is
locally Lipschitz into this intersection. It satisfies
\eqref{localE} with $r=1/2$ and $G=N_d(f)$.
\end{lemma}

\begin{proof}
We write
\[
Y_T=C([0,T];H^{1/2})\cap L^2([0,T];H^1)
\]
with norm
\[
\|f\|_{Y_T}
=\|f\|_{C([0,T];H^{1/2})}
+\|f\|_{L^2([0,T];H^1)} .
\]
Lemma~\ref{linear} bounds the linear term and the source integral in this norm,
uniformly for $T\leq1$. Integrating \eqref{Hsdiff} in time, we obtain
\begin{equation}\label{halfDiff}
\begin{aligned}
\|N_d(f)-N_d(g)\|_{L^1([0,T];H^{1/2})}
\leq
&C_d\left(
T+\|f\|_{L^2([0,T];H^1)}^2
+\|g\|_{L^2([0,T];H^1)}^2
\right)\\
&\times\|f-g\|_{C([0,T];H^{1/2})}.
\end{aligned}
\end{equation}

Denote the Duhamel integral in \eqref{mildEq} by $\mathcal D(f)$.
Let $C_0\geq1$ be the constant in Lemma~\ref{linear} at $r=1/2$, and let
$K\geq1$ be a positive constant such that $C_0C_d\leq K$. Choose
\[
M=2\|f_0\|_{H^{1/2}}+1,
\qquad
0<\eta\leq(16KM)^{-1},
\qquad
0<T\leq\eta^2,
\qquad
\|P_\cdot f_0\|_{L^2([0,T];H^1)}<\frac{\eta}{4}.
\]
Consider the closed set
\[
\mathcal B
=\left\{
f\in Y_T:
\|f\|_{C([0,T];H^{1/2})}\leq M,
\qquad
\|f\|_{L^2([0,T];H^1)}\leq\eta
\right\}.
\]
For $f,g\in\mathcal B$, we deduce from \eqref{halfDiff} that
\[
\|\mathcal D(f)\|_{Y_T}
\leq K(T+\eta^2)M
\leq\frac{\eta}{8},
\]
and
\[
\|\mathcal D(f)-\mathcal D(g)\|_{Y_T}
\leq K(T+2\eta^2)\|f-g\|_{Y_T}
\leq\frac12\|f-g\|_{Y_T}.
\]
If
\[
C_0\|g_0-f_0\|_{H^{1/2}}<\frac{\eta}{4},
\]
then
\[
\|P_\cdot g_0\|_{L^2([0,T];H^1)}<\frac{\eta}{2},
\qquad
\|P_\cdot g_0\|_{C([0,T];H^{1/2})}
\leq
\|f_0\|_{H^{1/2}}+\frac{\eta}{4}
\leq M-\frac{\eta}{8}.
\]
Hence
\[
g\longmapsto P_\cdot g_0+\mathcal D(g)
\]
is a contraction from $\mathcal B$ into itself. For the two fixed points
corresponding to the initial phases $f_0$ and $g_0$, we have
\[
\|f-g\|_{Y_T}
\leq
C_0\|f_0-g_0\|_{H^{1/2}}
+\frac12\|f-g\|_{Y_T}.
\]
The same estimate holds for any two data in this neighborhood, which
proves local Lipschitz dependence.  Lemma~\ref{compare} ensures uniqueness in all
of $Y_T$, and \eqref{localE} follows from Lemma~\ref{linear}.
\end{proof}

\section{The sign identity and the phase energy}\label{energy}
For a solution with $u-u_\infty\in C(0, T;H^2)\cap C^1(0, T;H^1)$, we test \eqref{flow} against $u_t$. Since $\Rea(\bar u u_t)=0$, we obtain
\[
 E(u(t))+\int_0^t\!\int_\R |u_r|^2\dd x\dd r=E(u_0).
\]
Thus, subject to the constraint $|u|=1$, \eqref{flow} is the negative
$L^2$-gradient flow of the half-harmonic energy.

We now turn to an energy identity adapted to the real phase. Although
the associated phase energy differs from the map energy $E(u)$, we
will show that the interaction between the positive- and
negative-frequency components in the Fourier decomposition produces a
nonnegative term in the phase energy identity. This favorable sign
plays a crucial role in the phase energy estimates below.

We introduce four real functions associated with the map:
\begin{equation*}
 e=\Rea(\bar u\Lambda u),\qquad
 \tau=\Ima(\bar u\Lambda u),\qquad
 q=\Ima(\bar u u_x),\qquad g=Hq.
\end{equation*}
Then $e=\Gamma(u)$, and for $u=u_\infty B_de^{if}$ we have
$q=\Theta_d'+f_x$. All pairings below are real $L^2$ pairings.
 The function $\tau$ is the tangential component of $\Lambda u$. 

 \subsection{Two pointwise identities}
  The identities below hold for $H^2$ circle-valued maps of every degree.
The same calculation will be used with two choices of fixed
reference phase.
\begin{lemma}\label{splitId}
Let $u:\R\to\Sone$ satisfy $u-u_\infty\in H^2$.
Then $e,\tau,q,g,\Gamma(a),\Gamma(b)\in H^1$ and
\begin{equation}\label{splitPoint}
 e=\Gamma(a)+\Gamma(b),\qquad q+H\tau=\Gamma(a)-\Gamma(b).
\end{equation}
In particular, $\Gamma(a)\Gamma(b)$ is nonnegative and integrable.
\end{lemma}

\begin{proof}
Let $f-f_\infty\in H^2$ for some $f_\infty\in\C$. We first prove
\begin{equation}\label{kernelId}
 \Gamma(f)=\Rea(\bar f\Lambda f)-\tfrac12\Lambda|f|^2 .
\end{equation}
Indeed, for fixed $x$,
\begin{equation}\label{algebra-equality}
 2\Rea\bigl(\overline{f(x)}(f(x)-f(y))\bigr)
       -|f(x)|^2+|f(y)|^2=|f(x)-f(y)|^2 .
\end{equation}
Denote by $\Lambda_\rho$ and $\Gamma_\rho$ the integrals in
\eqref{density} restricted to $|x-y|>\rho$. Integrating
\eqref{algebra-equality} in $y$ against $(2\pi|x-y|^2)^{-1}$, we find
\[
 \Rea\bigl(\overline{f(x)}\Lambda_\rho f(x)\bigr)
       -\tfrac12\Lambda_\rho |f|^2(x)=\Gamma_\rho(f)(x).
\]
For $h=f$ or $|f|^2$, $h'\in H^1$ and $0<z<1$, we have
\begin{align*}
 |2h(x)-h(x+z)-h(x-z)|\le\int_0^z|h'(x-r)-h'(x+r)|\dd r\le C\|h''\|_2 z^{3/2}.
\end{align*}
Consequently the symmetrized integrand of $\Lambda_\rho h$ is bounded
by $Cz^{-1/2}$ near zero. For $\Gamma_\rho(f)$ we use
\[
 |f(x)-f(y)|\le\min\{\|f'\|_\infty|x-y|,2\|f\|_\infty\}.
\]
For $|x-y|\ge1$, 
\[|\Rea\bigl(\overline{f(x)}(f(x)-f(y))\bigr)|+
       \left||f(x)|^2-|f(y)|^2\right|\leq C\|f\|_\infty^2|x-y|^{-2}.\]
Let $\rho\downarrow0$, the singular integral formula
for the half-Laplacian \cite{Stein,DNPV}, applied to $f-f_\infty$
and $|f|^2-|f_\infty|^2$, proves \eqref{kernelId}.
By the $H^1$ product estimate and \eqref{gagliardo}, $\Gamma(f)\in H^1$ and 
\[
 \int_\R\Gamma(f)\dd x=\|\Lambda^{1/2}(f-f_\infty)\|_2^2 .
\]

We next use the Fourier supports of $a-u_\infty$ and $b$. By definition,
\begin{equation}\label{splitDeriv}
 \Lambda a=-ia_x,\qquad \Lambda b=ib_x .
\end{equation}
Both $\bar a-\bar u_\infty$ and $b$ have Fourier support in
$(-\infty,0]$. The same holds for $\bar a b$, since for $h\in H^2$,
\[
 \|\widehat h\|_1
 \le \|(1+\xi^2)^{-1}\|_2\|(1+\xi^2)\widehat h\|_2<\infty,
\]
and convolution preserves this half-line. Thus
\begin{equation}\label{splitProd}
 \Lambda(\bar a b)=i\partial_x(\bar a b)
                  =(\Lambda\bar a)b+\bar a\Lambda b .
\end{equation}
It follows from \eqref{kernelId} that
\begin{align*}
 \Gamma(a+b)-\Gamma(a)-\Gamma(b)=\Rea(\bar a\Lambda b+\bar b\Lambda a)-\Lambda\Rea(\bar a b)=\Rea\bigl(\bar a\Lambda b+(\Lambda\bar a)b-\Lambda(\bar a b)\bigr)=0.
\end{align*}
Since $|u|=1$, this proves the first equality in \eqref{splitPoint}.

To prove the second one, we compute from \eqref{splitDeriv}
\begin{align*}
 \bar u\Lambda u
 &=-i\bar a a_x+i\bar b b_x+i\bar a b_x-i\bar b a_x,\\
 \tau
 &=\tfrac12\partial_x(|b|^2-|a|^2)+\Rea(\bar a b_x-\bar b a_x).
\end{align*}
The same argument applies to $\bar a b_x$ and $\bar b a_x$,
since $a_x,b_x\in H^1$ have integrable Fourier transforms. Thus
\[
 H(\bar a b_x)=i\bar a b_x,\qquad H(\bar b a_x)=-i\bar b a_x.
\]
Taking real parts, we obtain
\[
 H\Rea(\bar a b_x)=-\Ima(\bar a b_x),\qquad
 H\Rea(\bar b a_x)=\Ima(\bar b a_x).
\]
Hence
\begin{equation}\label{Htausplit}
 H\tau=\tfrac12\Lambda(|b|^2-|a|^2)-\Ima(\bar a b_x+\bar b a_x).
\end{equation}
Adding $q=\Ima(\bar u u_x)$ cancels the two mixed terms. We obtain
\begin{align*}
 q+H\tau
 &=\Ima(\bar a a_x+\bar b b_x)+\tfrac12\Lambda(|b|^2-|a|^2)\\
 &=\bigl(\Rea(\bar a\Lambda a)-\tfrac12\Lambda|a|^2\bigr)
   -\bigl(\Rea(\bar b\Lambda b)-\tfrac12\Lambda|b|^2\bigr)\\
 &=\Gamma(a)-\Gamma(b).
\end{align*}
All the identities hold in $H^1$ by the product estimate and the
boundedness of $H$ on $H^1$. The last assertion follows from
\eqref{density} and Cauchy--Schwarz.
\end{proof}

\subsection{The sign of the mixed term} The next lemma determines the sign of the pair $ \langle Hq,\tau\rangle$.
\begin{lemma}\label{sign}
Under the assumptions of Lemma~\ref{splitId}, we have
\begin{equation}\label{pairing}
 \langle Hq,\tau\rangle
 =\|\tau\|_2^2+2\int_\R\Gamma(a)\Gamma(b)\dd x
 \ge\|\tau\|_2^2 .
\end{equation}
In particular, if $u=u_\infty e^{i\phi}$ for some real $\phi\in H^2$,
then $q=\phi_x$ and $Hq=\Lambda\phi$.
\end{lemma}

\begin{proof}
Since 
$$2\Rea(\bar u u_x)=\partial_x|u|^2=0,$$ 
we have
\[
 u_x=iqu,\qquad \Lambda u=(e+i\tau)u,\qquad
 |u_x|^2=q^2,\qquad |\Lambda u|^2=e^2+\tau^2 .
\]
By Plancherel's identity and the $L^2$ isometry of $H$,
\begin{equation}\label{normchain}
 \|g\|_2^2=\|q\|_2^2=\|u_x\|_2^2
 =\|\Lambda u\|_2^2=\|e\|_2^2+\|\tau\|_2^2 .
\end{equation}
On the other hand, $H^2=-I$ on $L^2$ yields
\[
 \|g-\tau\|_2^2=\|H(g-\tau)\|_2^2
 =\|q+H\tau\|_2^2=\|\Gamma(a)-\Gamma(b)\|_2^2 .
\]
Using both identities in \eqref{splitPoint}, we deduce
\begin{align*}
 2\langle g,\tau\rangle
 &=\|g\|_2^2+\|\tau\|_2^2-\|g-\tau\|_2^2\\
 &=2\|\tau\|_2^2+\|\Gamma(a)+\Gamma(b)\|_2^2
                       -\|\Gamma(a)-\Gamma(b)\|_2^2\\
 &=2\|\tau\|_2^2+4\int_\R\Gamma(a)\Gamma(b)\dd x .
\end{align*}
Dividing by two proves \eqref{pairing}. The last assertion follows
by differentiating $u=u_\infty e^{i\phi}$.
\end{proof}

\subsection{Energy identities} At the end of this section, we  compare the phase energy of $f$ with a fixed real function $h$. The choice $h=0$
will be useful for rough initial data. For $h=f_0$, the initial
phase energy $J(f_0-h)$ vanishes, and the resulting estimate
controls the change of phase under rescaling.

\begin{lemma}\label{energyId}
Let $u=u_\infty B_de^{if}$ be the strong solution in Lemma~\ref{degLocal}.
For $h\in H^1(\R;\R)$ put $z=f-h$ and $q_h=\Theta_d'+h_x$. Then
\[
 \frac{\dd}{\dd t}E(u(t))=-\|u_t(t)\|_2^2
\]
and
\begin{equation}\label{refEnergy}
 \begin{aligned}
 J(z(t))+\int_0^t\|\tau(r)\|_2^2\dd r+2\int_0^t\!\int_\R\Gamma(a)\Gamma(b)\dd x\dd r=J(z(0))+\int_0^t\langle Hq_h,\tau(r)\rangle\dd r .
 \end{aligned}
\end{equation}
Moreover, $\psi=f-f_0$ is the unique real phase change in
$C(H^2)\cap C^1(H^1)$ satisfying $u=u_0e^{i\psi}$ and $\psi(0)=0$.
For all $0\le t<T_*$ it satisfies \eqref{phase-energy-outline}.
\end{lemma}

\begin{proof}
For $z\in C(H^1)\cap C^1(L^2)$, we have
\[
 \frac{J(z(t+\varepsilon))-J(z(t))}{\varepsilon}
 =\frac12\left\langle\Lambda\bigl(z(t+\varepsilon)+z(t)\bigr),
                       \frac{z(t+\varepsilon)-z(t)}{\varepsilon}\right\rangle .
\]
Both factors converge in $L^2$. By taking $\varepsilon$ tends to $0$, we conclude that
\begin{equation}\label{gradient}
 \frac{\dd}{\dd t}J(z(t))=\langle\Lambda z(t),z_t(t)\rangle .
\end{equation}
Applying the same calculation to $u-u_\infty$ and using
$u_t=-iu\tau$, we obtain
\begin{align*}
 \frac{\dd}{\dd t}E(u(t))=\Rea\int_\R\overline{\Lambda u}\,u_t\dd x
 =\Rea\int_\R(e-i\tau)(-i\tau)\dd x=-\|\tau\|_2^2=-\|u_t\|_2^2 .
\end{align*}

For the real phase we have
\[
 z_t=-\tau,\qquad z_x=q-q_h,\qquad \Lambda z=Hq-Hq_h .
\]
Substituting in \eqref{gradient} and applying Lemma~\ref{sign}, we find
\begin{align*}
 \frac{\dd}{\dd t}J(z(t))=-\langle Hq,\tau\rangle+\langle Hq_h,\tau\rangle=-\|\tau\|_2^2-2\int_\R\Gamma(a)\Gamma(b)\dd x+\langle Hq_h,\tau\rangle .
\end{align*}
The two densities depend continuously on time in $L^2$ by
\eqref{kernelId}. Integration in time proves \eqref{refEnergy}.

Take $h=f_0$. Since $(u_0)_x=iu_0 q_{f_0}$, we have
\[
 \langle Hq_{f_0},\tau\rangle
 \le \tfrac12\|Hq_{f_0}\|_2^2+\tfrac12\|\tau\|_2^2
 =\tfrac12\|(u_0)_x\|_2^2+\tfrac12\|\tau\|_2^2 .
\]
Using $z(0)=0$ and discarding the third term in the left hand side of \eqref{refEnergy} proves
\[J(\psi(t))+\frac12\int_0^t\|u_r(r)\|_2^2\dd r\le \frac t2\|(u_0)_x\|_2^2.\]
 Finally, $\psi=f-f_0$ has the asserted
regularity by Lemma~\ref{degLocal}. The difference of any two such
phases is a continuous $2\pi\Z$-valued function of $x$ in $L^2(\R)$,
and hence vanishes.
\end{proof}

\section{Global existence for \texorpdfstring{$H^2$}{H2} initial maps}\label{limits}
Assume for the moment that $T_*<\infty$. By Lemma~\ref{energyId},
\[
 \int_0^{T_*}\|u_t\|_2^2\dd t\le E(u_0),\quad\sup_{t<T_*}J(f(t)-f_0)\le\tfrac12T_*\|(u_0)_x\|_2^2 .
\]
The first estimate allows us to obtain a nonconstant stationary limit. The second provides a real phase of finite energy for a rotation of this limit. In this section, we will  show that these two properties are incompatible.
\subsection{Compactness of real phases}
Changing variables by $x=x_0+\lambda y$ with $\lambda>0$, we obtain
\[
 [\vartheta(x_0+\lambda\,\cdot)]_{1/2}^2=[\vartheta]_{1/2}^2,\quad\|\vartheta(x_0+\lambda\,\cdot)\|_2^2=\lambda^{-1}\|\vartheta\|_2^2\quad(\vartheta\in H^{1/2}).
\]

\begin{lemma}\label{phaseLim}
Suppose that $\vartheta_n\in H^{1/2}_{\mathrm{loc}}(\R;\R)$,
\[
 \sup_n[\vartheta_n]_{1/2}^2\le M<\infty,\quad e^{i\vartheta_n}\longrightarrow\omega\quad\text{in }L^2_{\mathrm{loc}}(\R).
\]
Along a subsequence there are integers $k_n$ and a real function $\Theta\in
H^{1/2}_{\mathrm{loc}}(\R)$ such that
\[
 \vartheta_n-2\pi k_n\longrightarrow\Theta\quad\text{in }L^2_{\mathrm{loc}}(\R),\quad e^{i\Theta}=\omega\quad\text{a.e.},\quad [\Theta]_{1/2}^2\le M.
\]
\end{lemma}
\begin{proof}
We set $I_R=(-R,R)$ for $R\ge1$ and $c_n=\frac12\int_{I_1}\vartheta_n(y)\dd y$ and choose $k_n\in\Z$ with $|c_n-2\pi k_n|\le\pi$. For the new phase $v_n=\vartheta_n-2\pi k_n$ we have
\[
 e^{iv_n}=e^{i\vartheta_n},\quad [v_n]_{1/2}=[\vartheta_n]_{1/2},\quad\left|\frac12\int_{I_1}v_n(y)\dd y\right|\le\pi.
\]
Jensen's inequality on $I_1$, followed by $|x-y|\le R+1$ on $I_R\times I_1$, implies
\begin{align*}
 \|\vartheta_n-c_n\|_{L^2(I_R)}^2&\le \tfrac12\int_{I_R}\!\int_{I_1} |\vartheta_n(x)-\vartheta_n(y)|^2\dd y\dd x\le \tfrac12(R+1)^2 M,\\
 \|v_n\|_{L^2(I_R)}^2&\le (R+1)^2 M+4\pi^2R.
\end{align*}
Thus a single choice of $k_n$ bounds $v_n$ in $H^{1/2}(I_R)$ for every fixed $R$.

The embedding $H^{1/2}(I_R)\hookrightarrow L^2(I_R)$ is compact \cite[Theorem~7.1]{DNPV}. By a diagonal argument,
\[
 v_n\longrightarrow\Theta\quad\text{in }L^2(I_R)\quad\text{for every }R\ge1 .
\]
Moreover,
\[
 \|e^{i\vartheta_n}-e^{i\Theta}\|_{L^2(I_R)}=\|e^{iv_n}-e^{i\Theta}\|_{L^2(I_R)}\le\|v_n-\Theta\|_{L^2(I_R)}\longrightarrow0.
\]
Uniqueness of the local $L^2$ limit shows that $e^{i\Theta}=\omega$. After passing to a further subsequence, we have $v_n\to\Theta$ almost everywhere on $\R$. The differences then converge for almost every pair $(x,y)$. By Fatou's lemma on $\R^2$,
\[
 [\Theta]_{1/2}^2\le\liminf_{n\to\infty}\iint_{\R^2}\frac{|v_n(x)-v_n(y)|^2}{|x-y|^2}\dd x\dd y\le M.
\]
This bound and the local $L^2$ convergence imply $\Theta\in H^{1/2}_{\mathrm{loc}}(\R)$.
\end{proof}

\subsection{Real phases of stationary maps}
To apply the classification of Millot and Sire we recall their weak formulation \cite[Definition~4.1 and Proposition~4.2]{MS}. A finite energy map $\omega:\R\to\Sone$ is half-harmonic on $\R$ if for each bounded open interval $I$,
\[
 \langle\Lambda\omega,\zeta\rangle=0\quad\text{for every }\zeta\in H^{1/2}_{00}(I;\R^2)\text{ with }\zeta\cdot\omega=0\text{ a.e. on }I.
\]
Here $H^{1/2}_{00}(I;\R^2)$ consists of fields in $H^{1/2}(\R;\R^2)$ that vanish almost everywhere outside $I$. We identify $\C$ with $\R^2$ and use the real pairing
\[
 \langle\Lambda\omega,\zeta\rangle =\frac1{2\pi}\iint_{\R^2} \frac{(\omega(x)-\omega(y))\cdot(\zeta(x)-\zeta(y))} {|x-y|^2}\dd x\dd y.
\]
Cauchy--Schwarz bounds the absolute value of this pairing by $[\omega]_{1/2}[\zeta]_{1/2}/(2\pi)$. Thus finite energy suffices even if $\omega-u_\infty$ lies outside $L^2(\R)$.

In the following classification $m$ denotes the number of factors, counted with multiplicity. The sign $\sigma$ is the same for all of them.
\begin{theorem}[{\cite[Theorem~4.25]{MS}}]\label{classify}
Every nonconstant entire weak half-harmonic map $\omega:\R\to\Sone$ of finite energy has the form
\begin{equation}\label{blaschke}
 \omega(x)=e^{i\beta}\prod_{j=1}^{m}\left(\frac{x-p_j-ia_j}{x-p_j+ia_j}\right)^{\sigma},\quad m\ge1,\quad \sigma\in\{1,-1\},
\end{equation}
where $m$ is an integer, $\beta,p_j\in\R$ and $a_j>0$.
\end{theorem}

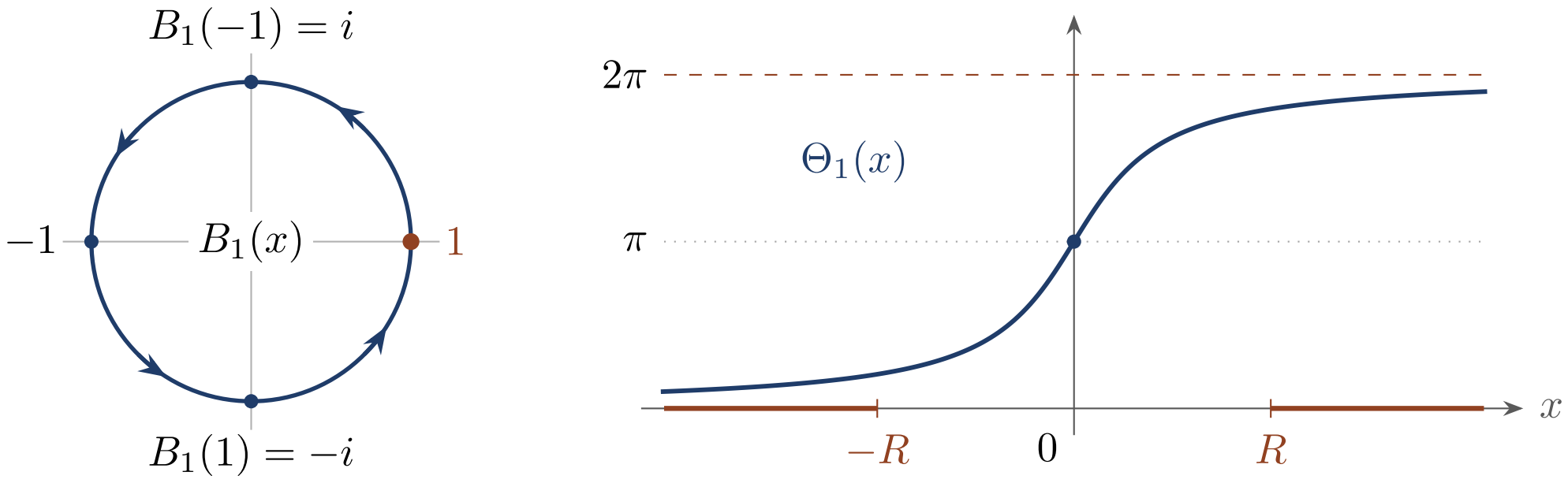
\begin{figure}[htbp]
\centering
\begin{tikzpicture}[font=\small,>=Stealth]
 \begin{scope}[shift={(0,1.55)}]
  \draw[black!30] (-1.58,0)--(1.58,0) (0,-1.58)--(0,1.58);
  \draw[ink,line width=1pt] (0,0) circle(1.34);
  \foreach \a in {45,135,225,315}{
   \draw[ink,line width=1pt,-{Stealth[length=2.3mm]}] (\a:1.34) arc (\a:\a+13:1.34);
  }
  \foreach \a in {90,180,270}{\fill[ink] (\a:1.34) circle(1.7pt);}
  \fill[accent] (1.34,0) circle(2pt);
  \node[above] at (0,1.48) {$B_1(-1)=i$};
  \node[below] at (0,-1.48) {$B_1(1)=-i$};
  \node[left] at (-1.49,0) {$-1$};
  \node[right,accent] at (1.49,0) {$1$};
  \node at (0,0) [fill=white,inner sep=2pt] {$B_1(x)$};
 \end{scope}
 \begin{scope}[shift={(6.9,.15)},x=.55cm,y=2.8cm]
  \draw[black!65,->] (-6.6,0)--(6.85,0) node[right] {$x$};
  \draw[black!65,->] (0,-.08)--(0,1.18);
  \draw[accent,dashed] (-6.25,1)--(6.25,1);
  \draw[black!35,dotted] (-6.25,.5)--(6.25,.5);
  \node[left] at (-6.25,1) {$2\pi$};
  \node[left] at (-6.25,.5) {$\pi$};
  \node[below left] at (0,-.03) {$0$};
  \draw[ink,line width=1.1pt] plot[smooth,domain=-6.3:6.3,samples=105]
   (\x,{.5+atan(\x)/180});
  \fill[ink] (0,.5) circle(1.7pt);
  \node[ink] at (-3.35,.74) {$\Theta_1(x)$};
  \draw[accent,very thick] (3,0)--(6.25,0) (-6.25,0)--(-3,0);
  \foreach \x in {-3,3}{\draw[accent] (\x,-.028)--(\x,.028);}
  \node[below,accent] at (-3,-.03) {$-R$};
  \node[below,accent] at (3,-.03) {$R$};
 \end{scope}
\end{tikzpicture}
\caption{As $x$ increases, $B_1(x)$ makes one turn and returns to $1$. Its lift $\Theta_1(x)=\pi+2\arctan x$ has limits $0$ and $2\pi$. Pairs of points on the two marked half-lines yield the lower bound in \eqref{opposite-ends}.}
\label{fig:lift}
\end{figure}

The change of argument in \eqref{blaschke} is $2\pi\sigma m$. Figure~\ref{fig:lift} illustrates the case of one factor. We show that every locally $H^{1/2}$ phase has the same change of argument.

\begin{lemma}\label{constant}
Let $\omega:\R\to\Sone$ be an entire weak half-harmonic map. If $\omega=e^{i\Theta}$ for some real $\Theta\in H^{1/2}_{\mathrm{loc}}(\R)$ with $[\Theta]_{1/2}<\infty$, then $\omega$ is constant. In particular, every half-harmonic limit in Lemma~\ref{phaseLim} is constant.
\end{lemma}
\begin{proof}
The estimate $|e^{ia}-e^{ib}|\le |a-b|$ implies $[\omega]_{1/2}\le[\Theta]_{1/2}<\infty$. Suppose that $\omega$ is nonconstant. By Theorem~\ref{classify} it has the form \eqref{blaschke}. A smooth lift is
\[
 \Phi(x)=\beta+\sigma\sum_{j=1}^{m}\left(\pi+2\arctan\frac{x-p_j}{a_j}\right).
\]
Indeed, $e^{i(\pi+2\arctan r)}=(r-i)/(r+i)$. Since $a_j>0$,
\[
 \Phi'(x)=2\sigma\sum_{j=1}^m\frac{a_j}{(x-p_j)^2+a_j^2},\quad\Phi(+\infty)-\Phi(-\infty)=\int_\R\Phi'(x)\dd x=2\pi\sigma m.
\]
In particular, $\Phi(-\infty)=\beta$ and $\Phi(+\infty)=\beta+2\pi\sigma m$. To compare the two phases, we observe that on every bounded interval $I$ the function $(\Theta-\Phi)/(2\pi)$ belongs to $H^{1/2}(I)$ and takes integer values almost everywhere. By \cite[Corollary~1]{Brezis} (or \cite[Lemma~13]{BBMhalf}) it is constant almost everywhere on $I$. Applying this conclusion on the nested intervals $(-j,j)$, $j=1,2,\ldots$, we obtain one integer $k$ such that
\[
 \Theta=\Phi+2\pi k\quad\text{a.e. on }\R,\quad [\Theta]_{1/2}=[\Phi]_{1/2}.
\]

We choose $R>0$ so large that
\[
 |\Phi(x)-(\beta+2\pi\sigma m)|\le\tfrac{\pi m}{2}\quad(x\ge R),\quad |\Phi(y)-\beta|\le\tfrac{\pi m}{2}\quad(y\le-R).
\]
It follows that $|\Phi(x)-\Phi(y)|\ge\pi m$ whenever $x\ge R$ and $y\le-R$. For every $L>R$, we deduce
\begin{equation}\label{opposite-ends}
 \begin{aligned}
 [\Theta]_{1/2}^2=[\Phi]_{1/2}^2&\ge \pi^2 m^2\int_R^L\int_{-\infty}^{-R}\frac{\dd y\dd x}{(x-y)^2}=\pi^2m^2\int_R^L\frac{\dd x}{x+R}=\pi^2m^2\log\frac{L+R}{2R}.
 \end{aligned}
\end{equation}
Letting $L\to\infty$ contradicts the finiteness of $[\Theta]_{1/2}$.
\end{proof}

\subsection{Uniform estimates under a gradient bound}
We next derive estimates which are uniform after rescaling. The spatial estimate ensures compactness in $C^1_{\rm loc}$. The time estimate allows us to select a time with small tension while keeping the derivative at the origin close to one.

\begin{lemma}\label{unitSmooth}
Let $v$ solve \eqref{flow} on $[-2,0]\times\R$ with $v-v_\infty\in C([-2,0];H^2)\cap C^1([-2,0];H^1)$ for a constant $v_\infty\in\Sone$. Suppose that
\begin{equation}\label{unitBound}
 |v|=1,\quad\sup_{-2\le s\le0}\|v_y(s)\|_\infty\le1.
\end{equation}
There is an absolute positive constant $C$ such that
\begin{equation}\label{spaceBound}
 \sup_{-1\le s\le0}\|v(s)\|_{C^{1,1/2}(\R)}\le C
\end{equation}
and, for $-1\le s<s+h\le0$,
\begin{equation}\label{timeBound}
 \|v_y(s+h)-v_y(s)\|_\infty\le Ch^{1/2}.
\end{equation}
\end{lemma}
\begin{proof}
\proofstep{1}{H\"older continuity of the source.}
We fix $s$ and suppress it in the notation. For the increment $\Delta_zv(y)=v(y)-v(y-z)$, we have by \eqref{unitBound}
\[
 |\Delta_zv(y)|\le\min\{|z|,2\},\quad\|\Gamma(v)\|_\infty\le\frac1{2\pi}\int_\R\frac{\min\{|z|^2,4\}}{|z|^2}\dd z\le C.
\]
We can group the four terms in $\Delta_zv(y+h)-\Delta_zv(y)$ using two different ways:
\[
\begin{aligned}
\Delta_zv(y+h)-\Delta_zv(y)
&=\bigl(v(y+h)-v(y+h-z)\bigr)
-\bigl(v(y)-v(y-z)\bigr)\\
&=\bigl(v(y+h)-v(y)\bigr)
-\bigl(v(y+h-z)-v(y-z)\bigr).
\end{aligned}
\]
The first grouping gives two increments of length $|z|$, while the
second gives two increments of length $|h|$.
Applying the Lipschitz bound in both ways, we get
\[
 |\Delta_zv(y+h)-\Delta_zv(y)|\le 2\min\{|h|,|z|\}\le 2|h|^{3/4}|z|^{1/4}.
\]
Using $\big||A|^2-|B|^2\big|\le(|A|+|B|)|A-B|$ in \eqref{density}, we obtain
\begin{align*}
 |\Gamma(v)(y+h)-\Gamma(v)(y)|&\le C|h|^{3/4}\int_\R\frac{\min\{|z|,2\}|z|^{1/4}}{|z|^2}\dd z\\
 &\le C|h|^{3/4}\left(\int_0^1 r^{-3/4}\dd r+\int_1^\infty r^{-7/4}\dd r\right)\le C|h|^{3/4}.
\end{align*}
Since $|v|=1$, we have
\[
 |\Delta_h F_v(y)|\le |\Delta_h\Gamma(v)(y)|+\|\Gamma(v)\|_\infty\min\{|h|,2\}.
\]
All these bounds hold at each $s\in[-2,0]$ with the same constant. Consequently,
\begin{equation}\label{Fholder}
 \sup_{-2\le s\le0}\|F_v(s)\|_{C^{3/4}(\R)}\le C.
\end{equation}

\proofstep{2}{Derivative estimates for the Poisson semigroup.}
We use $P_\ell f=p_\ell*f$, where $p_{\ell}$ is the Poisson kernel.
For $k=1,2$ the derivative $p_\ell^{(k)}$ has integral zero. Thus for $f\in C^{3/4}(\R)$ we have
\[
 \partial_y^k P_\ell f(y)=\int_\R p_\ell^{(k)}(z)\big(f(y-z)-f(y)\big)\dd z.
\]
Using the Changing  of variable $z=\ell r$, we obtain
\begin{align*}
 \|\partial_y^k P_\ell f\|_\infty&\le [f]_{C^{3/4}}\int_\R |p_\ell^{(k)}(z)|\,|z|^{3/4}\dd z\\
 &=\ell^{3/4-k}[f]_{C^{3/4}}\int_\R |p_1^{(k)}(r)|\,|r|^{3/4}\dd r\le C\ell^{3/4-k}[f]_{C^{3/4}}.
\end{align*}

To estimate the H\"older seminorm of $w=\partial_yP_\ell f$, we combine the two bounds
\[
 |w(y+h)-w(y)|\le\min\{2\|w\|_\infty,|h|\|w_y\|_\infty\}\le(2\|w\|_\infty\|w_y\|_\infty)^{1/2}|h|^{1/2}.
\]
The powers of $\ell$ for $k=1$ and $k=2$ are $-1/4$ and $-5/4$, respectively. Their average is $-3/4$. Including the supremum norm, we conclude that for $0<\ell\le2$,
\begin{equation}\label{poisson}
 \|\partial_yP_\ell f\|_\infty\le C\ell^{-1/4}\|f\|_{C^{3/4}},\quad\|\partial_yP_\ell f\|_{C^{1/2}}\le C\ell^{-3/4}\|f\|_{C^{3/4}}.
\end{equation}

\proofstep{3}{Spatial regularity on the shorter interval.}
For each $s\in[-1,0]$ we have $s-1\in[-2,-1]$. We start Duhamel's formula at $s-1$, then
\[
 v(s)=P_1v(s-1)+\int_0^1 P_\ell F_v(s-\ell)\dd\ell.
\]
Here we applied the formula to $v-v_\infty$ and used $P_1v_\infty=v_\infty$.  For $k=1,2$,
\[
 \|\partial_y^k P_1v(s-1)\|_\infty\le\|p_1^{(k)}\|_1\|v(s-1)\|_\infty=\|p_1^{(k)}\|_1.
\]
The estimate for $w$ in Step~2 therefore bounds $\|\partial_yP_1v(s-1)\|_{C^{1/2}}$ uniformly in $s$.

For the integral term, we first restrict $\ell$ to $[\varepsilon,1]$. Since $F_v=v_s+\Lambda v\in C([-2,0];H^1)$ and the kernel is smooth for $\ell\ge\varepsilon$, we can differentiate under this integral. To pass to $\varepsilon=0$, we use \eqref{Fholder} and \eqref{poisson}. For $0<\delta<\varepsilon\le1$ we have
\begin{align*}
 \left\|\int_\delta^\varepsilon P_\ell F_v(s-\ell)\dd\ell\right\|_\infty&\le C\varepsilon,\\
 \left\|\int_\delta^\varepsilon\partial_yP_\ell F_v(s-\ell)\dd\ell\right\|_{C^{1/2}}&\le C\int_\delta^\varepsilon\ell^{-3/4}\dd\ell\le 4C\varepsilon^{1/4}.
\end{align*}
Thus the truncated integrals converge uniformly and their derivatives converge in $C^{1/2}$. We obtain
\[
 \|v_y(s)\|_{C^{1/2}}\le\|\partial_yP_1v(s-1)\|_{C^{1/2}}+C\int_0^1\ell^{-3/4}\dd\ell\le C.
\]
Together with $|v|=1$, this proves \eqref{spaceBound}.

\proofstep{4}{Time continuity of the spatial derivative.}
We now start the same formula at $s$ and evaluate it at $s+h$. Since $P_h$ commutes with spatial differentiation, we have
\[
 v_y(s+h)-v_y(s)=P_hv_y(s)-v_y(s)+\int_0^h\partial_yP_\ell F_v(s+h-\ell)\dd\ell.
\]
Since $\int_\R p_h=1$, the spatial bound from Step~3 yields
\begin{align*}
 \|P_hv_y(s)-v_y(s)\|_\infty&\le [v_y(s)]_{C^{1/2}}\int_\R p_h(z)|z|^{1/2}\dd z\\
 &= h^{1/2}[v_y(s)]_{C^{1/2}}\int_\R p_1(r)|r|^{1/2}\dd r\le Ch^{1/2}.
\end{align*}
For the integral, the supremum norm estimate in \eqref{poisson} and the source bound \eqref{Fholder} yield
\[
 \left\|\int_0^h\partial_yP_\ell F_v(s+h-\ell)\dd\ell\right\|_\infty\le C\int_0^h\ell^{-1/4}\dd\ell=\tfrac{4C}{3}h^{3/4}.
\]
Since $0<h\le1$, the two estimates imply \eqref{timeBound}.  The constants come from \eqref{unitBound} and the kernel $p_1$, so they are independent of the original spatial center and scale.
\end{proof}

\subsection{Stationary limits at finite singular times}
Along the flow, the tension $\Lambda u-\Gamma(u)u$ equals $-u_t$. The energy inequality therefore bounds the time integral of the squared $L^2$ norm of the tension. After rescaling, we will use this integral to select times with small tension. Lemma~\ref{unitSmooth} will ensure that the limit at these times still has a nonzero derivative at the origin.
\begin{lemma}\label{rescale}
Let $u$ solve \eqref{flow} on $[0,T_*)$, where $0<T_*<\infty$ and $u-u_\infty\in C([0,T_*);H^2)\cap C^1([0,T_*);H^1)$. Suppose that
\[
 \sup_{t<T_*}\|u_x(t)\|_\infty=\infty,\quad E(u(t))+\int_0^t\|u_r(r)\|_2^2\dd r\le E(u_0)\quad(0\le t<T_*).
\]
There exist times $t_n\to T_*$, points $x_n\in\R$, and scales $\lambda_n\downarrow0$ such that
\[
 w_n(y)=u(t_n,x_n+\lambda_n y)\longrightarrow\omega(y)\quad\text{in }C^1_{\mathrm{loc}}(\R),\quad\|\Lambda w_n-\Gamma(w_n)w_n\|_2\longrightarrow0.
\]
The limit $\omega:\R\to\Sone$ is an entire weak half-harmonic map with
\[
 E(\omega)\le E(u_0),\qquad |\omega_y(0)|=1.
\]
\end{lemma}
\begin{proof}
\proofstep{1}{First hitting times and rescaling.}
We choose strictly increasing levels $M_n\to\infty$ with $M_1>\|u_x(0)\|_\infty$. Continuity in $H^2$ and Sobolev embedding imply that $t\mapsto\|u_x(t)\|_\infty$ is continuous. Let $T_n$ be the first time this function reaches $M_n$. Since it is bounded on each compact subinterval of $[0,T_*)$, we have
\begin{equation}\label{hitBounds}
 T_n\uparrow T_*,\quad\sup_{0\le t\le T_n}\|u_x(t)\|_\infty=\|u_x(T_n)\|_\infty=M_n.
\end{equation}
Since $u_x(T_n)\in H^1(\R)\subset C_0(\R)$, the maximum is attained at some $x_n\in\R$. Set
\[
|u_x(T_n,x_n)|=M_n,\quad \lambda_n=M_n^{-1},\quad v_n(s,y)=u(T_n+\lambda_n s,x_n+\lambda_n y).
\]
For large $n$ we have $T_n-2\lambda_n>0$, so $v_n$ is defined on $[-2,0]\times\R$. In the singular integrals for $\Lambda$ and $\Gamma$, the change of variables $x'=x_n+\lambda_n y'$ yields the following identities at $t=T_n+\lambda_n s$ and $x=x_n+\lambda_n y$,
\[
 (v_n)_s(s,y)=\lambda_n u_t(t,x),\quad\Lambda v_n(s,y)=\lambda_n\Lambda u(t,x),\quad\Gamma(v_n)(s,y)=\lambda_n\Gamma(u)(t,x).
\]
Thus each $v_n$ solves \eqref{flow} in the strong class. By \eqref{hitBounds} and $(v_n)_y=\lambda_n u_x$,
\[
 |v_n|=1,\quad\sup_{-2\le s\le0}\|(v_n)_y(s)\|_\infty\le1,\quad |(v_n)_y(0,0)|=1.
\]
By Lemma~\ref{unitSmooth}, \eqref{spaceBound} and \eqref{timeBound} hold uniformly in $n$. 

\proofstep{2}{Small tension and a nonzero gradient.}
The energy inequality implies \[\int_0^{T_*}\|u_t(t)\|_2^2\dd t\le E(u_0).\] Changing variables in space, we find
\[
 \|(v_n)_s(s)\|_2^2=\lambda_n^2\int_\R|u_t(T_n+\lambda_n s,x_n+\lambda_n y)|^2\dd y=\lambda_n\|u_t(T_n+\lambda_n s)\|_2^2.
\]
The time substitution $t=T_n+\lambda_n s$ cancels the remaining factor of $\lambda_n$. Hence
\[
 \varepsilon_n:=\int_{-1}^0\|(v_n)_s(s)\|_2^2\dd s=\int_{T_n-\lambda_n}^{T_n}\|u_t(t)\|_2^2\dd t\longrightarrow0,
\]
since both endpoints approach $T_*$.

To retain the lower bound on the derivative, we average over a  shrinking interval ending at $s=0$. Put
\[
 \eta_n=\sqrt{\varepsilon_n}+\frac1n,\quad\eta_n\longrightarrow0,\quad 0\le\frac{\varepsilon_n}{\eta_n}\le\sqrt{\varepsilon_n}\longrightarrow0 .
\]
For large $n$ we have $\eta_n<1$. Thus there exists $s_n\in[-\eta_n,0]$ such that
\begin{equation}\label{goodtime}
 \|(v_n)_s(s_n)\|_2^2\le\frac1{\eta_n}\int_{-\eta_n}^0\|(v_n)_s(s)\|_2^2\dd s\le\frac{\varepsilon_n}{\eta_n}\le\sqrt{\varepsilon_n}.
\end{equation}
We set $t_n=T_n+\lambda_n s_n$ and $w_n=v_n(s_n,\cdot)$. Then
\[
 0\le\frac{T_n-t_n}{\lambda_n}=|s_n|\le\eta_n\to0,\quad t_n\to T_*.
\]
At $s_n$, we use \eqref{goodtime}, \eqref{timeBound} and $|(v_n)_y(0,0)|=1$ to obtain
\begin{align*}
 \|\Lambda w_n-\Gamma(w_n)w_n\|_2&=\|(v_n)_s(s_n)\|_2\le\varepsilon_n^{1/4},\\
 \bigl||w_n'(0)|-1\bigr|&\le \|(v_n)_y(s_n)-(v_n)_y(0)\|_\infty\le C\eta_n^{1/2}.
\end{align*}
Both right-hand sides tend to zero. 
\proofstep{3}{Local convergence and finite energy.}
By \eqref{spaceBound}, the maps $w_n$ are uniformly bounded in $C^{1,1/2}(\R)$. The Arzel\`a--Ascoli theorem on bounded intervals and a diagonal argument yield a subsequence converging to $\omega$ in $C^1_{\mathrm{loc}}(\R)$. Step~2 and the uniform bounds imply
\[
 |\omega|=1,\quad |\omega_y(0)|=1,\quad\|\omega_y\|_\infty\le1,\quad [\omega_y]_{C^{1/2}(\R)}\le C.
\]
In particular, $\omega$ is nonconstant. Spatial translations and dilations preserve the double integral in \eqref{gagliardo}, so $E(w_n)=E(u(t_n))$. By Fatou's lemma,
\begin{equation}\label{limitE}
 E(\omega)\le\liminf_{n\to\infty}E(w_n)=\liminf_{n\to\infty}E(u(t_n))\le E(u_0).
\end{equation}

\proofstep{4}{The pointwise stationary equation.}
To pass to the limit in $\Lambda w_n$, we must control both the singularity at zero and the contribution from distant points. For $h=w_n$ or $h=\omega$ we pair the increments at $z$ and $-z$ in the truncated integral. For $\rho>0$ we have
\begin{align*}
 \Lambda_\rho h(y)&:=\frac1\pi\int_{|z|>\rho}\frac{h(y)-h(y-z)}{z^2}\dd z=\frac1\pi\int_\rho^\infty\frac{2h(y)-h(y+z)-h(y-z)}{z^2}\dd z.
\end{align*}
For $0<z\le1$ the numerator satisfies
\begin{align*}
 |2h(y)-h(y+z)-h(y-z)|&=\left|\int_0^z\big(h_y(y-r)-h_y(y+r)\big)\dd r\right|\\
 &\le [h_y]_{C^{1/2}}\int_0^z(2r)^{1/2}\dd r\le Cz^{3/2}.
\end{align*}
Each $\Lambda_\rho h$ is continuous by dominated convergence. The estimate above shows that convergence to $\Lambda h$ is uniform in $y$, so $\Lambda h$ is continuous. Indeed, for $0<\rho<1$,
\[
 \|\Lambda h-\Lambda_\rho h\|_\infty\le C\int_0^\rho z^{-1/2}\dd z\le C\rho^{1/2}.
\]
At the other end, $|h|=1$ bounds the numerator by $4$, so the part with $z>R$ has size at most $4/(\pi R)$.

We fix a compact interval $K$. For $\rho\le z\le R$ and $y\in K$, all three points $y,y+z,y-z$ belong to $K+[-R,R]$. Since $\int_\rho^R z^{-2}\dd z\le1/\rho$, the three estimates together yield
\[
 \|\Lambda w_n-\Lambda\omega\|_{L^\infty(K)}\le C\rho^{1/2}+\frac{C}{\rho}\|w_n-\omega\|_{L^\infty(K+[-R,R])}+\frac CR.
\]
We first fix $\rho$ and $R$ and let $n\to\infty$. The middle term tends to zero by Step~3. We then let $\rho\downarrow0$ and $R\to\infty$. This proves local uniform convergence of $\Lambda w_n$ to $\Lambda\omega$.

The unit circle constraint also determines the normal component. Indeed,
\[
 \Rea\big(\overline{h(y)}(h(y)-h(y-z))\big)=\tfrac12|h(y)-h(y-z)|^2.
\]
The bound $|h(y)-h(y-z)|\le\min\{|z|,2\}$ makes the integral defining $\Gamma(h)$ in \eqref{density} absolutely convergent. Integrating the last identity against $1/(\pi z^2)$ with the same cutoff and letting $\rho\downarrow0$, we get $\Gamma(h)=\Rea(\bar h\Lambda h)$. Hence $\Gamma(w_n)\to\Gamma(\omega)$ locally uniformly. By Step~2, for every compact interval $K$ we now have
\[
 \|\Lambda\omega-\Gamma(\omega)\omega\|_{L^2(K)}=\lim_{n\to\infty}\|\Lambda w_n-\Gamma(w_n)w_n\|_{L^2(K)}=0.
\]
The expression inside the first norm is continuous. We conclude that
\begin{equation}\label{stationary}
 \Lambda\omega-\Gamma(\omega)\omega=0\quad\text{pointwise on }\R.
\end{equation}

\proofstep{5}{The weak equation for tangent fields.}
We finally check that the pointwise operator in \eqref{stationary} agrees with the energy pairing used in Theorem~\ref{classify}. Let $I$ be a bounded open interval. Since $|\omega|=1$ and \eqref{limitE} bounds the energy over all pairs, $\omega$ belongs to the local energy space $\widehat H^{1/2}(I;\R^2)$ of \cite{MS}.

We take any $\zeta\in H^{1/2}_{00}(I;\R^2)$. Its support condition implies $\|\zeta\|_1\le |I|^{1/2}\|\zeta\|_2$. For $\rho>0$, the integral defining $\Lambda_\rho\omega$ can be paired directly with this field, since
\[
 \frac1\pi\iint_{|x-y|>\rho}\frac{|\omega(x)-\omega(y)|\,|\zeta(x)|}{|x-y|^2}\dd x\dd y\le\frac{4}{\pi\rho}\|\zeta\|_1.
\]
We interchange $x$ and $y$ and average the two expressions. By Fubini's theorem,
\begin{align*}
 \int_I\Lambda_\rho\omega\cdot\zeta\dd x&=\frac1\pi\iint_{|x-y|>\rho}\frac{(\omega(x)-\omega(y))\cdot\zeta(x)}{|x-y|^2}\dd x\dd y\\
 &=\frac1{2\pi}\iint_{|x-y|>\rho}\frac{(\omega(x)-\omega(y))\cdot(\zeta(x)-\zeta(y))}{|x-y|^2}\dd x\dd y.
\end{align*}
On the left, the error from replacing $\Lambda_\rho\omega$ by $\Lambda\omega$ is at most $C\rho^{1/2}\|\zeta\|_1$ by Step~4. On the right, the integral of the absolute value over all pairs is bounded by $[\omega]_{1/2}[\zeta]_{1/2}/(2\pi)$. We may therefore let $\rho\downarrow0$ on both sides. By
\eqref{stationary},
\[
 \langle\Lambda\omega,\zeta\rangle=\int_I\Lambda\omega\cdot\zeta\dd x=\int_I\Gamma(\omega)\,\omega\cdot\zeta\dd x.
\]
For every field tangent to $\Sone$ along $\omega$, the last integral vanishes. This proves the weak equation on each $I$ by \cite[Proposition~4.2]{MS} and completes the proof.
\end{proof}

\subsection{Global continuation and phase estimates}
We now apply the phase estimate to the sequence obtained in Lemma~\ref{rescale}. The essential point is that the initial map converges to a constant at the very scales at which the evolving map has a nonconstant limit.
\begin{theorem}\label{mapsH2}
Let $u_\infty\in\Sone$ and let $u_0:\R\to\Sone$ satisfy $u_0-u_\infty\in H^2(\R;\C)$. The flow \eqref{flow} with $u(0)=u_0$ has a unique global circle-valued strong solution in the class
\[
 u-u_\infty\in C([0,\infty);H^2)\cap C^1([0,\infty);H^1)\cap L^2_{\mathrm{loc}}([0,\infty);H^{5/2}).
\]
The solution preserves the degree $d=\deg u_0$. There is a unique real phase change
\[
 \psi\in C([0,\infty);H^2)\cap C^1([0,\infty);H^1),\quad u(t)=u_0e^{i\psi(t)},\quad \psi(0)=0.
\]
If $u_0-u_\infty\in H^m$ for an integer $m\ge2$, then
\begin{equation}\label{mapHigh}
 u-u_\infty\in C([0,\infty);H^m)\cap C^1([0,\infty);H^{m-1})\cap L^2_{\mathrm{loc}}([0,\infty);H^{m+1/2})
\end{equation}
holds. In particular, initial data in $\bigcap_{m\ge2}(u_\infty+H^m)$ yield global smooth solutions. For each $0<T<\infty$, the map $u_0-u_\infty\mapsto u-u_\infty$ is locally Lipschitz from the admissible initial data in $H^2$ into $C([0,T];H^2)$.
\end{theorem}
\begin{proof}
Let $T_*$ denote the maximal time of existence in Lemma~\ref{degLocal}. We first prove that $T_*=\infty$.

\proofstep{1}{The stationary limit.}
On this interval we have
\[
 u(t)=u_\infty B_de^{if(t)},\quad f_0=f(0),\quad \psi(t)=f(t)-f_0.
\]
The factor $u_\infty B_d$ cancels when we compare $u(t)$ with $u_0$, so $\overline{u_0}u(t)=e^{i\psi(t)}$ for every degree. For each $t<T_*$, Lemma~\ref{energyId} yields
\[
 E(u(t))+\int_0^t\|u_r(r)\|_2^2\dd r=E(u_0),\quad J(\psi(t))\le \frac t2\|(u_0)_x\|_2^2.
\]

Suppose that $T_*<\infty$. The continuation criterion \eqref{degCont} and the first formula above imply
\[
 \sup_{t<T_*}\|u_x(t)\|_\infty=\infty,\quad\int_0^{T_*}\|u_t(t)\|_2^2\dd t\le E(u_0).
\]
We can therefore apply Lemma~\ref{rescale} to find $t_n\to T_*$, points $x_n\in\R$, and scales $\lambda_n\downarrow0$ such that
\[
 w_n(y)=u(t_n,x_n+\lambda_n y)\longrightarrow\omega(y)\quad\text{in }C^1_{\mathrm{loc}}(\R).
\]
The limit is an entire half-harmonic map with $E(\omega)\le E(u_0)$ and $|\omega_y(0)|=1$.

\proofstep{2}{A real phase for the stationary limit.}
We now use the bound on $J(\psi(t))$ from Step~1. We set $\psi_n(y)=\psi(t_n,x_n+\lambda_n y)$. The change of variables $x=x_n+\lambda_n y$ leaves the homogeneous $H^{1/2}$ seminorm unchanged, so
\begin{equation}\label{changeLim}
 [\psi_n]_{1/2}^2=[\psi(t_n)]_{1/2}^2=4\pi J(\psi(t_n))\le 2\pi T_*\|(u_0)_x\|_2^2.
\end{equation}
To identify the limit of $e^{i\psi_n}$, we need the initial map at these same scales. Even if the centers $x_n$ escape to infinity, compactness of $\Sone$ lets us choose a subsequence with $u_0(x_n)\to c\in\Sone$. Since $(u_0)_x\in H^1(\R)\subset L^\infty(\R)$, for each fixed $R>0$ we have
\[
 \sup_{|y|\le R}|u_0(x_n+\lambda_n y)-c|\le R\lambda_n\|(u_0)_x\|_\infty+|u_0(x_n)-c|\longrightarrow0.
\]
Consequently,
\begin{equation}\label{changeConv}
 e^{i\psi_n(y)}=\overline{u_0(x_n+\lambda_n y)}\,w_n(y)\longrightarrow\bar c\,\omega(y)\quad\text{locally uniformly}.
\end{equation}
By \eqref{changeLim}, \eqref{changeConv} and Lemma~\ref{phaseLim}, there are integers $k_n$ and a subsequence such that
\[
 \psi_n-2\pi k_n\longrightarrow\Theta\quad\text{in }L^2_{\mathrm{loc}},\quad e^{i\Theta}=\bar c\,\omega,\quad J(\Theta)\le\tfrac12T_*\|(u_0)_x\|_2^2 .
\]
On the other hand,
\[
 \Lambda(\bar c\,\omega)=\bar c\,\Lambda\omega=\Gamma(\bar c\,\omega)\bar c\,\omega,\quad|(\bar c\,\omega)'(0)|=|\omega'(0)|=1.
\]
This contradicts Lemma~\ref{constant}. Hence $T_*=\infty$.

\proofstep{3}{Uniqueness, degree, and regularity.}
Every finite interval $[0,T]$ now lies in the interval of existence. Uniqueness follows from Lemma~\ref{degLocal}. Since $f(t)\in H^2$, Lemma~\ref{Hsphase} identifies the integer
$d$ in $u(t)=u_\infty B_de^{if(t)}$ with $\deg u(t)$ at each time. The asserted regularity and uniqueness of $\psi=f-f_0$ follow from Lemma~\ref{energyId}.

If $u_0-u_\infty\in H^m$ for an integer $m\ge2$, Lemma~\ref{degLocal} also yields \eqref{mapHigh} on $[0,T]$. For data of all orders we can differentiate \eqref{degEq} repeatedly, since $N_d$ is smooth on each $H^m$ by
Lemma~\ref{degHigh}. Each time derivative costs at most one spatial derivative. Smoothness in space and time now follows from Sobolev embedding.

\proofstep{4}{Dependence on the initial map.}
Fix $T<\infty$. By Lemma~\ref{Hsphase}, all initial maps in a sufficiently small $H^2$ neighborhood of $u_0$ have the same degree $d$ and their phases are close to $f_0$ in $H^2$. Write
the corresponding solutions as $v_j=u_\infty B_de^{ig_j}$, $j=1,2$. Lemma~\ref{phaseStab} with $s=2$ implies
\[
 \sup_{t\le T}\|g_1(t)-g_2(t)\|_{H^2}\le K\|g_1(0)-g_2(0)\|_{H^2}.
\]
Comparing each phase with $f$ first, we obtain a common $H^2$ bound. We can therefore use Lemma~\ref{Hsphase} at time $t$ and at time zero to conclude that
\[
 \sup_{t\le T}\|v_1(t)-v_2(t)\|_{H^2}\le C_{u_0,T}\|v_1(0)-v_2(0)\|_{H^2}.\qedhere
\]
\end{proof}

At the end of this section, we record the energy identities with a fixed reference phase $h$ independent of $\sigma$.

\begin{corollary}\label{energyH2}
Let $u=u_\infty B_de^{if}$ be the solution of Theorem~\ref{mapsH2}, with $f_0=f(0)$ and $\psi=f-f_0$. We take $a,b,\tau$ as in \eqref{split}. For every $t\ge0$ the map satisfies
\begin{equation}\label{mapId}
 E(u(t))+\int_0^t\|u_r(r)\|_2^2\dd r=E(u_0).
\end{equation}
For the normalized phase $f$ we have
\begin{align}
 J(f(t))+\int_0^t\|\tau(r)\|_2^2\dd r+2\int_0^t\!\int_\R\Gamma(a)\Gamma(b)\dd x\dd r&=J(f_0)+\int_0^t\langle H\Theta_d',\tau(r)\rangle\dd r,\label{fixedId}\\
 J(f(t))+\tfrac12\int_0^t\|u_r(r)\|_2^2\dd r+2\int_0^t\!\int_\R\Gamma(a)\Gamma(b)\dd x\dd r &\le J(f_0)+\pi d^2t.\label{fixedBd}
\end{align}
The change of phase and the total dissipation satisfy
\begin{align}
 \|f(t)-f_0\|_2&\le\sqrt{tE(u_0)},\label{phaseL2}\\
 \int_0^\infty\|u_r(r)\|_2^2\dd r&\le E(u_0).\label{dissipat}
\end{align}

The next two formulas concern the phase change $\psi$, for which $u=u_0e^{i\psi}$ and $\psi(0)=0$. With $q_{f_0}=\Ima(\overline{u_0}(u_0)_x)$ we have
\begin{align}
 J(\psi(t))+\int_0^t\|\tau(r)\|_2^2\dd r+2\int_0^t\!\int_\R\Gamma(a)\Gamma(b)\dd x\dd r&=\int_0^t\langle Hq_{f_0},\tau(r)\rangle\dd r,\label{changeId}\\
 J(\psi(t))+\tfrac12\int_0^t\|u_r(r)\|_2^2\dd r+2\int_0^t\!\int_\R\Gamma(a)\Gamma(b)\dd x\dd r&\le\tfrac t2\|(u_0)_x\|_2^2.\label{changeBd}
\end{align}
In particular, for every $0<T<\infty$ we have
\begin{equation}\label{changeSup}
 \sup_{0\le r\le T}J(\psi(r))\le\tfrac T2\|(u_0)_x\|_2^2.
\end{equation}

More generally, \eqref{mapId} holds on $[\sigma,t]$ with initial map $u(\sigma)$ for any $0\le\sigma\le t$. For a fixed real $h\in H^1(\R)$ we set $z=f-h$ and $q_h=\Theta_d'+h_x$. On this interval we have
\begin{align}
 J(z(t))+\int_\sigma^t\|\tau(r)\|_2^2\dd r+2\int_\sigma^t\!\int_\R\Gamma(a)\Gamma(b)\dd x\dd r&=J(z(\sigma))+\int_\sigma^t\langle Hq_h,\tau(r)\rangle\dd r,\label{shiftId}\\
 J(z(t))+\tfrac12\int_\sigma^t\|u_r(r)\|_2^2\dd r+2\int_\sigma^t\!\int_\R\Gamma(a)\Gamma(b)\dd x\dd r&\le J(z(\sigma))+\tfrac{t-\sigma}{2}\|q_h\|_2^2.\label{shiftBd}
\end{align}
\end{corollary}

\begin{proof}
We first prove \eqref{shiftId} and \eqref{shiftBd} for a fixed $h$, then take $h=0$ for $f$ and $h=f_0$ for $\psi$.

\proofstep{1}{Energy identities on $[\sigma,t]$.}
By Theorem~\ref{mapsH2}, the solution is strong on $[0,t]$. We integrate the differential identity in Lemma~\ref{energyId} over $[0,t]$ to obtain \eqref{mapId}. Integration over
$[\sigma,t]$ yields the same identity starting at $\sigma$. For the phase we use \eqref{refEnergy} at $t$ and at $\sigma$ with the same $h$. Subtracting the two identities cancels
$J(f_0-h)$ and leaves \eqref{shiftId}. By Young's inequality and the $L^2$ isometry of $H$,
\[
 \langle Hq_h,\tau(r)\rangle\le\tfrac12\|q_h\|_2^2+\tfrac12\|\tau(r)\|_2^2.
\]
After integration over $[\sigma,t]$, the last term cancels half of the dissipation on the left of \eqref{shiftId}. The equality $|u_r|=|\tau|$ then yields \eqref{shiftBd}.

\proofstep{2}{The estimates for $f$ and $\psi$.}
We take $\sigma=0$ in \eqref{shiftId} and \eqref{shiftBd}. For $h=0$ we have $z=f$ and $q_h=\Theta_d'$. This proves \eqref{fixedId}, and \eqref{fixedBd} follows from
\[
 \tfrac t2\|\Theta_d'\|_2^2=2d^2t\int_\R\frac{\dd x}{(1+x^2)^2}=\pi d^2t.
\]
For $h=f_0$, the initial term $J(z(0))$ vanishes because $z=\psi$. Differentiating $u_0=u_\infty B_de^{if_0}$ in space yields
\[
 (u_0)_x=iu_0\bigl(\Theta_d'+(f_0)_x\bigr)=iu_0q_{f_0},\quad \|q_{f_0}\|_2=\|(u_0)_x\|_2.
\]
We thus obtain \eqref{changeId} and \eqref{changeBd}. Both integrals on the left of \eqref{changeBd} are nonnegative. Taking the supremum over $0\le t\le T$ proves \eqref{changeSup}.

\proofstep{3}{The $L^2$ bound and total dissipation.}
Since $\psi_t=-\tau$ and $\psi(0)=0$, we have $\psi(t)=-\int_0^t\tau(r)\dd r$ in $L^2(\R)$. By the Cauchy--Schwarz inequality in time and \eqref{mapId},
\[
 \|\psi(t)\|_2^2\le t\int_0^t\|\tau(r)\|_2^2\dd r=t\bigl(E(u_0)-E(u(t))\bigr)\le tE(u_0).
\]
This proves \eqref{phaseL2}. The energy $E(u(t))$ is nonnegative and nonincreasing, so it has a limit as $t\to\infty$. Passing to the limit in \eqref{mapId} gives
\[
 \int_0^\infty\|u_r(r)\|_2^2\dd r=E(u_0)-\lim_{t\to\infty}E(u(t))\le E(u_0).
\]
Hence \eqref{dissipat} is proved.
\end{proof}

\section{Proof of the main theorems}\label{rough}
In this section, we prove the two theorems together. The distinction between them arises in the local existence argument and in the passage between the phase and the map. We first pass the energy identities to the initial time. We then continue both local solutions by Theorem~\ref{mapsH2}.

\subsection{The initial time}
We keep the reference function $h$ fixed in \eqref{shiftId}. The dissipation bound in \eqref{mapId} then controls the pairing of $Hq_h$ with $\tau$ all the way to $t=0$.

\begin{lemma}\label{startEn}
Let $u=u_\infty B_de^{if}$ with $d\in\Z$, $u_\infty\in\Sone$ and normalized real phase $f$. Suppose that $u$ solves \eqref{flow} at positive times and satisfies \eqref{smooth}. We also assume that for every finite $T>0$ we have
\[
 f,\ u-u_\infty\in C([0,T];H^{1/2})\cap L^2([0,T];H^1).
\]
We set $u_0=u(0)$ and $f_0=f(0)$ and use \eqref{split} at positive times. Then $u_t$ and $f_t$ belong to $L^2([0,T];L^2)$ as distributional derivatives, and
\[
 f_t=-\tau,\quad u_t=-iu\tau,\quad\|f_t(t)\|_2=\|u_t(t)\|_2=\|\tau(t)\|_2\quad\text{for almost every }t>0.
\]
The map equation \eqref{flow} and phase equation \eqref{degEq} hold in $L^2([0,T];L^2)$. The energy identities \eqref{mapId} and \eqref{fixedId} and the bounds \eqref{fixedBd}--\eqref{dissipat} hold from time zero. For every fixed real $h\in H^1(\R)$, \eqref{shiftId} and \eqref{shiftBd} hold for $z=f-h$ even when $\sigma=0$.

If $u_0-u_\infty\in H^1$, then $f_0\in H^1$ and the choice $h=f_0$ yields \eqref{changeId}--\eqref{changeSup} for $\psi=f-f_0$. If also
\[
 u-u_\infty\in C([0,T];H^1)\cap C^1([0,T];L^2)\quad\text{for every finite }T,
\]
then $\psi$ is the unique real function in this class with $u=u_0e^{i\psi}$ and $\psi(0)=0$.
\end{lemma}
\begin{proof}
Fix $T>0$ and $0<\varepsilon<t\le T$. We keep the reference function $h$ fixed as $\varepsilon$ tends to zero.

\proofstep{1}{The equations for positive times.}
On $[\varepsilon,T]$, \eqref{smooth} and Lemma~\ref{Hsphase} imply that $u$ has a continuous $H^2$ phase. By uniqueness in Lemma~\ref{halfLift}, this phase is $f$. The calculation in Step~3 of the proof of Lemma~\ref{localH1} applies on this interval. Taking the tangential component of \eqref{flow}, we obtain
\[
 f_t=\Ima(\bar u u_t)=-\tau,\qquad u_t=-iu\tau,\quad \tau=\Lambda f-N_d(f).
\]
In particular, $|u_t|=|f_t|=|\tau|$.

\proofstep{2}{Map energy and dissipation from time zero.}
By \eqref{smooth} the solution belongs to the strong class of Lemma~\ref{degLocal} on $[\varepsilon,T]$. We may therefore apply Lemma~\ref{energyId} with initial time $\varepsilon$ to obtain
\[
 E(u(t))+\int_\varepsilon^t\|u_r(r)\|_2^2\dd r=E(u(\varepsilon)).
\]
Since
\[
 |E(u(\varepsilon))-E(u_0)|\le \frac{[u(\varepsilon)]_{1/2}+[u_0]_{1/2}}{4\pi}[u(\varepsilon)-u_0]_{1/2}\longrightarrow0,
\]
the right side converges to $E(u_0)$ by \eqref{gagliardo} and continuity in $H^{1/2}$. 
By monotone convergence we obtain \eqref{mapId} and, using Step~1,
\[
 \int_0^T\|u_t\|_2^2\dd t=\int_0^T\|f_t\|_2^2\dd t =\int_0^T\|\tau\|_2^2\dd t=E(u_0)-E(u(T)) .
\]

As $T\to\infty$, monotone convergence proves \eqref{dissipat}. Moreover, by Cauchy--Schwarz,
\[
 \|f(t)-f(\varepsilon)\|_2^2\le(t-\varepsilon)\int_\varepsilon^t\|\tau(r)\|_2^2\dd r\le t E(u_0).
\]
Letting $\varepsilon\downarrow0$ proves \eqref{phaseL2}.

\proofstep{3}{Initial traces and evolution equations.}
We can now integrate the derivatives in Step~1 down to time zero. On $[\varepsilon,t]$, we have
\[
 u(t)-u(\varepsilon)=\int_\varepsilon^t u_r(r)\dd r,\quad f(t)-f(\varepsilon)=\int_\varepsilon^t f_r(r)\dd r
 \quad\text{in }L^2.
\]
The left sides converge in $L^2$ by continuity at zero. For the map, we estimate the contribution from $[0,\varepsilon]$ by the Cauchy--Schwarz inequality and Step~2,
\[
 \left\|\int_0^\varepsilon u_r(r)\dd r\right\|_2\le\sqrt\varepsilon\, \|u_t\|_{L^2(0,\varepsilon;L^2)}\longrightarrow0.
\]
The same estimate holds for $f$. Hence
\[
 u(t)-u_0=\int_0^t u_r(r)\dd r,\quad f(t)-f_0=\int_0^t f_r(r)\dd r\quad(0\le t\le T).
\]
These formulas show that $u-u_\infty$ and $f$ are absolutely continuous as $L^2$-valued paths with initial values $u_0-u_\infty$ and $f_0$. Their distributional time derivatives are the functions $u_t$ and $f_t$ from Step~1, which also proves the equality of norms.

The assumed $L^2([0,T];H^1)$ bounds imply $\Lambda u,\Lambda f\in L^2([0,T];L^2)$. At every positive time the smooth equations identify
\[
 \Gamma(u)u=u_t+\Lambda u,\quad N_d(f)=f_t+\Lambda f.
\]
Both right sides belong to $L^2([0,T];L^2)$. This proves \eqref{flow} and \eqref{degEq} in that space.

\proofstep{4}{Phase energy from time zero.}
For $h\in H^1(\R;\R)$ put $z=f-h$ and $q_h=\Theta_d'+h_x$. We apply \eqref{shiftId} on $[\varepsilon,t]$. Its right hand side is
\[
 J(z(\varepsilon))+\int_\varepsilon^t\langle Hq_h,\tau(r)\rangle\dd r.
\]
The initial term tends to $J(f_0-h)$ by strong $H^{1/2}$ continuity. For the integral we have, by Step~2,
\[
 \left|\int_0^\varepsilon\langle Hq_h,\tau(r)\rangle\dd r\right|\le\sqrt\varepsilon\,\|q_h\|_2\|\tau\|_{L^2(0,\varepsilon;L^2)}\longrightarrow0.
\]
The term $J(z(t))$ is independent of $\varepsilon$. The other two terms on the left of \eqref{shiftId} are integrals of nonnegative functions. Their sum has a finite limit by the preceding estimates, so monotone convergence applies to each. This proves \eqref{shiftId} with $\sigma=0$. In \eqref{shiftBd} we use $|u_r|=|\tau|$ on the left and
\[
 J(z(\varepsilon))+\tfrac{t-\varepsilon}{2}\|q_h\|_2^2\longrightarrow J(f_0-h)+\tfrac t2\|q_h\|_2^2
\]
on the right. This proves \eqref{shiftBd} with $\sigma=0$. Taking $h=0$ yields \eqref{fixedId} and \eqref{fixedBd}.

\proofstep{5}{Phase change for $H^1$ initial data.}
Suppose now that $u_0-u_\infty\in H^1$. Lemmas~\ref{Hsphase} and~\ref{halfLift} identify $f_0$ with the normalized $H^1$ phase of $u_0$. We may therefore take $h=f_0$ in Step~4. With this fixed choice we need only the convergence of $f(\varepsilon)$ in $H^{1/2}$. Indeed,
\[
 z(t)=\psi(t),\quad J(z(\varepsilon))=J(f(\varepsilon)-f_0)\longrightarrow0,\quad q_{f_0}=\Ima(\overline{u_0}(u_0)_x).
\]
Since $\|q_{f_0}\|_2=\|(u_0)_x\|_2$, we obtain \eqref{changeId} and \eqref{changeBd} from \eqref{shiftId} and \eqref{shiftBd}. Dropping the two nonnegative integrals in \eqref{changeBd} and taking the supremum over $[0,T]$ yields \eqref{changeSup}.

If in addition $u-u_\infty\in C(H^1)\cap C^1(L^2)$ up to $t=0$, we have by Lemma~\ref{Hsphase} and Step~3 of the proof of Lemma~\ref{localH1}
\[
 f\in C(H^1),\quad f_t=\Ima(\bar u u_t)\in C(L^2),\qquad \psi(0)=0 ,
\]
where at $t=0$ we take right difference quotients. Two such phase changes differ at each time by a continuous $2\pi\Z$-valued function of $x$ in $L^2(\R)$. They therefore coincide.
\end{proof}

\subsection{Proof of Theorems~\ref{main} and~\ref{endpoint}}
\begin{proof}
Fix $s\ge1/2$. By Lemmas~\ref{Hsphase} and~\ref{halfLift} there is a unique decomposition
\[
 u_0=u_\infty B_de^{if_0},\quad d=\deg u_0,\qquad f_0\in H^s(\R;\R).
\]

\proofstep{1}{The local solution.}
For $s>1/2$ apply Lemma~\ref{localHs} and for $s=1/2$ apply Lemma~\ref{halfLocal}. In either case there exist $T_0\in(0,1]$ and a mild solution $f$ on $[0,T_0]$ such that
\[
 f\in C([0,T_0];H^s)\cap L^2(0,T_0;H^1).
\]
By \eqref{unifDiff} with $g=0$,
\[
 \int_0^{T_0}\|N_d(f(t))\|_{H^s}\dd t\le C\sup_{t\le T_0}\|f(t)\|_{H^s}\left(T_0+\int_0^{T_0}\|f(t)\|_{H^1}^2\dd t\right)<\infty.
\]
Applying Lemma~\ref{linear} to \eqref{mildEq}, we obtain
\begin{equation}\label{commonlocal}
 f\in C([0,T_0];H^s)\cap L^2(0,T_0;H^{s+1/2}).
\end{equation}

Set $u=u_\infty B_de^{if}$. By Section~\ref{phases}, $u-u_\infty\in C([0,T_0];H^s)$ and $\deg u(t)=d$. If $s>1/2$, the $H^s$ bound controls $\|f(t)\|_\infty$ uniformly in $t$. By \eqref{Hscomp},
\[
 \int_0^{T_0}\|u(t)-u_\infty\|_{H^{s+1/2}}^2\dd t\le C\left(T_0+\int_0^{T_0}\|f(t)\|_{H^{s+1/2}}^2\dd t\right).
\]
At $s=1/2$ we use the following estimates at almost every $t$,
\begin{equation}\label{endpoint-map}
 \begin{aligned}
 \|u(t)-u_\infty\|_2&\le\|B_d-1\|_2+\|f(t)\|_2,\\
\|u_x(t)\|_2&=\|\Theta_d'+f_x(t)\|_2\le\|\Theta_d'\|_2+\|f_x(t)\|_2.
 \end{aligned}
\end{equation}
Their squares are integrable by \eqref{commonlocal}. This proves the same space-time bound at the endpoint, without a uniform bound on the phase.

\proofstep{2}{Continuation from positive times.}
 By \eqref{commonlocal}, we may choose
\[
 0<a_j<T_0,\quad a_j\downarrow0,\quad f(a_j)\in H^1.
\]
For every $j$, let $g_j$ be the local $H^1$ solution of Lemma~\ref{localH1} starting from $f(a_j)$ at time $a_j$. Choose a time $b_j$ in its interval of existence with $a_j<b_j<T_0$. By smoothing,
\[
 g_j(b_j)\in\bigcap_{m\ge2} H^m,\quad u_\infty B_d e^{ig_j(b_j)}-u_\infty\in\bigcap_{m\ge2}H^m.
\]
Theorem~\ref{mapsH2} applies to this map at $b_j$. Its global solution has degree $d$ and its normalized phase at $b_j$ is $g_j(b_j)$. By uniqueness in Lemma~\ref{localH1} the two solutions agree wherever both are defined. We thus obtain a phase $g_j$ on $[a_j,\infty)$, smooth for $t>a_j$, with
\[
 g_j(t)=P_{t-a_j}f(a_j)+\int_{a_j}^tP_{t-r}N_d(g_j(r))\dd r\quad(t\ge a_j).
\]
Indeed, the mild formulas on either side of $b_j$ combine by $P_{t-b_j}P_{b_j-r}=P_{t-r}$.

It remains to identify $g_j$ with the original solution. Splitting \eqref{mildEq} at $a_j$ and using the same semigroup property, we have
\[
 f(t)=P_{t-a_j}f(a_j)+\int_{a_j}^t P_{t-r}N_d(f(r))\dd r\quad(a_j\le t\le T_0).
\]
Both $f$ and $g_j$ belong to $C([a_j,T_0];H^{1/2})\cap L^2(a_j,T_0;H^1)$. It is important here that we can compare them at order $1/2$, even when we know only the integrated $H^1$ bound for $f$. By \eqref{Hsdiff} their difference satisfies
\begin{align*}
 \|f(t)-g_j(t)\|_{H^{1/2}}&\le C_d\int_{a_j}^t(1+\|f(r)\|_{H^1}^2+\|g_j(r)\|_{H^1}^2)\cdot\|f(r)-g_j(r)\|_{H^{1/2}}\dd r.
\end{align*}
Thus $f=g_j$ on $[a_j,T_0]$ by Lemma~\ref{compare}. In particular, every $g_j$ has value $f(T_0)$ at $T_0$. Applying the same uniqueness on $[T_0,T]$ for arbitrary $T>T_0$, we obtain
\[
 g_j=g_k\quad\text{on }[\max\{a_j,a_k\},\infty)\quad\text{for all }j,k .
\]
These phases define one global extension of $f$. For $0<\delta<T$ choose $a_j<\delta$. On $[\delta,T]$ the map $u=u_\infty B_de^{ig_j}$ is smooth, solves \eqref{flow} and satisfies \eqref{smooth}.

\proofstep{3}{The equations and the energy identities.}
Combining the bounds of Step~1 with smoothness on positive compact time intervals, we have for all $0<T<\infty$
\[
 f,\ u-u_\infty\in C([0,T];H^s)\cap L^2([0,T];H^{s+1/2}).
\]
The degree is $d$ for all $t\ge0$. Since $s+1/2\ge1$, Lemma~\ref{startEn} applies. In particular,
\[
 u_t,\ f_t\in L^2([0,T];L^2),\quad u_t+\Lambda u=\Gamma(u)u,\quad f_t+\Lambda f=N_d(f)
\]
in $L^2([0,T];L^2)$. This proves \eqref{Hsclass}. The identities \eqref{mapId}, \eqref{fixedId} and the estimates \eqref{fixedBd}--\eqref{dissipat} hold from time zero. If $u_0-u_\infty\in H^1$, the choice $h=f_0$ is admissible and \eqref{changeId}--\eqref{changeSup} follow. If $d=0$, the term involving $\Theta_d'$ vanishes in \eqref{fixedId}, so
\begin{equation}\label{degree-zero-identity}
 J(f(t))+\int_0^t\|\tau(r)\|_2^2\dd r+2\int_0^t\!\int_\R\Gamma(a)\Gamma(b)\dd x\dd r=J(f_0).
\end{equation}

\proofstep{4}{Uniqueness.}
Let $v$ be another solution in the class of the theorem with initial value $u_0$. Fix $T<\infty$. Lemmas~\ref{Hsphase} and~\ref{halfLift} imply
\[
 v=u_\infty B_de^{ig},\quad g(0)=f_0,\quad g\in C([0,T];H^s)\cap L^2([0,T];H^1).
\]
For $0<\varepsilon<t\le T$, we use Step~1 of the proof of Lemma~\ref{startEn} on $[\varepsilon,T]$ and integrate
\[
 \partial_r(P_{t-r}g(r))=P_{t-r}N_d(g(r)).
\]
This proves the mild formula on $[\varepsilon,T]$ in $L^2$. Choose an integer $m>\max\{s,1\}$.
By \eqref{smooth} and Lemma~\ref{Hsphase}, we have $g\in C([\varepsilon,T];H^m)$. Lemma~\ref{degHigh} then yields $N_d(g)\in C([\varepsilon,T];H^m)$. Consequently, the mild formula holds in $H^s$. The same argument applies to $f$. By Lemma~\ref{phaseStab} the two mild equations extend to time zero. Hence $g=f$ on $[0,T]$, and $v=u$.

In particular, the solutions constructed at different Sobolev orders agree, since the class at the higher order is contained in that at the lower order. For $H^1$ initial maps, we may therefore apply Lemma~\ref{localHs} with $s=1$ and obtain
\[
 f,\ u-u_\infty\in C([0,T];H^1)\cap C^1([0,T];L^2),\quad u_t(0)=-\Lambda u_0+\Gamma(u_0)u_0 .
\]
Lemma~\ref{localH1} also proves uniqueness among circle-valued solutions in $C(H^1)\cap C^1(L^2)$ after subtraction of $u_\infty$. For $s\ge1$, the same initial regularity argument at order $s$ shows that
$f,u-u_\infty\in C^1([0,T];H^{s-1})$.

\proofstep{5}{Dependence on the initial map.}
Fix $T<\infty$ and $u_\infty$. In a sufficiently small $H^s$ neighborhood of $u_0$, all admissible initial maps have degree $d$, and their phases are close to $f_0$ in $H^s$. For two such maps let $v_j=u_\infty B_de^{ig_j}$ be the solutions. By Step~4 we can apply Lemma~\ref{phaseStab}, which implies
\begin{equation}\label{final-stab}
 \|g_1-g_2\|_{C([0,T];H^s)}+\|g_1-g_2\|_{L^2([0,T];H^1)}\le K\|g_1(0)-g_2(0)\|_{H^s}.
\end{equation}
In particular, comparison with $f$ bounds all these phases in $C([0,T];H^s)$ by a common constant.

For $s>1/2$, applying Lemma~\ref{Hsphase} at time $t$ and at time zero, we deduce
\[
 \sup_{0\le t\le T}\|v_1(t)-v_2(t)\|_{H^s}\le C\sup_{0\le t\le T}\|g_1(t)-g_2(t)\|_{H^s}\le C_{u_0,T,s}\|v_1(0)-v_2(0)\|_{H^s}.
\]
This proves Theorem~\ref{main}.

For $s=1/2$, let $u_{0,n}\to u_0$ in $u_\infty+H^{1/2}$ and let $u_n$ and $f_n$ denote the corresponding maps and normalized phases. For large $n$ the degree equals $d$. By Lemma~\ref{halfLift} and \eqref{final-stab},
\[
 \sup_{0\le t\le T}\|f_n(t)-f(t)\|_{H^{1/2}}\le K\|f_n(0)-f_0\|_{H^{1/2}}\longrightarrow 0.
\]
Choose $t_n$ maximizing $\|u_n(t)-u(t)\|_{H^{1/2}}$ on $[0,T]$. Along any subsequence for which $t_n\to t_*$,
\[
 \|f_n(t_n)-f(t_*)\|_{H^{1/2}}\le\sup_{t\le T}\|f_n(t)-f(t)\|_{H^{1/2}}+\|f(t_n)-f(t_*)\|_{H^{1/2}}\longrightarrow0.
\]
By the continuity of exponentiation in Lemma~\ref{halfLift},
\begin{align*}
 \sup_{t\le T}\|u_n(t)-u(t)\|_{H^{1/2}}&\le\|u_n(t_n)-u(t_*)\|_{H^{1/2}}+\|u(t_*)-u(t_n)\|_{H^{1/2}}\longrightarrow 0.
\end{align*}
Every subsequence of the maximizing times has a convergent subsequence. Thus the full sequence converges as asserted in Theorem~\ref{endpoint}.
\end{proof}
\section*{Acknowledgements}
Y. Sire is partially supported by DMS NSF grant 2154219, ``Regularity vs singularity formation in
elliptic and parabolic equations''.
J.~C. Wei is supported by the National Key R\&D Program of China (2022YFA1005602) and the Hong Kong General Research Fund``On critical and supercritical Fujita equation''. Y.~Zheng is supported by the NSF of China (No.~12671246). K. Wu is supported by the National Natural Science Foundation
of China (No. 12401264) and Yunnan Revitalization Talent Support Program.
\section*{Disclosures of AI assistance}
The global well-posedness problem studied in this manuscript was originally proposed in an earlier work by Y.S., J.W., and Y.Z., who subsequently developed several strategies to address it. Ke Wu joined the project in 2025. Before using AI tools, the authors found several monotonicity formulas and a way to exclude type I blow-ups. During the course of this research, we utilized Chat GPT Astra to explore various analytical approaches and strategies. In this final version, Lemma \ref{constant} and Lemma \ref{rescale} were found by Chat GPT Astra. All proofs, estimates, and theorems have been rigorously checked and verified by the authors, who take full responsibility for the accuracy and validity of all results and arguments.
\bibliographystyle{plain}

%\bibliography{references}
\end{document}